\documentclass[aap,preprint]{imsart}

\RequirePackage{amsthm,amsmath,amsfonts,amssymb}
\RequirePackage[numbers]{natbib}

\usepackage{hyperref}
\startlocaldefs
\theoremstyle{plain}
\newtheorem{theorem}{Theorem}[section]
\newtheorem{corollary}[theorem]{Corollary}
\newtheorem{prop}[theorem]{Proposition}

\theoremstyle{definition}
\newtheorem{definition}[theorem]{Definition}
\newtheorem{lemma}[theorem]{Lemma}
\newtheorem{example}[theorem]{Example}
\newtheorem{remark}[theorem]{Remark}
\newtheorem{assumption}[theorem]{Assumption}

\newcommand{\ev}{\mathbb{E}}
\newcommand{\var}{\mathbb{V}\text{ar}}

\DeclareMathOperator{\ONB}{ONB}
\DeclareMathOperator{\supp}{supp}

\DeclareDocumentCommand{\Ltwoconv}{O{} O{n}}{%
    \xrightarrow[#2\to\infty]{L^2\if\relax\detokenize{#1}\relax\else(#1)\fi}%
}
\DeclareDocumentCommand{\ksconv}{O{} m}{%
    \xrightarrow[#2]{L^2\if\relax\detokenize{#1}\relax\else(#1)\fi}%
}
\DeclareDocumentCommand{\ksconvP}{O{} m}{%
    \xrightarrow[#2]{\mathbb{P}-L^2\if\relax\detokenize{#1}\relax\else(#1)\fi}%
}

\usepackage{xcolor}
\endlocaldefs

\begin{document}

\begin{frontmatter}
\title{Generalized U-statistics with sample-size-dependent kernels: limit theorems and bootstrap consistency}
\runtitle{Generalized U-statistics with sample-size-dependent kernels}

\begin{aug}
\author[A]{\fnms{Edwin}~\snm{Barthel}\ead[label=e1]{barthel@statistik.tu-dortmund.de}}
\author[A]{\fnms{Carsten}~\snm{Jentsch}\ead[label=e2]{jentsch@statistik.tu-dortmund.de}}
\address[A]{Department of Statistics, TU Dortmund University\printead[presep={,\ }]{e1,e2}}

\end{aug}

\begin{abstract}
Generalized U-statistics extend ordinary U-statistics by also allowing for independent inputs indexed by nonempty subsets of observations, with a common law for each subset size. Extending the existing fixed kernel theory, we develop joint limiting theory and consistent bootstrap procedures for generalized U-statistics with sample-size-dependent kernels of possibly growing order. To account for the kernels varying with the sample size, we utilize the concept of strong $L^2$-convergence on varying spaces, which is shown to preserve the generalization of the Hoeffding decomposition used here. Together with an $L^2$-tail condition controlling higher projection orders, this allows us to establish joint convergence in distribution of the size-dependent generalized U-statistics. Several (possibly infinitely many) orders in the generalized Hoeffding decomposition may contribute to the limit that is either a finite sum of Gaussian and non-Gaussian components in different Wiener chaoses or an $L^2$-convergent infinite series thereof. Further, we establish consistent multiplier and Efron bootstraps, where the multiplier bootstrap result permits a broad class of multiplier functions that need not factor into individual weights. For fixed kernel order, we provide a consistent procedure for selecting the normalization from the data. For fixed kernels this yields a feasible multiplier bootstrap procedure using only observed kernel evaluations. As an application, we derive the non-Gaussian limiting distribution of counts of growing cycles in graphon random graphs under a spectral gap condition: Cycle lengths proportional to $\sqrt{n}$ give sums of lognormals as limits. For degree-regular, one-component graphons these limits are constant. Cycle lengths proportional to $n$ can be covered under an additional condition leading to limits whose logarithms lie in the sum of zeroth, first and second Wiener chaos. The latter includes Hamiltonian cycles in some cases.
\end{abstract}

\begin{keyword}[class=MSC]
\kwdgroup[type=primary]{\kwd{60F05}
\kwd{62F40}}
\kwdgroup[type=secondary]{\kwd{05C80}}
\end{keyword}

\begin{keyword}
\kwd{generalized U-statistics}
\kwd{triangular arrays}
\kwd{Hoeffding decomposition}
\kwd{Wiener chaos}
\kwd{subgraph counts}
\kwd{infinite-order U-statistics}
\kwd{Hamiltonian cycle}
\kwd{graphon}
\end{keyword}

\end{frontmatter}


\section{Introduction}
\label{sec:introduction}
Generalized U-statistics in the sense of Janson and Nowicki \cite{jansonGaussianHilbertSpaces1997,jansonAsymptoticDistributionsGeneralized1991} allow independent inputs indexed by nonempty subsets of observations, with a common law for each subset size, as opposed to just singletons in ordinary U-statistics. They encompass ordinary U-statistics \cite{hoeffdingClassStatisticsAsymptotically1948,leeUStatisticsTheoryPractice2019}, Bernoulli incomplete U-statistics \cite{chenRandomizedIncompleteUstatistics2019, jansonAsymptoticDistributionsIncomplete1984,loweCentralLimitTheorem2021}, U-statistics with random kernels used for the analysis of random forests \cite{mentchQuantifyingUncertaintyRandoma,pengRatesConvergenceRandom2022, songApproximatingHighdimensionalInfiniteorder2019}, subgraph counts in (dissociated) exchangeable random graphs \cite{bhattacharyaFluctuationsSubgraphCounts2023, bickelMethodMomentsDegree2011, chatterjeeHigherorderGraphonTheory2026, kaurHigherorderFluctuationsDense2021, zhangBerryEsseenBounds2022}, and analogous statistics in random hypergraphs and simplicial complexes \cite{nieradkoNormalApproximationSubgraph2026, temcinasMultivariateCentralLimit2024, temcinasGoodnessoffitCountStatistics2026}. Their classical $L^2$-projection-based limit theory treats fixed kernels under fixed laws \cite{jansonGaussianHilbertSpaces1997,jansonAsymptoticDistributionsGeneralized1991}. In applications, however, the kernel, its order, and the underlying laws may depend on the sample size. 
For instance, for subgraph counts in sparse network models \cite{bickelMethodMomentsDegree2011}, edge probabilities are allowed to change with the sample size, which naturally leads to sample-size-dependent kernels or laws, while counting subgraphs of increasing size gives kernels of growing order \cite{chatterjeeSupplementHigherorderGraphon2026,gaoTransitionLimitingDistributions2016,jansonNumbersSpanningTrees1994}.
Sample-size-dependent laws also arise naturally when a fixed kernel is evaluated on an Efron bootstrap sample, since the empirical sample laws depend on the sample and its size. These considerations, together with the recent developments of bootstrap methods for subgraph counts \cite{chatterjeeHigherorderGraphonTheory2026,greenBootstrappingExchangeableRandom2022, linTradingAccuracySpeedup2022, zhangEdgeworthExpansionsNetwork2022,zuLocalBootstrapNetwork2025}, motivate a  unified limiting and resampling theory for generalized U-statistics beyond the fixed-kernel setting.

Formally, generalized U-statistics with sample-size-dependent kernels can be defined in the following way. Let $[n]:=\{1,2,\dots,n\}$.

\begin{definition}[Generalized U-statistics with sample-size-dependent kernels]\label{def:genU}
    For each $n \in \mathbb{N}$, let $k_n \in [n]$. On a probability space $(\Omega_n,\mathcal{F}_n,\mathbb{P}_n)$, for each $\ell \in [k_n]$, let $\big(X_{i_1\cdots i_\ell}^{(n,\ell)}\big)_{1\leq i_1<\cdots<i_\ell\leq n}$ be independent and identically distributed (i.i.d.) with law $\mu_{\ell}^{(n)}$ on a measurable space $\mathcal{S}_{\ell}^{(n)}$, with the families for different $\ell$ being mutually independent. For $A\subseteq[n]$ with $\lvert A\rvert\leq k_n$, define the
product space $(\mathcal{S}^{(n)}_A,\mu^{(n)}_A)
    :=\prod_{\emptyset\neq B\subseteq A}
    (\mathcal{S}^{(n)}_{\lvert B\rvert},\mu^{(n)}_{\lvert B\rvert})$.
Let $f_n:\mathcal{S}^{(n)}_{[k_n]} \to \mathbb{R}$ be a measurable kernel symmetric under permutation of $\{1,\dots,k_n\}$. Then, the corresponding \emph{generalized U-statistic}\footnote{Note that we do not normalize $S_n^{k_n}(f_n)$ yet.} is
\begin{align*}
    S_n^{k_n}(f_n) 
    &:= \sum_{1\leq i_1<\cdots<i_{k_n}\leq n}  f_n\bigl(
    X_{i_1}^{(n,1)},\dots,X_{i_{k_n}}^{(n,1)},
    X_{i_1i_2}^{(n,2)},X_{i_1i_3}^{(n,2)},\dots,X_{i_1i_2i_3}^{(n,3)},\dots,X_{i_1\cdots i_{k_n}}^{(n,k_n)}\bigr).
\end{align*}
We set $S^0_n(c)=c$ for $c \in \mathbb{R}$. Write $X_B^{(n,\ell)}:=X_{i_1\cdots i_\ell}^{(n,\ell)}$ for $B=\{i_1<\cdots<i_\ell\}$ and let $\mathcal{X}_n$ denote the $\sigma$-field of the entire sample.
\end{definition}

To distinguish a kernel $h_n: \mathcal{S}_{[k_n]}^{(n)} \to \mathbb{R}$ from its random evaluation, when needed, we define for $\mathbf{i}=(i_1,\dots,i_{k_n}) \in [n]^{k_n}$ with pairwise distinct entries,
\begin{align}
    Y_n(h_n; \mathbf{i}) :=h_n\big(\big(X_{\{i_b : b \in B\}}^{(n,\lvert B\rvert)}\big)_{\emptyset\ne B\subseteq[k_n]}\big),
    \label{eq:Ydef} 
\end{align}
the \emph{kernel evaluation} of $h_n$ at $\mathbf{i}$. Set $Y_n(c;\emptyset)=c$ for $c \in \mathbb{R}$.

In the definition of $S^{k_n}_n(f_n)$, ordinary U-statistics use only the singleton coordinates. Bernoulli incomplete U-statistics attach a Bernoulli sampling indicator with $k_n$-fold index to the ordinary U-statistic kernel. The random kernel U-statistics appearing in \cite{mentchQuantifyingUncertaintyRandoma,pengRatesConvergenceRandom2022, songApproximatingHighdimensionalInfiniteorder2019} are covered by taking the observations as singleton inputs and the randomization of the kernel as $k$-fold index input. The intermediate coordinates are ignored. This may also be combined with the Bernoulli indicator of incomplete U-statistics \cite{songApproximatingHighdimensionalInfiniteorder2019}. Counts of a sub(hyper)graph $G=([k],E(G))$ in (dissociated) exchangeable random (hyper-)graphs have kernels of the form $\sum_{\pi \in \mathfrak{S}_k}\prod_{e \in E(G)}I_{\{i_{\pi(a)}: a \in e\}}$, where $I_{i_1\cdots i_{\lvert e \rvert}}$ are the (hyper-)edge indicators of the sample (hyper-)graph and $\mathfrak{S}_k$ is the symmetric group on $[k]$. This includes most prominently the graphon model \cite{bickelMethodMomentsDegree2011,lovaszLargeNetworksGraph2012}, where $I_{ij}=\boldsymbol{1}\{X_{ij}^{(2)}\leq W_n(X_i^{(1)},X_j^{(1)})\}$ for a symmetric measurable graphon $W_n:[0,1]^2\to[0,1]$ and both $\mu_1,\mu_2$ uniform on $[0,1]$. Larger $\ell$ accommodate the hypergraphon model \cite{gowersHypergraphRegularityMultidimensional2007,zhaoHypergraphLimitsRegularity2015} and random simplicial complexes \cite{costaRandomSimplicialComplexes2016}.

For a fixed, centered kernel $f \in L^2(\mathcal{S}_{[k]},\mu_{[k]})$, the limit of $r_nS^k_n(f)$, where $(r_n)_{n\in\mathbb{N}}$ with $r_n>0$ is some normalizing sequence, is governed by its lowest nonzero term in a generalized Hoeffding decomposition due to \cite{jansonGaussianHilbertSpaces1997,jansonAsymptoticDistributionsGeneralized1991}. For ordinary U-statistics, it recovers the ordinary Hoeffding decomposition. We refer to this as the \emph{coarse} decomposition, as a \emph{finer} decomposition of these coarse projections of the kernel is needed to identify the different Wiener chaos components of the limiting distribution. The reduction to one order in the coarse decomposition can fail when the kernel or its order depends on the sample size. In particular, a low-order coarse projection may shrink enough to become comparable with higher-order projections. If the kernel order also grows, arbitrarily high fixed orders may contribute. The problem is compounded by varying laws, since these cause the projection operators themselves to vary with the sample size. We show that strong $L^2$-limits in the sense of \cite{kuwaeConvergenceSpectralStructures2003,kuwaeVariationalConvergenceMetric2008} preserve the generalized Hoeffding decomposition, when the involved embedding maps for the kernel spaces preserve their product structure. A second-moment tail condition for the higher coarse projection orders and $L^2$-convergence of normalized coarse projections then enable our main limit theorem (Theorem~\ref{thm:triangularGenU}).

For statistical applications, the limiting laws, which are determined by unknown projection kernels, must also be approximated from the data. For subgraph counts, \cite{chatterjeeHigherorderGraphonTheory2026} demonstrate the importance of the first-order degenerate regime and develop a bootstrap covering both Gaussian and non-Gaussian limits. Other existing approaches for bootstrapping subgraph counts in exchangeable random graphs draw on ordinary U-statistic (bootstrap) theory \cite{greenBootstrappingExchangeableRandom2022,levinBootstrappingNetworksLatent2025,linTradingAccuracySpeedup2022} and on constructions tailored to specific models \cite{zhangEdgeworthExpansionsNetwork2022}. However, by construction, the latter approaches are limited to the non-degenerate case, where the asymptotic behavior of ordinary and generalized U-statistics is the same. As demonstrated by \cite{bhattacharyaFluctuationsSubgraphCounts2023, chatterjeeHigherorderGraphonTheory2026, hladkyLimitTheoremSmall2021}, degeneracy, requiring the analysis of edge fluctuations, is readily encountered in graphon random graphs and may even lead to limits in fourth Wiener chaos \cite{bhattacharyaFluctuationsSubgraphCounts2023}. These considerations motivate a unified bootstrap theory for generalized U-statistics that accommodates different projection orders and retains relevant contributions from subset-indexed inputs, including those arising in random hypergraph models.

We apply our limit theorem to counts of growing cycles in graphon random graphs to illustrate how infinitely many projection orders may contribute to the limit. Under a spectral gap condition, cycles with lengths proportional to $\sqrt{n}$ yield a finite sum of lognormals as the limit. When the leading eigenvalue is simple, the limit is constant precisely when the graphon is degree-regular. In this case, degree-regular graphons produce limits whose logarithms contain Gaussian and second Wiener chaos terms at cycle lengths $k_n$ such that $k_n/n \to c\in (0,1]$ under an additional sufficient condition on $c$. This includes Hamiltonian cycles in some cases, recovering for constant graphons the dense case of \cite[Theorem~4]{jansonNumbersSpanningTrees1994}. Asymptotic Hamiltonicity in graphon random graphs was recently characterized in \cite{garbeHamiltonicityInhomogeneousRandom2026}.

In Sections~\ref{sec:introLimit} and \ref{sec:introBootstrap}, we foreshadow our main contributions in some more detail and review related literature for the limiting and bootstrap theory of generalized U-statistics, respectively. In Section~\ref{sec:orga}, we give an outline of the paper and some required notation is provided in Section~\ref{sec:notation}.

\subsection{Limiting theory}\label{sec:introLimit}

To describe the resulting limits, we first group the aforementioned coarse projections of kernels $f_n \in L^2(\mathcal{S}^{(n)}_{[k_n]},\mu^{(n)}_{[k_n]})$ in the generalized Hoeffding decomposition by their support. The coarse projection $f_{n,A}^0$ depends on the coordinates supported on a set $A\subseteq \{1,\dots,k_n\}$ and is defined to be orthogonal to functions supported on proper subsets of $A$. Then, grouping by support size gives
\begin{align}
    f_n&=\sum_{j=0}^{k_n}f_{n,j}^0,
    \qquad
    f_{n,j}^0:=\sum_{\substack{A\subseteq[k_n]:\lvert A\rvert=j}}f_{n,A}^0, \label{eq:decompIntro}
\end{align}
where $f_{n,0}^0=\ev[Y_n(f_n;[k_n])]$. By the symmetry of $f_n$, $f^0_{n,A}$ with $\lvert A \rvert = j$ are relabelings of $f^0_{n,[j]}$. For ordinary U-statistics, this is the usual Hoeffding decomposition. A finer decomposition, introduced in Section~\ref{sec:decomposition}, splits each $f_{n,A}^0$ according to the partitions of $A$ and determines the Wiener chaos components of the limiting distribution.

\begin{example}[Two contributing projection orders]\label{ex:mixed-limit}
Let $(X_i)_{1 \leq i \leq n}$ and $(X_{ij})_{1 \leq i<j \leq n}$ be i.i.d., centered with unit variance. For $a,b,c\in\mathbb{R}$, take
\begin{align*}
    f_n(x_1,x_2,x_{12})
    &:=a n^{-1/2}(x_1+x_2)+b x_1x_2+c x_{12} = f^0_{n,\{1\}} + f^0_{n,\{2\}} + f^0_{n,\{1,2\}}
\end{align*}
where $f^0_{n,\{1\}} = an^{-1/2}x_1$, $f^0_{n,\{2\}} = an^{-1/2}x_2$ and $f^0_{n,\{1,2\}} = bx_1x_2 +cx_{12}$. Then,
Theorem~\ref{thm:triangularGenU} gives
\begin{align*}
    n^{-1}S_n^2(f_n)
    &\overunderset{D}{n\to\infty}{\longrightarrow}
    aZ_1+\frac b2(Z_1^2-1)+\frac c{\sqrt2}Z_2,
\end{align*}
where $Z_1,Z_2$ are independent standard Gaussians. The first coarse projection $f_{n,1}^0 = f^0_{n,\{1\}} + f^0_{n,\{2\}}$ gives $aZ_1$, while the second $f_{n,2}^0 = f^0_{n,\{1,2\}}$ gives both a second Wiener chaos term and a Gaussian term. If $a = 0$, then $f_n=f$ is fixed and only $f_{n,2}^0$ contributes to the limit, aligning with the results of \cite{jansonGaussianHilbertSpaces1997,jansonAsymptoticDistributionsGeneralized1991}.
\end{example}

Our main result, Theorem~\ref{thm:triangularGenU}, identifies such joint limits from strong $L^2$-convergence in the sense of \cite{kuwaeConvergenceSpectralStructures2003,kuwaeVariationalConvergenceMetric2008} of the lower order normalized canonical projections $f_{n,[j]}^0$. For every $j\in\{0\}\cup[m]$, $m\in\mathbb{N}_0\cup\{\infty\}$, we require
\begin{align}
    r_n n^{j/2}\binom{n-j}{k_n-j}f_{n,[j]}^0
    &\ksconv{\psi_{n,[j]}}f_{[j]}^0. \label{eq:introNormConv}
\end{align}
Here, following \cite{kuwaeConvergenceSpectralStructures2003,kuwaeVariationalConvergenceMetric2008}, the maps $\psi_{n,[j]}: \mathcal{S}^{(n)}_{[j]} \to \mathcal{S}_{[j]}$ embed sufficiently smooth approximants of $f_{[j]}^0$ into $\mathcal{S}^{(n)}_{[j]}$, which enables comparing $f_{n,[j]}^0$ and $f_{[j]}^0$ in an $L^2$-sense. We show that taking limits this way commutes with the operators associated with the coarse and fine projections, as long as the maps $\psi_{n,[j]}$ preserve the product structure of the kernel spaces (Proposition~\ref{prop:KSforDecomp}). 

Following \cite[Chapter~11.3]{jansonGaussianHilbertSpaces1997}, we denote by $J_{(j)}^1$ the limiting operator of Definition~\ref{def:J1}, which is essentially a sum of multiple Wiener--It\^o integrals in the fine decomposition of the limiting kernels $f^0_{[j]}$ in \eqref{eq:introNormConv}. Under a bound on the second moment of the contribution to $r_nS^{k_n}_n(f_n)$ of coarse projections above order $m$ for $m< \infty$, or above a cutoff $M$ tending to infinity for $m=\infty$, the resulting limit is
\begin{align}
    r_nS_n^{k_n}(f_n)
    &\overunderset{D}{n\to\infty}{\longrightarrow}
    \sum_{j=0}^{m}\frac1{j!}J_{(j)}^1(f_{[j]}^0). \label{eq:limitingDistIntro}
\end{align}
If $m=\infty$, the resulting limit series is $L^2$-convergent. 
The operators $J^1_{(j)}$ are constructed on a common Gaussian Hilbert space, preserving dependence between the components and different kernels, so the convergence holds jointly for finitely many statistics. Beyond the projection convergence in \eqref{eq:introNormConv} and the tail assumption, no moments above order two are required. On fixed spaces with identity maps, the strong $L^2$-convergence along $\psi_{n,[j]}$ reduces to ordinary $L^2$-convergence, recovering the classical fixed-kernel theory \cite{jansonGaussianHilbertSpaces1997,jansonAsymptoticDistributionsGeneralized1991} up to some topological assumptions. The fixed-order theorem underlying the proof of our main theorem does also cover the weighted asymmetric statistics of \cite{jansonGaussianHilbertSpaces1997} (Theorem~\ref{thm:triangularGeneral}).

Convergence to Gaussians for sample-size-dependent kernels is implicit in the normal approximation results for generalized U-statistics of \cite{temcinasMultivariateCentralLimit2024,temcinasGoodnessoffitCountStatistics2026,zhangBerryEsseenBounds2022}. The explicit dependence on $k_n$ in the bounds in \cite{zhangBerryEsseenBounds2022} also allows for growing kernel order. 
For quantitative de Jong theorems concerning Gaussian and
centered Gamma approximation of degenerate U-statistics, see,
e.g., \cite{doblerQuantitativeJongTheorems2017,
doblerGammaSteinEquation2018}. Gaussian universality results such as
\cite{huangGaussianUniversalityApproximately2025} approximate
(U-)statistics by polynomials of Gaussian random variables,
but need not identify the limiting distribution.
For polynomial chaos expansions, tail conditions similar to ours
appear both in a criterion for asymptotic normality
\cite{caravennaGaussianLimitsSubcritical2022} and in \cite{caravennaPolynomialChaosScaling2016}, where limiting Wiener chaos expansions are identified through $L^2$-convergence of rescaled kernels.

For ordinary U-statistics with sample-size-dependent kernels, degenerate kernels may also produce Gaussian limits \cite{bhattacharyaClassUstatisticsAsymptotic1992,jammalamadakaLimitTheoremsTriangular1986,loweCentralLimitTheorem2021,rubinAsymptoticDistributionSymmetric1980}. Meanwhile our assumptions identify the regime in which the structure of the classical fixed-kernel limits persists under
sample-size dependence. The strong $L^2$-convergence we use retains the non-Gaussian limits at fixed
orders greater than one, so degenerate ordinary U-statistics with fixed kernel order may not exhibit Gaussian limits in our regime. Asymptotic normality for ordinary U-statistics of growing order, often called infinite-order U-statistics \cite{freesInfiniteOrderUStatistics1989}, is studied in \cite{diciccioCLTUstatisticsGrowing2022,mentchQuantifyingUncertaintyRandoma,minskerUstatisticsGrowingOrder2023} among others. 
A similar form of limit as in \eqref{eq:limitingDistIntro} with $m=\infty$ appears for symmetric statistics, which cover ordinary, fixed kernel U-statistics, in \cite{dynkinSymmetricStatisticsPoisson1983}.

Growing kernel order can also give lognormal limits, as shown for elementary symmetric polynomials in \cite{vanesElementarySymmetricPolynomials1988}, random permanents in \cite{rempalaLimitTheoremsRandom2004} and for certain size-$n$ subgraph counts in Erd\H{o}s--R\'enyi random graphs in \cite{gaoTransitionLimitingDistributions2016,jansonNumbersSpanningTrees1994}. Corollary~\ref{cor:wickAnalyticLimits} specializes \eqref{eq:limitingDistIntro} with $m=\infty$ to limits that are Wick analytic functions of first and second Wiener chaos, when the limiting kernels $f^0_{[j]}$ are weighted sums of products of one- and two-argument functions as in \eqref{eq:defWickExpLimitKernel}. This includes Wick exponentials and thereby recovers the lognormal limits of \cite{rempalaLimitTheoremsRandom2004,vanesElementarySymmetricPolynomials1988}. We also rely on it for the results on growing cycle counts.

\subsection{Bootstrap}\label{sec:introBootstrap}
To approximate the generally unknown joint limits in \eqref{eq:limitingDistIntro}, we propose consistent multiplier and Efron bootstraps, under the
population assumptions of our limit theorem and additional
approximation conditions. These two bootstraps serve complementary purposes: The multiplier bootstrap uses estimates of projection kernel evaluations at observed tuples and can therefore be available 
when the sample is latent. In contrast, Efron resampling requires the families of the sample to be observed and access to the kernel or a sufficiently consistent estimator.

Our multiplier theorem (Theorem~\ref{thm:oracleMultiplierConsistency}) extends multiplier methods for ordinary degenerate U-statistics \cite{dehlingRandomQuadraticForms1994,huskovaConsistencyGeneralizedBootstrap1993,leuchtDegenerateUVstatistics2012} to generalized U-statistics by assigning multiplier functions to the fine projections. In particular, these need not factor into individual weights, which is unique to the generalized setting. For ordinary U-statistics, the functions reduce to products of multipliers. We refer to this as singleton multipliers, which leads to the fine projections combining into coarse projections. For i.i.d.\ centered, unit-variance multipliers $\xi_1,\dots,\xi_n$ independent of the sample, the singleton multiplier statistic is
\begin{align}
    \widehat{T}_n^{\mathrm{s},*} = \sum_{j=0}^{\min\{k_n,m\}}\binom{n-j}{k_n-j}
    \sum_{1\leq i_1<\cdots<i_j\leq n}
    \widehat{Y}_n(f_{n,[j]}^0;\mathbf i)\prod_{a=1}^j\xi_{i_a},
\end{align}
where $\widehat{Y}_n(f_{n,[j]}^0;\mathbf i)$ denotes an estimate of $Y_n(f_{n,[j]}^0;\mathbf i)$. It may be obtained by evaluating a possibly estimated kernel $f^0_{n,[j]}$ or by estimating the evaluation directly. Theorem~\ref{thm:singletonMultiplierGenU} gives consistency under an in-sample mean-square bound on the estimation errors. For degenerate ordinary U-statistics of order two, this recovers the i.i.d.\ weighted bootstrap of \cite{dehlingRandomQuadraticForms1994,huskovaConsistencyGeneralizedBootstrap1993}. 

The Efron bootstrap (Theorem~\ref{thm:efronBootstrap}) resamples independently from the empirical laws of the observed $k_n$ families. The decomposition in \eqref{eq:decompIntro} is now taken under these laws, which need not preserve population degeneracy. For a fixed kernel with $f^0_{j}=0$ a.s. for $0 \leq j<m$, the bootstrap kernel is
$\widehat f_n-\sum_{j=0}^{m-1}P_{n,j}^{\mathrm{e},0}\widehat f_n$,
where $P_{n,j}^{\mathrm{e} ,0}$ is the $j$-th order coarse projection under the empirical product law. Thus, centering by the bootstrap expectation suffices for $m=1$, while degenerate cases generally require further projection corrections. The general theorem requires empirical strong $L^2$-convergence in probability of the normalized bootstrap projections and an empirical tail condition. For ordinary U-statistics with fixed kernels, this yields consistency in probability under the diagonal moment condition of \cite[Theorem~2.4]{arconesBootstrapStatistics1992}. 

Both bootstrap theorems permit growing kernel order, extending beyond particular statistics such as the elementary symmetric polynomials in \cite{vanesCrossroadResamplingPlans2000}. For fixed kernel order, Proposition~\ref{prop:normalizationOrderSelection} consistently selects the normalization $n^{m/2-k}$ from the data, extending degeneracy-selection ideas in \cite{chatterjeeHigherorderGraphonTheory2026,menzelBootstrapClusterDependenceTwo2021a}. Substituting the selected normalization into the bootstrap statistic preserves bootstrap consistency under the respective assumptions. In particular, for fixed, centered kernels, Corollary~\ref{cor:singletonKernelEvaluations} constructs the estimates $\widehat{Y}_n(f_{n,[j]}^0;\mathbf i)$ in the singleton multiplier bootstrap from observed kernel evaluations and consistently selects the normalization.

The Aldous--Hoover--Kallenberg representation \cite{kallenbergProbabilisticSymmetriesInvariance2005} also connects this framework to jointly exchangeable arrays, whose (off-diagonal) means are generalized U-statistics conditional on a common random variable. Empirical-process and bootstrap theory for these arrays is given in \cite{daveziesEmpiricalProcessResults2021,menzelBootstrapClusterDependenceTwo2021a}.

\subsection{Organization}\label{sec:orga}
In Section~\ref{sec:decomposition}, we introduce the generalized Hoeffding decomposition. Section~\ref{sec:varying-L2} covers strong $L^2$-convergence on varying spaces as relevant to our kernels. In Section~\ref{sec:limiting}, we give the main theorem and applications, in particular to cycle counts. In Section~\ref{sec:resampling}, we consider multiplier and Efron bootstrap procedures. All proofs are deferred to Section~\ref{sec:proofs}.

\subsection{Notation}\label{sec:notation}
We write $[n]=\{1,\dots,n\}$, $[0]=\emptyset$, $[\infty]=\mathbb{N}=\{1,2,\dots\}$, $\mathbb{N}_0 = \mathbb{N} \cup \{0\}$ and $(n)_j=n(n-1)\cdots(n-j+1)$, with $(n)_0=1$. Empty sums and products are zero and one, respectively. All $L^2$-spaces are real-valued and take norms $\lVert \cdot \rVert_{L^2(\cdot)}$ and sometimes just denoted by $\lVert \cdot \rVert_2$. Orthogonality with respect to the inner product $\langle \cdot,\cdot\rangle$ of $L^2$ is denoted $\perp$. We use the usual definitions for $o,O,o_{\mathbb{P}},O_{\mathbb{P}}$ and
 write $a_n\asymp b_n$ if $cb_n\leq |a_n|\leq Cb_n$ eventually
for some $0<c\leq C<\infty$. Unlabelled limits are taken as $n\to\infty$. By convention, conditional expectations with empty condition are ordinary expectations.

\section{The generalized Hoeffding decomposition}
\label{sec:decomposition}

We recall the generalized Hoeffding decomposition of \cite[Chapter~11.3]{jansonGaussianHilbertSpaces1997}\footnote{Note that \cite{jansonAsymptoticDistributionsGeneralized1991} and other works use a different adaptation of the Hoeffding decomposition which indexes by subgraphs of the $k$-clique.}, which uses the following two levels of orthogonal decomposition. Coarse projections group terms by the vertex set on which they depend. Fine projections further decompose these to determine the chaos structure of the limit random variable. To formalize this, some prerequisites on partial partitions are needed (Section~\ref{sec:patialPartitions}). We then describe the generalized Hoeffding decomposition through its subspaces, their product bases and conditional-expectation representations (Section~\ref{sec:ReallyDecomposition}).

\subsection{Partial partitions}\label{sec:patialPartitions}

    We recall the definition of partial partitions and their associated Möbius function. 
    
    \begin{definition}[Partial and full partitions]\label{def:partitions}
        A \emph{partial partition} $\mathcal{A}=\{A_1,\dots,A_p\}$ of $[k]$ for $k \in \mathbb{N}_0$ is a collection of $0 \leq p \leq k$ nonempty, pairwise disjoint subsets of $[k]$. We denote the set of all partial partitions of $[k]$ by $\Pi_{\leq k}([k])$. The sets $A_j, j\in [p]$ are the \emph{blocks} of $\mathcal{A}$ and $\cup \mathcal{A}:= \bigcup_{A \in \mathcal{A}}A$ its \emph{support}. If $\cup \mathcal{A}=[k]$, $\mathcal{A}$ is called a \emph{(full) partition} of $[k]$ and $\Pi_k([k]):=\{\mathcal{A}\in \Pi_{\leq k}([k]): \cup \mathcal{A}=[k]\}$ for $k \geq 1$ and $\Pi_0(\emptyset)=\{\emptyset\}$. 
        
        For partial partitions $\mathcal{A},\mathcal{B} \in \Pi_{\leq k}([k])$, we define the following relation 
        \begin{align*}
            \mathcal{B} \preceq \mathcal{A} \Longleftrightarrow \text{for all } B \in \mathcal{B} \text{ there exists } A \in \mathcal{A} \text{ such that } B \subseteq A,
        \end{align*}
        and say that $\mathcal{B}$ is a \emph{refinement} of $\mathcal{A}$.
        Similarly, the relation $\prec$ excludes the case of equality.
        
        We denote the \emph{singleton partition} of the support $S\subseteq [k]$ by $\widehat{0}_S:=\{\{s\}: s \in S\}$ and the restriction of $\mathcal{A}$ to the support $S$ by $\mathcal{A}|_S:=\{A\cap S:A\in\mathcal{A},\ A\cap S\neq\emptyset\}$.
    \end{definition}
        Hence, $(\Pi_{\leq k}([k]),\preceq)$ forms a finite partially ordered set. Its Möbius function \cite[Chapter~3.7]{stanleyEnumerativeCombinatoricsVolume2012} is given below.
    
    \begin{lemma}[Möbius function of the partial partitions]\label{lem:moebius}
        For $\mathcal{A},\mathcal{B} \in \Pi_{\leq k}([k])$ with $\mathcal{B} \preceq \mathcal{A}$, the Möbius function of $\Pi_{\leq k}([k])$ is given by
        \begin{align*}
        \widetilde{m}(\mathcal{B},\mathcal{A}) := \begin{cases}
            (-1)^{|\cup\mathcal{A}\setminus \cup \mathcal{B}|}m(\mathcal{B},\mathcal{A}|_{\cup \mathcal{B}}), \qquad &\text{if }\{a\}\in\mathcal{A}\text{ for every }a\in\cup\mathcal{A}\setminus\cup\mathcal{B}\\
            0, \qquad &\text{otherwise}.
        \end{cases}
        \end{align*}
        Here, for $\mathcal{B} \preceq \mathcal{C}$ with $\cup \mathcal{B}=\cup \mathcal{C}$, $m(\mathcal{B},\mathcal{C}):=(-1)^{\lvert \mathcal{C}\rvert -\lvert \mathcal{B}\rvert}\prod_{C \in \mathcal{C}} (b_C-1)!$ and $m(\emptyset,\emptyset):=1$ is the Möbius function of $\Pi_{\lvert \cup \mathcal{B}\rvert}(\cup \mathcal{B})$ with $b_C:= \lvert \{B \in \mathcal{B}: B \subseteq C \}\rvert$.
    \end{lemma}

\subsection{The generalized Hoeffding decomposition}\label{sec:ReallyDecomposition}

We consider the finite product space $L^2(\mathcal{S}_{[k_n]}^{(n)},\mu^{(n)}_{[k_n]})$ as in Definition~\ref{def:genU} and suppress its (possible) dependence on $n$ for now. 

\begin{definition}[Subspaces and their orthogonal complements, \textnormal{\cite[Chapter~11.3]{jansonGaussianHilbertSpaces1997}}] \label{def:subspaces}
    For a subset $A \subseteq [k]$, let $M_{A} \subseteq L^{2}(\mathcal{S}_{[k]},\mu_{[k]})$ denote the closed subspace of all functions depending only on the coordinates $(x_{B})_{\emptyset \neq B \subseteq A}\in \mathcal{S}_A$. $M_{\emptyset}$ is the space of constants. Further, we define
    \begin{align*}
      M^{0}_{A}
      &:= \{f \in M_{A} : f \perp g  \text{ for all } g \in M_{B}, B \subsetneq A\},\\
      \widetilde{M}^{0}_{A} &:= \bigl\{f \in M^{0}_{A} : f \perp gh
        \text{ for all } g \in M^{0}_{B},\, h \in M^{0}_{A \setminus B},\,
        \emptyset \neq B \subsetneq A\bigr\},
    \end{align*}
    where $gh$ denotes the product of functions. 
    For a partial partition $\mathcal{A} \preceq \{[k]\}$, let
    $\widetilde{M}^{0}_{\mathcal{A}}$ be the closed linear span of
    $\prod_{A \in \mathcal{A}}\widetilde{M}^{0}_{A} = \big\{ \prod_{A \in \mathcal{A}} f_A : f_A \in \widetilde{M}^0_{A}\big\}$, i.e., the tensor product space of $\big\{\widetilde{M}^0_{A}\big\}_{A \in \mathcal{A}}$. Note that $\widetilde{M}^0_{\{A\}} = \widetilde{M}^0_A$ for sets $\emptyset \neq A \subseteq [k]$.
\end{definition}

In the space $M_A^0$, all functions supported on proper subsets of $A$ are removed from $M_A$. The smaller space $\widetilde{M}_A^0$ also removes functions that are products over non-trivial splits of $A$. Since disjoint blocks involve independent coordinates, the product space $\widetilde{M}_{\mathcal{A}}^0$ is naturally the tensor product of its block spaces.

Now, we construct an orthonormal basis of $L^{2}(\mathcal{S}_{[k]},\mu_{[k]})$. For this purpose, for all $\ell \in [k]$, let $\{\phi_{i}^{\ell}\}_{i \in \mathcal{I}_{\ell}}$ be an orthonormal basis of $L^{2}(\mathcal{S}_{\ell}, \mu_{\ell})$ with $\phi_{0}^{\ell} \equiv 1$. We write $\mathbf{i}= (i_B)_{\emptyset \neq B \subseteq [k]}$, where $i_B \in \mathcal{I}_{\lvert B \rvert}$. Then, for an element $(x_B)_{\emptyset\neq B\subseteq[k]} \in \mathcal{S}_{[k]}$, we define the functions
\begin{align}
    \phi_{\mathbf{i}}((x_B)_{\emptyset\neq B\subseteq[k]})
    &:=\prod_{\emptyset\neq B\subseteq[k]}\phi_{i_B}^{\lvert B\rvert}(x_B),
    \qquad
    \mathbf{i}\in\mathcal{I}:=\prod_{\emptyset\neq B\subseteq[k]}\mathcal{I}_{\lvert B\rvert}, \label{eq:basisFunctions}
\end{align}
which form an orthonormal basis of $L^2(\mathcal{S}_{[k]},\mu_{[k]})$. 

Subsets of this basis form bases for the subspaces defined in Definition~\ref{def:subspaces}. To characterize these subsets, we introduce the notion of support graphs. 

\begin{definition}[Support graph, \textnormal{\cite[Chapter~11.3]{jansonGaussianHilbertSpaces1997}}]
\label{def:support-graph}
The \emph{support graph} $\supp(\mathbf{i})$ of an index $\mathbf{i} \in \mathcal{I}$
has vertex set $\bigcup_{\emptyset \neq B \subseteq [k]:i_B\neq0}B$. Two distinct vertices $j,j'$ are connected by an edge if and only if there is a set $\emptyset \neq B \subseteq [k]$ with $i_B \neq 0$ such that $j,j' \in B$. 
\end{definition}

The following lemma characterizes the subspaces of Definition~\ref{def:subspaces} using the basis from \eqref{eq:basisFunctions}. For $\emptyset \neq A \subseteq [k]$, define $\mathcal{I}^0_{A} := \{\mathbf{i} \in \mathcal{I}: V(\supp(\mathbf{i}))=A  \text{ and } \supp(\mathbf{i}) \text{ is connected}\}$ and $\widetilde{\mathcal{I}}^0_{\mathcal{A}} := \{\mathbf{i} \in \mathcal{I}: \supp(\mathbf{i}) \text{ has connected components }A_{1}, \dots, A_{p}\}$. 

\begin{lemma}[\textnormal{\cite[Chapter~11.3]{jansonGaussianHilbertSpaces1997}}]
\label{lem:ONB}
For $ \emptyset \neq A \subseteq [k]$, $\emptyset \preceq\mathcal{A} \preceq \{[k]\}$, orthonormal bases for $M_{A}$, $M^{0}_{A}$, $\widetilde{M}^{0}_{A}$ and $\widetilde{M}^{0}_{\mathcal{A}}$ are given by the set of all $\phi_{\mathbf{i}}$ such that $V(\supp(\mathbf{i})) \subseteq A$, $V(\supp(\mathbf{i})) = A$, $\mathbf{i}\in \mathcal{I}^0_{A}$ and $\mathbf{i} \in \widetilde{\mathcal{I}}^0_{\mathcal{A}}$, respectively. 
\end{lemma}

We are now ready to give the characterization of the generalized Hoeffding decomposition with its three different representations. For a closed linear subspace $S\subseteq L^2(\mathcal{S}_{[k]},\mu_{[k]})$, let $P_S$ denote the orthogonal projection onto $S$.

\begin{prop}[Generalized Hoeffding Decomposition]\label{prop:decomp}
    Under the preceding definitions, we have
    \begin{align*}
        L^{2}(\mathcal{S}_{[k]},\mu_{[k]}) &= \bigoplus_{\emptyset \subseteq A \subseteq [k]} M^{0}_A \quad \text{ and } \quad L^{2}(\mathcal{S}_{[k]},\mu_{[k]}) = \bigoplus_{\emptyset \preceq \mathcal{A} \preceq \{[k]\}} \widetilde{M}^{0}_{\mathcal{A}}.
    \end{align*}
    For $\emptyset \subseteq A \subseteq [k]$, the corresponding \emph{coarse projection} of $f \in L^2(\mathcal{S}_{[k]},\mu_{[k]})$ is
     \begin{align*}
        f^0_{A} :=P_{M^0_{A}}f = \sum_{ \emptyset \subseteq B \subseteq A}(-1)^{\lvert A\rvert-\lvert B\rvert}\ev\left[f\middle|\big(X^{(\lvert S \rvert)}_S\big)_{\emptyset \neq S \subseteq B}\right] = \sum_{\mathbf{i} \in \mathcal{I}: V(\mathrm{supp}(\mathbf{i}))=A} \ev[ f \phi_{\mathbf{i}} ]\phi_{\mathbf{i}},
    \end{align*}
    where the last series converges in $L^2(\mathcal{S}_{[k]},\mu_{[k]})$.
    
    For $\emptyset \preceq \mathcal{A} \preceq \{[k]\}$, the corresponding \emph{fine projection} of $f \in L^2(\mathcal{S}_{[k]},\mu_{[k]})$ is
     \begin{align*}
        \widetilde{f}^0_{\mathcal{A}} :=P_{\widetilde{M}^0_{\mathcal{A}}}f = \sum_{ \emptyset \preceq \mathcal{B} \preceq \mathcal{A}}\widetilde{m}(\mathcal{B},\mathcal{A})\ev\left[ f \middle| \big(X^{(\lvert S \rvert)}_{S}\big)_{\emptyset \neq S \subseteq B \in \mathcal{B}}\right] = \sum_{\mathbf{i} \in \widetilde{\mathcal{I}}^0_{\mathcal{A}}} \ev[ f \phi_{\mathbf{i}} ]\phi_{\mathbf{i}},
    \end{align*}
    where the last series converges in $L^2(\mathcal{S}_{[k]},\mu_{[k]})$.
\end{prop}

The notation $S\subseteq B\in\mathcal{B}$ means that $S \subseteq B$ for some $B\in \mathcal{B}$. 

Note that grouping fine projections by their support gives the coarse projection indexed by that support: $f_A^0=\sum_{\cup\mathcal{A}=A}\widetilde{f}_{\mathcal{A}}^0$. This is easily seen from Definition~\ref{def:subspaces} or Lemma~\ref{lem:ONB}. Sometimes we further group by the \emph{size} of the support and define 
\begin{align}
    f_j^0:=\sum_{\substack{A\subseteq[k]: \lvert A\rvert=j}}f_A^0 \in  M_j^0:=\bigoplus_{\substack{A\subseteq[k]: \lvert A\rvert=j}}M_A^0.
\end{align}
We often refer to the support size $j$ as \emph{order} and call $f_{[j]}^0$ the \emph{canonical coarse projection of order} $j$, if $f$ is symmetric. In particular, we have $f=\sum_{j=0}^k f_j^0$ and $f_0^0=\ev[f]$. 

If $f$ depends only on singleton coordinates $(x_j)_{j \in [k]} \in \mathcal{S}_1^k$, all fine projections indexed by non-singleton partitions vanish. Then, the coarse and fine decompositions coincide and both reduce to the usual Hoeffding decomposition.

The coarse decomposition gives the following decomposition for the second moment of generalized U-statistics.
\begin{lemma}\label{lem:varDecompMain}
    For symmetric $f \in L^2(\mathcal{S}_{[k]}, \mu_{[k]})$, we have
\begin{align*}
    \ev\!\left[\lvert S_n^k(f)\rvert^2\right]
    =\binom{n}{k}\sum_{j=0}^k\binom{n-j}{k-j}
    \lVert f_{j}^0\rVert_{L^2(\mu_{[k]})}^2
    =\sum_{j=0}^k\binom{n}{j}\binom{n-j}{k-j}^2
    \lVert f_{[j]}^0\rVert_{L^2(\mu_{[j]})}^2.
\end{align*}
\end{lemma}

For a nonzero, symmetric and centered kernel, following \cite{jansonAsymptoticDistributionsGeneralized1991}, the least $j\geq1$ with $f_j^0\neq0$ is called its \emph{principal degree} and the associated $f_j^0$ is the \emph{principal part}. 

In Section~\ref{sec:limiting}, we will see that the partial partitions in the index describe the limit behavior of $\widetilde{f}^0_{\mathcal{A}}$ in two aspects: The support size $\lvert \cup \mathcal{A}\rvert$ often determines the rate and the number of blocks $\lvert \mathcal{A}\rvert$ determines the order of the Wiener chaos the limiting variable lies in. 

For $f_n \in L^2(\mathcal{S}_{[k_n]}^{(n)},\mu^{(n)}_{[k_n]})$, we use
the notation established here with an additional index $n$, writing
\begin{align}
    f_n
    &=\sum_{j=0}^{k_n}f_{n,j}^0,
    \qquad
    f_{n,j}^0:=P_{M_{n,j}^0}f_n,
    \qquad
    f_{n,A}^0:=P_{M_{n,A}^0}f_n,
\end{align}
and analogously for the fine projections.

\section{Strong $L^2$-convergence on varying spaces}
\label{sec:varying-L2}
Both the kernel spaces and their laws in Definition~\ref{def:genU} may depend on the sample size $n$. To compare kernels on these spaces, we specialize the 
notion of strong $L^2$-convergence for maps with varying domain of \cite{kuwaeConvergenceSpectralStructures2003,kuwaeVariationalConvergenceMetric2008} to our setting.

\subsection{Measure approximations and strong $L^2$-convergence}
\label{sec:KS-definitions}

Throughout this section, following \cite{kuwaeVariationalConvergenceMetric2008}, let
$(M_n,d_n,\mu_n)$, $n\in\mathbb{N}$, and $(M,d,\mu)$ be locally compact
Polish metric measure spaces equipped with fully supported Borel probability
measures. Let $C_{\mathrm{b}}^{\mu}(M)$ denote the class of bounded Borel functions mapping from $M$ to $\mathbb{R}$, whose discontinuity sets have $\mu$-measure zero. For a measurable $g_n:M_n \to M$, we define the push-forward measure of $\mu_n$ by $g_n$ to be the measure $(g_n)_\#\mu_n$ with $(g_n)_\#\mu_n(B) := \mu_n(g_n^{-1}(B))$ for $B \in\mathfrak{B}(M)$, where $\mathfrak{B}(M)$ are the Borel sets on $M$. We denote weak convergence of measures by $\Rightarrow$.

\begin{definition}[Measure approximation]
\label{def:measure_approximation}
A sequence of everywhere-defined Borel-measurable maps
$\psi_n:M_n\to M$ is called a \emph{measure approximation}, if $\int_{M_n}h\circ\psi_n\,\mathrm{d}\mu_n
    \underset{n \to \infty}{\longrightarrow}
    \int_M h\,\mathrm{d}\mu$ for every $h\in C_{\mathrm b}^{\mu}(M)$, i.e., $(\psi_n)_{\#}\mu_n\Rightarrow\mu$.
\end{definition}

On varying spaces, this strong $L^2$-convergence notion compares $f_n$ with approximations to $f$ in $C^{\mu}_{\text{b}}(M)$, embedded into $(M_n,\mu_n)$ using the measure approximations $\psi_n$.

\begin{definition}[Strong $L^2$-convergence on varying spaces]
\label{def:L2Convergence}
Let $f_n\in L^2(M_n,\mu_n)$, $n\in\mathbb{N}$, $f\in L^2(M,\mu)$ and let $\psi_n$ be a measure approximation. We write $f_n\ksconv{\psi_n}f$ and say $f_n$ \emph{converges to $f$ along $\psi_n$ in the strong $L^2$-sense}, if there exist 
$\widetilde f_r \in C_{\mathrm b}^{\mu}(M)$ such that
\begin{align*}
    \big\lVert \widetilde f_r-f\big\rVert_{L^2(\mu)}
    \underset{r \to \infty}{\longrightarrow} 0, \quad  \text{ and }  \quad \lim_{r\to\infty}\limsup_{n\to\infty}
    \big\lVert f_n-\widetilde f_r\circ\psi_n \big\rVert_{L^2(\mu_n)}&=0.
\end{align*}
\end{definition}

Ordinary strong $L^2$-convergence is recovered for $(M_n,\mu_n)=(M,\mu)$ and $\psi_n=\mathrm{id}_M$ for all $n \in \mathbb{N}$. 

\begin{remark} [Comparison with the definition of \cite{kuwaeVariationalConvergenceMetric2008}]
\label{rem:KS-equivalent-definition}
Since $\psi_n$ is defined everywhere, $(\psi_n)_{\#}\mu_n$ and $\mu$ are probability measures. Vague convergence is then equivalent to weak convergence \cite[Theorem~30.8]{bauerMeasureIntegrationTheory2001}, so the measure approximation condition in Definition~\ref{def:measure_approximation} agrees with Definition~2.4 of \cite{kuwaeVariationalConvergenceMetric2008}. Furthermore, enlarging the approximating class from $C_{\mathrm c}(M)$, used in \cite{kuwaeVariationalConvergenceMetric2008}, to
$C_{\mathrm b}^{\mu}(M)$ is admissible, using the measure approximation property and density of both classes.
\end{remark}

The following lemma collects some useful properties that are either taken from \cite[Theorem~3.27]{kuwaeVariationalConvergenceMetric2008} or direct consequences thereof.

\begin{lemma}[Properties of strong $L^2$-convergence] \label{lem:KS-properties}
Let $f_n,g_n\in L^2(M_n,\mu_n)$,
$f,g\in L^2(M,\mu)$ and $\psi_n$ be a measure approximation.
\begin{longlist}
    \item If $h\in C_{\mathrm b}^{\mu}(M)$, then $h\circ\psi_n\ksconv{\psi_n}h$.
    \item The limits are unique, and $f_n\ksconv{\psi_n}0$ if and only if $\lVert f_n\rVert_{L^2(\mu_n)}\to0$.
    \item If $f_n\ksconv{\psi_n}f$, $g_n\ksconv{\psi_n}g$, $a_n\to a \in \mathbb{R}$ and $b_n \to b \in \mathbb{R}$, then $a_nf_n+b_ng_n\ksconv{\psi_n}af+bg$.
    \item If $f_n\ksconv{\psi_n}f$ and $g_n\ksconv{\psi_n}g$, then $\left\lVert f_n-g_n\right\rVert_{L^2(\mu_n)}
        \underset{n \to \infty}{\longrightarrow}
        \left\lVert f-g\right\rVert_{L^2(\mu)}$, in particular $\left\lVert f_n\right\rVert_{L^2(\mu_n)}
        \underset{n \to \infty}{\longrightarrow}
        \left\lVert f\right\rVert_{L^2(\mu)}$.
    \item If $f_n\ksconv{\psi_n}f$ and $g_n\ksconv{\psi_n}g$, then $\left\langle f_n,g_n\right\rangle_{L^2(\mu_n)} \longrightarrow \left\langle f,g\right\rangle_{L^2(\mu)}$.
\end{longlist}
\end{lemma}

\subsection{Kernel spaces and generalized Hoeffding decomposition}
\label{sec:KSforKernel}

 In accordance with the topological assumptions of Section~\ref{sec:varying-L2}, we will derive our results under the following assumption. 
 
\begin{assumption}[Topology and measure approximations]
\label{assum:spaces}
Let $\ell_{\max}\in\mathbb{N}_0\cup\{\infty\}$.
For every $n\in\mathbb{N}$ and $\ell\in[k_n]$, let
$\mathcal{S}_{\ell}^{(n)}$ be a locally compact Polish space with a fully supported Borel probability measure
$\mu_{\ell}^{(n)}$.

For every $\ell\in[\ell_{\max}]$, suppose that $\ell\leq k_n$ eventually
and that there is a locally compact Polish space
$\mathcal{S}_{\ell}$ with a fully supported Borel
probability measure $\mu_{\ell}$ and a measure approximation
$\psi_{n,\ell}:\mathcal{S}_{\ell}^{(n)}\to\mathcal{S}_{\ell}$.
\end{assumption}

Under Assumption~\ref{assum:spaces}, for each finite $A\subseteq\mathbb{N}$ with
$\lvert A\rvert\leq \ell_{\max}$ and sufficiently large $n$, we define
\begin{align}
    \psi_{n,A}:\mathcal{S}^{(n)}_A\to\mathcal{S}_A,
    \qquad
    \psi_{n,A}\big((x_B)_{\emptyset\neq B\subseteq A}\big)
    &:=\big(\psi_{n,\lvert B\rvert}(x_B)\big)_{\emptyset\neq B\subseteq A}.
    \label{eq:productMeasureApprox}
\end{align}
For $A=\emptyset$ the map is unique. The finite product structures of $(\mathcal{S}_A^{(n)},\mu^{(n)}_A)$ and $(\mathcal{S}_A,\mu_A)$ imply that $\psi_{n,A}$ is a measure approximation. This factorwise form of the measure approximation is needed to preserve the decomposition identified in Section~\ref{sec:decomposition}.

This setup, for instance, allows for vectors of growing length $d_n$ as inputs to the kernel of the generalized U-statistic. 

\begin{example}[High-dimensional input]\label{ex:columnMap}
Let $\nu$ be a probability measure on $\mathbb{R}$ with mean
one and variance $\sigma^2\in(0,\infty)$ and let $d_n \in \mathbb{N}$ with $d_n\rightarrow \infty$.
On spaces
$(\mathcal{S}_1^{(n)},\mu_1^{(n)})=(\supp(\nu)^{d_n},\nu^{d_n})$,
consider the function $u_{n}(x):={d_n}^{-1/2}\sum_{a=1}^{d_n}(x_a-1)$. 

A natural way to compare $u_n(x)$ for different $n \in \mathbb{N}$ is to embed $L^2(\nu^{d_n})$ into $L^2(\nu^{\mathbb{N}})$ via the
coordinate projections $\pi_{d_n}:\supp(\nu)^{\mathbb{N}}\to \supp(\nu)^{d_n}$,
$\pi_{d_n}(x)=(x_1,\ldots,x_{d_n})$. However, for fixed $n$ and sufficiently large $m$,
\begin{align*}
    \lVert u_n\circ\pi_{d_n}-u_m\circ\pi_{d_m}
    \rVert_{L^2(\nu^{\mathbb{N}})}^2
    &=2\sigma^2\bigg(1-\frac{d_n^{1/2}}{d_m^{1/2}}\bigg)
    \underset{m\to\infty}{\longrightarrow}2\sigma^2.
\end{align*}
Thus $(u_n\circ\pi_{d_n})_n$ is not Cauchy in
$L^2(\nu^{\mathbb{N}})$.

Instead, we now consider the limiting space $(\mathcal{S}_1,\mu_1)=(\mathbb{R},\mathcal{N}(0,1))$ and let $\psi_{n,1}:\supp(\nu)^{d_n}\to\mathbb{R}$, $\psi_{n,1}(x):=\frac{1}{\sigma\sqrt{d_n}} \sum_{a=1}^{d_n}(x_a-1)$. By the central limit theorem, $(\psi_{n,1})_n$ is a
measure approximation. For $u(z):=\sigma z$ and $u_R:=u\boldsymbol{1}_{\{ \lvert u \rvert \leq R\}}$, we have $u_n=u\circ\psi_{n,1}$ and hence, by the measure
approximation property,
\begin{align*}
    \lVert u_n-u_R\circ\psi_{n,1}\rVert_{L^2(\nu^{d_n})}^2
    &=\sigma^2-\lVert u_R\circ\psi_{n,1}\rVert_{L^2(\nu^{d_n})}^2
    \underset{n\to\infty}{\longrightarrow}
    \lVert u-u_R\rVert_{L^2(\mu_1)}^2
    \underset{R\to\infty}{\longrightarrow}0.
\end{align*}
Thus, $u_n\ksconv{\psi_{n,1}}u$. In Section~\ref{sec:lognormal},
we show that $u_n$ arises as the normalized first coarse projection
of a random permanent and that its tensor powers approximate
all higher-order projections after suitable normalization.
\end{example}
 
Under the measure approximations in \eqref{eq:productMeasureApprox}, the orthogonal projection operator associated with the coarse or fine projections of a kernel $f_n \in L^2(\mathcal{S}^{(n)}_{[k]},\mu^{(n)}_{[k]})$ commutes with taking its strong $L^2$-limits.

\begin{prop}[Commutation of strong $L^2$-limit and decomposition]
\label{prop:KSforDecomp}
Under Assumption~\ref{assum:spaces} with $\ell_{\max}=k$, suppose that $f_n\in L^2(\mathcal{S}^{(n)}_{[k]},\mu^{(n)}_{[k]})$, $n\in \mathbb{N}$ and $f\in L^2(\mathcal{S}_{[k]},\mu_{[k]})$.
Then, we have
\begin{align*}
    f_n\ksconv{\psi_{n,[k]}}f \quad &\Longleftrightarrow\quad   \left[f_{n,A}^0
    \ksconv{\psi_{n,[k]}} f_{A}^0  \, \text{ for every } \, 
\emptyset\subseteq A \subseteq [k]\right],\\
\text{and }\quad f_n\ksconv{\psi_{n,[k]}}f \quad &\Longleftrightarrow\quad  \left[\widetilde f_{n,\mathcal{A}}^0
    \ksconv{\psi_{n,[k]}}
    \widetilde f_{\mathcal{A}}^0  \, \text{  for every  }\,
\emptyset\preceq\mathcal{A}\preceq\{[k]\}\right].
\end{align*}
\end{prop}

\section{Limiting theory}
\label{sec:limiting}

In this section, we give a limit theorem for the sample-size-dependent generalized U-statistics with growing kernel order introduced in Definition~\ref{def:genU}. We first give the limiting operator and the main limit theorem for generalized U-statistics (Section~\ref{sec:main-generalized-U-limit}). Then, we consider a consequence, which yields limits that are Wick analytic functions of first and second Wiener chaos (Section~\ref{sec:lognormal}). We then apply the main theorem to cycle counts (Section~\ref{sec:growing-cycles}). The result for weighted asymmetric statistics at the end of the section supplies the fixed-order limits used in the proof of the main theorem (Section~\ref{sec:weighted-limit}). 

Throughout, we will be working under Assumption~\ref{assum:spaces} and strong $L^2$-convergence is understood to be along $\psi_{n,A}$ as defined in Section~\ref{sec:KSforKernel} and using the same $\psi_{n,A}$ for different kernels in case of joint convergence.

\subsection{The main result for generalized U-statistics}
\label{sec:main-generalized-U-limit}

The main theorem allows $k_n\to \infty$. Its assumptions concern each fixed coarse projection and the combined second moment of the remaining orders. 

We denote by $\diamond$ the general Wick product of random variables with finite Wiener chaos decompositions (cf. \cite[Definition~3.2]{jansonGaussianHilbertSpaces1997}). We set $F^{\diamond 0}=1$.
For a permutation $\pi\in\mathfrak{S}_k$, let
$(f\circ\pi)((x_B)_B):=f((x_{\pi^{-1}(B)})_B)$. For $A\subseteq[k]$, choose $\pi_A$ mapping $[\lvert A\rvert]$ increasingly onto $A$. A function on $\mathcal{S}_A$ is then identified with the canonical kernel on $\mathcal{S}_{[\lvert A \rvert]}$ through $f\circ\pi_A$.

The limits will be represented using the following operator due to \cite[Chapter~11.3]{jansonGaussianHilbertSpaces1997}, which we assume throughout to be constructed on the same Gaussian Hilbert space. 

\begin{definition}[Limiting operator, \textnormal{\cite[Chapter~11.3]{jansonGaussianHilbertSpaces1997}}]\label{def:J1}
  For $\ell\in [k]$, let $\widetilde{J}_{\ell}:\widetilde{M}^{0}_{[\ell]} \to H_{\ell} \subseteq H$ be Gaussian stochastic integrals on the Hilbert spaces $\widetilde{M}^{0}_{[\ell]}$ such that their ranges $H_{\ell}$ are orthogonal subspaces of a Gaussian Hilbert space $H$, i.e., linear isometries from $\widetilde{M}^{0}_{[\ell]}$ into $H_{\ell}$. Further, for $\ell \in [k]$, we define
    \begin{align*}
        J^1_{\ell}(f) := \sqrt{\ell!}\widetilde{J}_{\ell}(f), \quad f \in \widetilde{M}_{[\ell]}^0 \qquad \text{ and } \qquad J^1_{A}(f) := J^1_{\lvert A\rvert}(f \circ \pi_{A}), \quad f \in \widetilde{M}_{A}^0.
    \end{align*}
    Let $H^{\diamond p}$, $p \geq 0$ denote the $p$-th order Wiener chaos generated by $H$, with $H^{\diamond 0}=\mathbb{R}$, as in \cite[ Definition~2.1]{jansonGaussianHilbertSpaces1997}. For a partial partition $\mathcal{A}=\{A_1,\dots,A_p\}$ of $[k]$ and $f_j \in \widetilde{M}_{A_j}^0$, $j\in [p]$, we define the operator $J^1_{\mathcal{A}}$ by 
    \begin{align}
    	f_{1} \otimes \dots \otimes f_{p} &\mapsto J^1_{\mathcal{A}}(f_{1} \otimes \dots \otimes f_{p})= J^1_{A_{1}}(f_{1})\diamond \cdots \diamond J^1_{A_{p}}(f_{p}) \in H^{\diamond p}, \label{eq:defProductJ1}
    \end{align}
    where we set $J_{\emptyset}^1(c):=c$, $c \in M_{\emptyset}$. The operator $J^1_{\mathcal{A}}$ extends uniquely to $\widetilde{M}^0_{\mathcal{A}}$. Finally, for $f \in L^2(\mathcal{S}_{[k]},\mu_{[k]})$, let
    \begin{align*}
        J_{(k)}^1(f) := \sum_{\emptyset \preceq \mathcal{A}\preceq \{[k]\}} J^1_{\mathcal{A}}( \widetilde{f}^0_{\mathcal{A}}), \qquad \text{for } k\geq 1,
    \end{align*}
    and we set $J^1_{(0)}\equiv \mathrm{id}$ if $k=0$.
We omit the subscript $(k)$ when the kernel order is clear. 
\end{definition}

\begin{remark}[Representation of $J^1$]\label{re:repLimit}
    Considering $J^{1}_{\ell}$ as defined on  the larger $M_{[\ell]}$, we can represent $J^1_{\mathcal{A}}$ as multiple Gaussian stochastic integrals \cite[Chapter~7.2]{jansonGaussianHilbertSpaces1997} and, consequently, $J^1_{(k)}$ is a sum of such integrals. In particular, $J^1_{\mathcal{A}}$ with $\lvert \mathcal{A}\rvert=1$ are centered Gaussians and $J^1_{\mathcal{A}}$ with $\lvert \mathcal{A}\rvert=2$ may be represented as a possibly infinite linear combination of centered $\chi^2$-random variables \cite[Theorem~6.1]{jansonGaussianHilbertSpaces1997}. Different $J^1_{\mathcal{A}}$, $J^1_{\mathcal{B}}$ are orthogonal if there exists an $\ell$ such that $\lvert\{A \in \mathcal{A}: \lvert A \rvert =\ell\}\rvert \neq \lvert\{B \in \mathcal{B}: \lvert B \rvert =\ell\}\rvert$, which can be seen using the Wick covariance formula. They are independent if $\{\lvert A \rvert : A \in \mathcal{A}\}\cap \{\lvert B\rvert: B \in \mathcal{B}\}=\emptyset$ by the orthogonal subspace $H_{\ell}$ construction. 
\end{remark}

For a symmetric kernel $f_n\in L^2(\mathcal{S}^{(n)}_{[k_n]},\mu^{(n)}_{[k_n]})$, normalizing sequence $(r_n)_{n\in\mathbb{N}}$ with $r_n>0$, and $M\in\mathbb{N}_0$, define the tail quantity
\begin{align}
    R_{n,M}(f_n)
    &:=r_n^2\binom{n}{k_n}
    \sum_{j=M+1}^{k_n}\binom{n-j}{k_n-j}
    \lVert f_{n,j}^0\rVert_{L^2(\mu^{(n)}_{[k_n]})}^2.
    \label{eq:varTruncationTail}
\end{align}
By Lemma~\ref{lem:varDecompMain}, $R_{n,M}(f_n) = r_n^2 \ev \big[\lvert S^{k_n}_n(\sum_{j=M+1}^{k_n}f_{n,j}^0)\rvert^2 \big]$. We are now ready to state our main limit theorem.

\begin{theorem}[Main limit theorem]\label{thm:triangularGenU}
Let $f_n\in L^2(\mathcal{S}^{(n)}_{[k_n]},\mu^{(n)}_{[k_n]})$ be a symmetric kernel of order $k_n\in[n]$, $r_n>0$ and $m\in\mathbb{N}_0\cup\{\infty\}$.
Suppose that Assumption~\ref{assum:spaces} holds with $\ell_{\max}=m$.
For every $j \in \{0\} \cup [m]$, suppose there is a symmetric
$f_{[j]}^0\in M_{[j]}^0\subseteq L^2(\mathcal{S}_{[j]},\mu_{[j]})$ such that
\begin{align}
    r_n n^{j/2}\binom{n-j}{k_n-j}f_{n,[j]}^0
    &\ksconv{\psi_{n,[j]}}
    f_{[j]}^0.\label{eq:mainThLimitAssum}
\end{align}
Additionally, assume
\begin{align}
    \lim_{n \to \infty}R_{n,m}(f_n)= 0
    &\quad\text{if }m\in \mathbb{N}_0,
    \qquad
    \lim_{M\to\infty}\limsup_{n\to\infty}R_{n,M}(f_n)=0
    \quad\text{if }m=\infty. \label{eq:tailAssumptionMain}
\end{align}
Then, we have
\begin{align*}
    r_nS_n^{k_n}(f_n)
    &\overset{\text{D}}{\underset{n\to\infty}{\longrightarrow}}
    \sum_{j=0}^{m}\frac{1}{j!}J^1_{(j)}(f_{[j]}^0),
\end{align*}
where for $m=\infty$, the series converges in $L^2$.
The conclusion holds jointly for finitely many sequences on the same sample, with possibly different orders, normalizations and choices of $m$.
\end{theorem}

For finite $m$, comparison maps and projection limits are needed only through order $m$, with $k_n\geq m$ eventually. For $m=\infty$, they are required at every fixed order, so $k_n\to\infty$. For finite $m$, all higher orders disappear. For $m=\infty$, arbitrarily high orders can contribute, but their total second moment must be uniformly small after some sufficiently high cutoff $M$. We make no separate assumption on the rate of $k_n \leq n$. Its admissible rates are determined entirely through the projection convergence in \eqref{eq:mainThLimitAssum} and tail conditions in \eqref{eq:tailAssumptionMain}.

\begin{remark}[Growing principal degree]
    If the kernel $f_n$ is centered and its principal degree tends to infinity, every fixed-order limit $f_{[j]}^{0}$ in \eqref{eq:mainThLimitAssum} vanishes. Therefore, for each fixed $M$, eventually $R_{n,M}(f_n)=\ev[\lvert r_nS^{k_n}_n(f_n) \rvert^2]$. Thus, the tail assumption in \eqref{eq:tailAssumptionMain} rules out nondegenerate limits in Theorem~\ref{thm:triangularGenU}, when the principal degree tends to infinity. In analogy to \cite{caravennaGaussianLimitsSubcritical2022}, who consider a higher projection tail in polynomial chaos, our regime may be termed subcritical.
\end{remark}

If the kernel order $k_n= k$ is fixed, we have the following corollary of the main theorem. 

\begin{corollary}[Limit theorem for fixed kernel order]\label{cor:fixedOrderGenU}
Let $f_n\in L^2(\mathcal{S}^{(n)}_{[k]},\mu^{(n)}_{[k]})$ be a symmetric kernel of order $k$ and $m \in \{0\} \cup [k]$. Suppose Assumption~\ref{assum:spaces} holds with $\ell_{\max}=k$ and suppose that there are symmetric
$f_j^0\in M_j^0\subseteq L^2(\mathcal{S}_{[k]},\mu_{[k]})$ such that
\begin{align}
    n^{(m-j)/2}f_{n,j}^0
    &\ksconv{\psi_{n,[k]}}f_j^0,
    \quad 0\leq j\leq m, \qquad \text{and} \quad \sum_{j=m+1}^{k}n^{m-j}\lVert f_{n,j}^0\rVert_{L^2(\mu^{(n)}_{[k]})}^2\underset{n\to\infty}{\longrightarrow}0. \label{eq:ConvAndTailFixedOrder}
\end{align}
Then, jointly for finitely many such sequences and choices of $m$, we have
\begin{align*}
    n^{m/2-k}S_n^k(f_n)
    &\overset{\text{D}}{\underset{n\to\infty}{\longrightarrow}}
    \frac{1}{k!}J^1_{(k)}\bigg(\sum_{j=0}^{m}f_j^0\bigg).
\end{align*}
\end{corollary}
In particular, uniformly bounded norms of the projections of orders
exceeding $m$ suffice to control the tail. In case $m=0$, this gives a law of large numbers for generalized U-statistics.

\begin{remark}[Fixed kernels]\label{re:genULimitThm}
On a fixed product space, let $f\in L^2(\mathcal{S}_{[k]},\mu_{[k]})$ be a fixed symmetric kernel with $f_j^0=0$ for $0\leq j<m$. Take $f_n=f$ and $\psi_n=\mathrm{id}$. The convergence and tail assumptions of
Corollary~\ref{cor:fixedOrderGenU} are then immediate, and
$n^{m/2-k}S_n^k(f) \overset{\text{D}}{{\longrightarrow}} (k!)^{-1}J^1_{(k)}(f_m^0)$.
This recovers the classical generalized U-statistic limit
\cite[Theorem~11.35]{jansonGaussianHilbertSpaces1997}, up to the topological 
Assumption~\ref{assum:spaces}.
\end{remark}

\subsection{Lognormal and associated Wick analytic function limits}\label{sec:lognormal}

For specific examples of (generalized) U-statistics with growing kernel order, lognormal limits have been observed in \cite{gaoTransitionLimitingDistributions2016, jansonNumbersSpanningTrees1994,rempalaLimitTheoremsRandom2004,vanesElementarySymmetricPolynomials1988} among others. Such limits arise as special cases of our main theorem with $m=\infty$, when the limiting kernels $f^0_{[j]}$ are weighted sums of products of one- and two-argument functions as specified in \eqref{eq:defWickExpLimitKernel} below with weights depending on the number of factors. This gives general Wick analytic functions of first and second Wiener chaos as limits.

Let $\pi_q$ be the orthogonal projection onto the $q$-th Wiener chaos. Following \cite[Example~2.6.15]{holdenStochasticPartialDifferential1996}, we define the \emph{Wick version} $F^\diamond$ of a real analytic function $F(z)=\sum_{p=0}^\infty a_pz^p/p!$ evaluated at a centered random variable $Y$ with finite Wiener chaos decomposition as
\begin{align}
    F^\diamond(Y)
    :=\sum_{q=0}^\infty\Bigg(\sum_{p=0}^q\frac{a_p}{p!}\pi_q(Y^{\diamond p})\Bigg), \qquad \text{whenever }
    \sum_{q=0}^\infty\Bigg\lVert\sum_{p=0}^q\frac{a_p}{p!}\pi_q(Y^{\diamond p})\Bigg\rVert_2^2<\infty,
    \label{eq:defWickExp}
\end{align}
with the outer sum taken in $L^2$. We interpret the formal series $\sum_{p=0}^{\infty}a_pY^{\diamond p}/p!$ through this grouping of chaoses. In particular, $a_p=1$ gives the Wick exponential $\exp^\diamond(Y)$\footnote{For centered Gaussian $Y$, this agrees with the definition of the Wick exponential in \cite[Chapter~3.2]{jansonGaussianHilbertSpaces1997}.}.

For $u\in M_{[1]}^0$ and symmetric $v\in M_{[2]}^0$, let
$u_i$ and $v_{i,\ell}$ denote their relabellings to $\{i\}$ and
$\{i,\ell\}$, respectively. Set $f^0_{[0]}\equiv a_0$ and, for $j\geq1$,
\begin{align}
    f^0_{[j]}
    &:=\sum_{\substack{\mathcal{A} \in \Pi_{j}([j]):\\
    \lvert A\rvert\leq2\ \text{for all }A\in\mathcal{A}}} a_{\lvert \mathcal{A}\rvert}
    \prod_{\{i\}\in\mathcal{A}}u_i
    \prod_{\{i,\ell\}\in\mathcal{A}}v_{i,\ell}. \label{eq:defWickExpLimitKernel}
\end{align}
Thus, $f^0_{[1]}=a_1u$, $f^0_{[2]}=a_2u\otimes u+a_1v$ and $f^0_{[j]}\in M_{[j]}^0\subseteq L^2(\mathcal{S}_{[j]},\mu_{[j]})$.

\begin{corollary}[Analytic Wick function limits]
\label{cor:wickAnalyticLimits}
Let $f_n\in L^2(\mathcal{S}^{(n)}_{[k_n]},\mu^{(n)}_{[k_n]})$ be a symmetric kernel of order $k_n \to \infty$ and $r_n>0$.
Suppose that Assumption~\ref{assum:spaces} holds with $\ell_{\max}=\infty$ and suppose that \eqref{eq:mainThLimitAssum} and \eqref{eq:tailAssumptionMain} hold with $m=\infty$ and the kernels $f^0_{[j]}$ of \eqref{eq:defWickExpLimitKernel}. Then, jointly for finitely many such sequences,
\begin{align}
    r_nS_n^{k_n}(f_n)
    &\overset{\mathrm{D}}{\underset{n\to\infty}{\longrightarrow}}
   F^{\diamond}\Big(
    J_{(1)}^1(u)+J_{(2)}^1(v/2)\Big). \label{eq:wickExpLimit}
\end{align}
\end{corollary}

For $a_p=1$, i.e., $F=\exp$, the limits are Wick exponentials. If additionally $v\in\widetilde{M}_{[2]}^0$, then
$J_{(1)}^1(u)$ and $J_{(2)}^1(v)$ are independent centered
Gaussians. Consequently, using \cite[Theorem~3.33]{jansonGaussianHilbertSpaces1997}, \eqref{eq:wickExpLimit} then becomes
\begin{align}
\exp\big(
    J_{(1)}^1(u)
    -(\big\lVert u\rVert_{L^2(\mu_{[1]})}^2/2)
    \big)\exp\big(
    J_{(2)}^1(v/2)
    -(\lVert v\rVert_{L^2(\mu_{[2]})}^2/4)
    \big). \label{eq:WickExp2Gaussian}
\end{align}
In particular, taking $a_p=1$ and $v=0$ gives the lognormal limits that arise in \cite{ jansonGaussianHilbertSpaces1997,rempalaLimitTheoremsRandom2004,vanesElementarySymmetricPolynomials1988}. 

For an $n\times n$ matrix with i.i.d.\ entries, we take the $n$ columns as observations in a space of dimension $n$. We show that the normalized first projection of the permanent \cite{erdosRandomMatrices1963} gives a comparison map under which all fixed-order projections converge after rescaling.

\begin{example}[Random permanents]\label{ex:permanent}
Let $d_n \to d \in \mathbb{N} \cup \{\infty\}$ divide $k_n\in[n]$ and let
$g:[k_n]\to[d_n]$ take each value $k_n/d_n$ times.
Consider the spaces
$(\mathcal{S}_1^{(n)},\mu_1^{(n)})=(\supp(\nu)^{d_n},\nu^{d_n})$
with $\nu$ as in Example~\ref{ex:columnMap}.
The $k_n\times n$ matrix $\mathbf{X}$ with entries
$\mathbf{X}_{ai}:=(X_i^{(n,1)})_{g(a)}$ thus consists of $d_n$
independent rows, each repeated $k_n/d_n$ times. For $x_i\in \supp(\nu)^{d_n}$, $i \in [k_n]$ define the symmetric kernel
\begin{align*}
    f_n(x_1,\dots,x_{k_n})
    &:=\frac{1}{k_n!}\sum_{\pi\in\mathfrak{S}_{k_n}}
    \prod_{i=1}^{k_n}(x_i)_{g(\pi(i))}.
\end{align*}
With $r_n:=\binom{n}{k_n}^{-1}$, the normalized permanent is $(n)_{k_n}^{-1}{\operatorname{per}(\mathbf{X})}=r_nS_n^{k_n}(f_n)$. For $d_n=1$, this is the normalized elementary symmetric
polynomial of order $k_n$ as in \cite{vanesElementarySymmetricPolynomials1988}, whereas $d_n=k_n$ gives a matrix
with i.i.d.\ entries.

Suppose that $k_n/\sqrt{nd_n}\to c\in(0,\infty)$.
Expanding each entry about its mean one and averaging
over permutations gives
\begin{align*}
    f_{n,[j]}^0(x_1,\dots,x_j)
    &= (k_n)_j^{-1}
    \sum_{\alpha:[j]\hookrightarrow[k_n]}
    \prod_{i=1}^j\big((x_i)_{g(\alpha(i))}-1\big).
\end{align*}
In particular, $\sqrt{d_n}\,f_{n,[1]}^0=u_n$ with $u_n$
as in Example~\ref{ex:columnMap}. We show that, similarly,
$d_n^{j/2}f_{n,[j]}^0$ is approximated by $u_n^{\otimes j}$
for every fixed $j$. The products corresponding to injections $\alpha,\beta$
are orthogonal unless $g\circ\alpha=g\circ\beta$,
which allows at most $(k_n/d_n)^j$ choices of $\beta$
for each $\alpha$. Thus $d_n^j\lVert f_{n,[j]}^0\rVert_{L^2(\mu^{(n)}_{[j]})}^2
    \leq({k_n^j}/{(k_n)_j})\sigma^{2j}$.

Since $\int(x_a-1)u_n(x)\,\mathrm{d}\nu^{d_n}(x)
=\sigma^2/\sqrt{d_n}$ for every $a\in[d_n]$, we have
$\langle d_n^{j/2}f_{n,[j]}^0,u_n^{\otimes j}\rangle
=\sigma^{2j}=\lVert u_n^{\otimes j}\rVert_2^2$.
Consequently,
\begin{align*}
    \lVert d_n^{j/2}f_{n,[j]}^0-u_n^{\otimes j}\rVert_{L^2(\mu^{(n)}_{[j]})}^2
    &=d_n^j\lVert f_{n,[j]}^0\rVert_{L^2(\mu^{(n)}_{[j]})}^2-\sigma^{2j}
    \leq\sigma^{2j}\bigg(\frac{k_n^j}{(k_n)_j}-1\bigg)
    \underset{n\to\infty}{\longrightarrow}0.
\end{align*}
If $d = \infty$, $u_n\ksconv{\psi_{n,1}}u$ by Example~\ref{ex:columnMap}.
If $d \in \mathbb{N}$, eventually $d_n=d$ and the former holds with the identity as measure approximation and $u=u_n$. In either case, $\lVert u\rVert_2=\sigma$
and $u_n^{\otimes j}\ksconv{\psi_{n,[j]}}u^{\otimes j}$.
Since $k_n/\sqrt{nd_n}\to c$, we obtain $\left(n/d_n\right)^{j/2}
    \frac{(k_n)_j}{(n)_j}d_n^{j/2}f_{n,[j]}^0
    \ksconv{\psi_{n,[j]}}(cu)^{\otimes j}$.
Moreover, using the preceding projection bound and
$(k_n)_j/(n)_j\leq(k_n/n)^j$, $R_{n,M}(f_n)
    \leq\sum_{j>M}{j!}^{-1}
    \bigl(\tfrac{k_n^2\sigma^2}{nd_n}\bigr)^j$.

Thus, Corollary~\ref{cor:wickAnalyticLimits} with
$F=\exp$ and $v=0$ yields, for a standard Gaussian $Z$,
\begin{align*}
   (n)_{k_n}^{-1}\operatorname{per}(\mathbf{X})
    &\overset{\mathrm{D}}{\underset{n\to\infty}{\longrightarrow}}
    \exp\left(c\sigma Z-{(c^2\sigma^2)}/{2}\right).
\end{align*}
For $d_n=1$ and $d_n=k_n$, respectively, we recover
\cite[Theorem~3]{vanesElementarySymmetricPolynomials1988}
and the i.i.d.\ case of
\cite[Theorem~2]{rempalaLimitTheoremsRandom2004}.
\end{example}

\subsection{Growing cycle counts in graphon random graphs}
\label{sec:growing-cycles}

We apply Theorem~\ref{thm:triangularGenU} and Corollary~\ref{cor:wickAnalyticLimits} to counts of cycles of length proportional to $\sqrt{n}$ and $n$ in graphon random graphs, respectively. 

Let $W:[0,1]^2\to[0,1]$ be a symmetric measurable graphon. For a kernel $\kappa:A^2 \to [0,1]$, on a measurable set $A \subseteq [0,1]$, we denote by $(T_\kappa u)(x):=\int_A\kappa(x,y)u(y)\mathrm{d}y$ the associated Hilbert-Schmidt integral operator. So $T_W$ is the one associated with the graphon $W$. Define the path-kernel of length $\ell$ by
\begin{align}
W^{(1)}(x,y)&:=W(x,y), \qquad W^{(\ell)}(x,y):=\int_0^1 W^{(\ell-1)}(x,z)W(z,y)\,\mathrm{d}z.
\end{align}

Throughout, we will rely on the following spectral gap condition.

\begin{assumption}[Spectral gap]
\label{assum:cycle-paths}
The spectral radius $\rho>0$ of $T_W$ has multiplicity $d\geq 1$. The remaining non-zero eigenvalues $(\lambda_r)_{r\in \mathcal{R}\subseteq \mathbb{N}}$ (listed with multiplicity) satisfy $\lvert \lambda_r\rvert<\rho$.  
\end{assumption}
This assumption ensures that, sufficiently normalized, the long-path kernel converges to a sum of products of functions of the path endpoints, one for each of the $d$ dominant components of $W$. For almost everywhere (a.e.) positive $W$, it follows with $d=1$ by the Perron--Jentzsch theorem \cite[Theorem~6.6]{schaeferBanachLatticesPositive1974}. 

Let $\lambda$ be the Lebesgue measure on $[0,1]$. We decompose the graphon into its irreducible components following \cite[Lemma~5.17]{bollobasPhaseTransitionInhomogeneous2007}. A kernel $\kappa$ is called \emph{irreducible} if there is no $B \subsetneq A$ such that $0 < \lambda(B) < \lambda(A)$ with $\kappa=0$ a.e. on $B \times (A\setminus B)$. We partition $[0,1]=\bigsqcup_{a=0}^\ell S_a $ with $\lambda(S_a)>0, a \in [\ell]$, where $0 \leq \ell \leq \infty$ such that $W_a := W|_{S_a\times S_a}$ is irreducible for all $a \in [\ell]$, $S_0$ may be empty and $W$ is zero a.e. on $[0,1]^2\setminus \bigcup_{a=1}^\ell (S_a\times S_a)$. 

By \cite[Lemma~5.15]{bollobasPhaseTransitionInhomogeneous2007},
the spectral radius $\rho_a$ of $T_{W_a}$ is a positive, simple
eigenvalue for each $a\in[\ell]$. Denote the corresponding
a.e. positive eigenfunction by $\phi_a$, normalized in
$L^2(S_a,\lambda)$. Extending $\phi_a$ by zero to $[0,1]$
gives an eigenfunction of $T_W$ corresponding to $\rho_a$.
Since $T_W$ acts separately on the components, exactly $d$
components have spectral radius $\rho$. After relabeling,
these are $W_1,\dots,W_d$, and $\phi_1,\dots,\phi_d$ form
an orthonormal basis of the eigenspace corresponding to $\rho$.
Following \cite[Definition~1.12]{jansonConnectednessGraphLimits2008},
we call $W$ \emph{connected} if it is irreducible.

For integers $3\leq k_n\leq n$, let $X_n(C_{k_n},W)$ count unordered, unlabelled, not necessarily induced cycles $C_{k_n}$ of length $k_n$ in the random graph generated by $W$, so $\ev[X_n(C_{k_n},W)]=(n)_{k_n}(2k_{n})^{-1}\int_0^1W^{(k_{n})}(x,x)\,\mathrm{d}x$.
  
\begin{theorem}[Growing cycle counts]
\label{thm:growing-cycles}
Suppose Assumption~\ref{assum:cycle-paths} holds.
\begin{longlist}
    \item If $k_n/\sqrt{n} \to c\in(0,\infty)$, then \begin{align*}
\frac{X_n(C_{k_n},W)}{\ev[X_n(C_{k_n},W)]}
&\overset{D}{\underset{n\to\infty}{\longrightarrow}}
\frac{1}{d}\sum_{a=1}^d\exp\left(cZ_a-\frac{c^2\lVert \phi_a^2-1\rVert_2^2}{2}\right),
\end{align*}
where $(Z_a)_{a \in [d]}$ is a centered Gaussian vector with $\ev(Z_aZ_b)=\langle \phi^2_a-1,\phi_b^2-1\rangle_{L^2([0,1])}$.
\item If $d=1$, $\phi_1\equiv1$, and $k_n/n\to c\in(0,1]$ with $c$ such that $cS_R(2+S_R)<1$, then
\begin{align*}
\frac{X_n(C_{k_n},W)}{\ev[X_n(C_{k_n},W)]}
&\overset{D}{\underset{n\to\infty}{\longrightarrow}} \exp\left(\sqrt{\nu}Z-\frac{\nu}{2}\right)
     \prod_{r \in \mathcal{R}}
    \bigg(1+\dfrac{2c\lambda_r}{\rho-\lambda_r}\bigg)^{-1/2}\!\!\!\exp\left(\dfrac{c\lambda_rZ_r^2}
    {\rho+(2c-1)\lambda_r}\right),
\end{align*}
where $\nu := 2c^2\lVert \eta \rVert_2^2$ and $Z,(Z_r)_{r\in \mathcal{R}}$ are independent standard Gaussians and the limit is to be understood as the $L^2$-limit of its finite products. Here $\eta(x,y,z):=\rho^{-1}(\boldsymbol{1}_{\{z\leq W(x,y)\}}-W(x,y))$ and
    $S_R:=\sum_{\ell=1}^{\infty}\lVert\rho^{-\ell}W^{(\ell)}-1\rVert_{\infty}$, where $\lVert \cdot \rVert_{\infty}$ is the essential supremum norm.
\end{longlist}
\end{theorem}

In part (i), the functions $\phi_a^2(x)$ describe the asymptotic relative participation of latent type $x$ in long cycles within component $W_a$. We have $\ev[Z_aZ_b]=-1$ for $a \neq b$. When $d=1$, the limit is lognormal with variance parameter $c^2\lVert \phi_1^2-1\rVert^2_2$. When $d=1$, $\phi_1\equiv 1$ corresponds to the degree function $x \mapsto \int_0^1 W(x,y)\,\mathrm{d}y$ being constantly $\rho$, i.e., degree regularity of $W$. 

In case $d=1$ and $W$ is degree-regular, the graphon is necessarily connected. Then, the limit in part (i) is degenerate (constantly one) and part (ii) treats the linear growth scale. Its lognormal factor arises from the edge-wise noise and the product reflects the graphon's spectrum without $\rho$. This regularity phenomenon is comparable with the ones observed in \cite{bhattacharyaFluctuationsSubgraphCounts2023,chatterjeeHigherorderGraphonTheory2026} for fixed size subgraph counts.

When $d>1$, degree-regular graphons may also exhibit non-degenerate limits in part (i) as is seen in the following two-community example. 
\begin{example}
    Let $W(x,y) = p\boldsymbol{1}\{x,y\leq 1/2\} + q\boldsymbol{1}\{x,y> 1/2\}$, $0 < q \leq p \leq 1$. There are two irreducible components with $\rho_1= p/2$, $\rho_2 = q/2$, $\phi_1 = \sqrt{2}\boldsymbol{1}_{[0,1/2]}$ and $\phi_2 = \sqrt{2}\boldsymbol{1}_{(1/2,1]}$. Consequently, for $q<p$, the leading eigenvalue $\rho = p/2$ is simple and for $p=q$ we have $d=2$. Then, for $k_n/\sqrt{n} \to c \in (0,\infty)$, Theorem~\ref{thm:growing-cycles}(i) gives 
    \begin{align}
        \frac{X_n(C_{k_n},W)}{\ev[X_n(C_{k_n},W)]}
&\overset{D}{\underset{n\to\infty}{\longrightarrow}}\begin{cases}
            \exp(-c^2/2)\exp(cZ), &\text{ if }p>q\\
            \exp(-c^2/2)\cosh(cZ), &\text{ if } p=q,
        \end{cases}
    \end{align}
    where $\cosh$ is the hyperbolic cosine and $Z$ is standard Gaussian. 
\end{example}

The sufficient condition $cS_R(2+S_R)<1$ in (ii) arises from the tail condition \eqref{eq:tailAssumptionMain} of Corollary~\ref{cor:wickAnalyticLimits}. For Hamiltonian cycles $C_{k_n}=C_n$, so $c=1$, the condition becomes $S_R< \sqrt{2}-1$. There is very likely room for improvement in this constant.

\begin{remark}[Degeneracy of the regular case limit]
    In Theorem~\ref{thm:growing-cycles}(ii), if $W \equiv p \in (0,1)$, the only non-zero eigenvalue is $\rho = p$ with $\phi_1 \equiv 1$ and therefore $S_R = 0$, such that $c=1$ is admissible. The limit is then lognormal as the product over the $\lambda_r$ is empty and we recover the dense case of Theorem~4 of \cite{jansonNumbersSpanningTrees1994}.

    The lognormal part degenerates exactly when $W$ is $\{0,1\}$-valued. 
    By the independence in $(Z_r)_{r \in \mathcal{R}}$, simultaneous degeneracy in part~(ii) is therefore only possible for $W \equiv 1$.
\end{remark}

\subsection{Limit theorem for weighted asymmetric statistics}
\label{sec:weighted-limit}
By considering the weighted asymmetric statistics of \cite{jansonGaussianHilbertSpaces1997} in the following, we allow also for not necessarily symmetric kernels and deterministic weights. In Theorem \ref{thm:triangularGeneral} we derive their joint limits at fixed kernel order under sample-size-dependence.
 
    \begin{definition}[Asymmetric weighted statistics]\label{def:weighted-stat}
    Let $g : [0,1]^k \to \mathbb{R}$ be a measurable weight function and $f_n: \mathcal{S}_{[k]}^{(n)} \to \mathbb{R}$ a measurable kernel. The
    \emph{asymmetric weighted statistic of order $k \in [n]$} based on $n$ observations is
    \begin{align*}
      S^{k}_{n}(f_n;\, g)
      := \sum_{i_1, \dots, i_k}^*
         Y_n(f_n;\, (i_1, \dots, i_k))\,
         g\!\left({i_1}/{n}, \dots, {i_k}/{n}\right),
    \end{align*}
    where the summation is over all pairwise distinct $(i_1, \dots, i_k)\in [n]^k$. For $g \in L^2([0,1]^k)$, the \emph{smoothed}\footnote{This is needed as $S^k_n(f_n;g)$ only depends on the value of $g$ at finitely many points.} variant
    $\bar{S}^{k}_{n}(f_n;\, g) := S^{k}_{n}(f_n;\, \bar{g}_n)$ replaces $g$ by its piecewise-constant
    approximation on the partition of $(0,1]^k$ into the $n^k$ sub-cubes
    $Q:= \prod_{a=1}^k\bigl({(i_a-1)}/{n}, {i_a}/{n}\bigr]$, $i_1,\dots,i_k \in [n]$, with
    $\bar{g}_n(\mathbf{t}) := |Q|^{-1}\int_{Q} g(\mathbf{s})\,d\mathbf{s}$ for $\mathbf{t} \in Q$.
    \end{definition}

    The weighting through $g$ allows, for instance, multiple samples with fixed proportions (cf. Example~11.24 of \cite{jansonGaussianHilbertSpaces1997}). The generalized U-statistic of order $k$ of Definition~\ref{def:genU} is the special case of Definition~\ref{def:weighted-stat} with constant weight $g \equiv 1/k!$ and symmetric $f_n$, i.e., 
    $S^{k}_{n}(f_n) = S^k_n(f_n;1/k!)$. 
    
    Naturally the weighting and asymmetry must also be reflected in the limiting distribution. We therefore use the following limiting operator $J^2$ due to \cite{jansonGaussianHilbertSpaces1997}. Recall that Sections~\ref{sec:decomposition} and \ref{sec:varying-L2} did not require symmetry of the kernel.

 For $A \subseteq [k]$, let $L^{2}([0,1]^{A})= \{ g \in L^{2}([0,1]^{k}): g \text{ depends only on } (t_{i})_{i \in A} \}$. 
 
\begin{definition}[\textnormal{\cite[Chapter~11.3]{jansonGaussianHilbertSpaces1997}}]
\label{def:J2}
    For $\ell \in [k]$, denote $D_{\ell}=\{ ( t_{1},\dots,t_{\ell}):0<t_{1}<\cdots <t_{\ell}<1 \}$ and let
    $\widetilde{J}^{2}_{\ell}: \widetilde{M}^{0}_{[\ell]} \otimes L^{2}(D_{\ell}) \to H_{\ell} \subseteq H$ be Gaussian stochastic integrals on the Hilbert spaces $\widetilde{M}^{0}_{[\ell]}\otimes L^{2}(D_{\ell})$ with mutually orthogonal ranges $H_{\ell}$ on the Gaussian Hilbert space $H$. For $f \in \widetilde{M}_{[\ell]}^{0}$ and $g \in L^{2}([0,1]^{\ell})$, we define the operator $J^{2}_{\ell}(f \otimes g) = \sum_{\pi \in \mathfrak{S}_{\ell}}\widetilde{J}^{2}_{\ell}((f\circ\pi)\otimes(g \circ\pi)\boldsymbol{1}_{D_{\ell}})$.

    Then, for $f \otimes g \in \widetilde{M}^{0}_{A} \otimes L^{2}([0,1]^{A})$, we define its relabeled version $J^{2}_{A}(f \otimes g)= J^2_{\lvert A \rvert }((f \circ \pi_{A}) \otimes (g \circ \pi_{A}))$, where $\pi_{A}\in \mathfrak{S}_{k}$ is as in Definition~\ref{def:J1}. Further, for a partial partition $\mathcal{A}=\{A_{1},\dots,A_{p}\} \preceq \{[k]\}$ with $f_j \otimes g_j \in \widetilde{M}^0_{A_j} \otimes L^2([0,1]^{A_j})$ for $j\in [p]$, let
    \begin{align*}
        J_{\mathcal{A}}^2\bigl((f_1\otimes g_1)\otimes\cdots\otimes(f_p\otimes g_p)\bigr)
        &:=\; J_{A_1}^2(f_1\otimes g_1)\diamond \cdots \diamond J_{A_p}^2(f_p\otimes g_p)
    \end{align*}
    and set $J^2_{\emptyset}(c\otimes a)=ca$ for $a,c \in \mathbb{R}$. This definition extends uniquely to $\widetilde{M}^0_{\mathcal{A}}\otimes L^2([0,1]^{\cup \mathcal{A}})$.
    
    Define $P_{A}:L^{2}([0,1]^{k})\to L^{2}([0,1]^{A})$ by $P_Ag((t_a)_{a\in A }) = \int_{[0,1]^{[k]\setminus A}}g((t_a)_{a\in [k]})\mathrm{d}(t_a)_{a\in [k]\setminus A }$.
    Finally, for $(f, g) \in L^2(\mathcal{S}_{[k]},\mu_{[k]}) \times L^2([0,1]^k)$, we define
    \begin{align*}
    J^{2}(f \otimes g)= \sum_{\emptyset \preceq \mathcal{A}\preceq \{[k]\}}J^{2}_{\mathcal{A}}(\widetilde{f}^{0}_{\mathcal{A}}\otimes P_{\cup \mathcal{A}}(g)).
    \end{align*}
\end{definition}

We have the following relationship to the operator $J^1$ of Definition~\ref{def:J1}.
\begin{lemma}
\label{lem:J2-to-J1}
For every symmetric $h\in L^2(\mathcal{S}_{[k]},\mu_{[k]})$, it holds $J^2\left(h\otimes 1\right) \overset{\mathrm{D}}{=}J^1(h)$, jointly for many orders and kernels. 
\end{lemma}

Generalizing Theorem~11.45 of \cite{jansonGaussianHilbertSpaces1997} up to the topological assumptions in Assumption~\ref{assum:spaces}, we can now show the following limit theorem. 

\begin{theorem}\label{thm:triangularGeneral}
 Let $f_n\in L^2(\mathcal{S}^{(n)}_{[k]},\mu^{(n)}_{[k]})$ be a kernel of order $k$ and $m \in \{0\}\cup [k]$. Suppose Assumption~\ref{assum:spaces} holds with $\ell_{\max}=k$. For $0 \leq j \leq m$, suppose there are $f^0_j \in  M^0_j \subseteq  L^{2}(\mathcal{S}_{[k]},\mu_{[k]})$. Assume that 
 $n^{(m-j)/2}f^{0}_{n,j} \ksconv{\psi_n} f_{j}^{0}$, $0\leq j \leq m$ and $\sup_n\lVert f^0_{n,j}\rVert_{L^2(\mu_{[k]}^{(n)})} < \infty$ for all $m< j \leq k$. 
     Then, if $g$ is bounded and a.e. continuous on $[0,1]^{k}$, 
    \begin{align*}
         n^{m/2-k} S^{k}_{n}(f_{n};g) \overunderset{D}{n \to \infty}{\longrightarrow}J^{2}\bigg(\bigg( \sum_{j=0}^m f_j^0\bigg) \otimes g\bigg),
    \end{align*}
    with joint convergence for any finite number of such $f_{n}$, $g$ and $m$. The same also holds for $\bar{S}^{k}_{n}$ with arbitrary $g \in L^2([0,1]^k)$.
\end{theorem}

\section{Resampling}
\label{sec:resampling}

The limit laws derived in the previous section depend on generally unknown sample laws and consequently also unknown fine projections. We approximate these limit laws conditionally by multiplier (Section~\ref{sec:multiplier}) and Efron bootstrap methods (Section~\ref{sec:Efron-bootstrap}). A procedure to select the normalization $n^{m/2-k}$ from observed kernel evaluations is proposed in Section~\ref{sec:selection}.

\begin{remark}[Data required: Multiplier vs. Efron bootstrap]\label{re:observability}
    The kernel and sample constituting the probabilistic representation of a generalized U-statistic need not coincide with the practically observed data. But even when the sample is latent, the kernel evaluations $Y_n(f_n;\mathbf{i})$ may still be observed and used for multiplier bootstrapping. Consider, for instance, the subgraph counts as in Section~\ref{sec:growing-cycles}. Here, the evaluations $Y_n(f_n;\mathbf{i})$ are observed, while the sample is latent and the graphon is unknown. Furthermore, the kernel may also depend on some unknown, but estimable parameter, while the sample is observed.

    Efron resampling of the sample naturally requires the sample to be observed. For fixed kernels, observed kernel evaluations $Y_n(f;\mathbf{i})$ alone suffice to estimate the coarse projection evaluations $Y_n(f^0_{[j]};\mathbf{i})$ used by the singleton multiplier bootstrap. Empirical integration for a fine projection can require off-tuple values such as $f(X_1,X_2,X_{23})$ when only $f(X_i,X_j,X_{ij})$ is observed.
\end{remark}

\subsection{Multiplier bootstrap}
\label{sec:multiplier}

In the following, we propose a general multiplier bootstrap approach allowing for a broad family of multiplier functions. These functions need not factor, but when they do factor in a specific way, we recover what we call the singleton multiplier bootstrap. This singleton multiplier bootstrap is particularly convenient, since it only uses the coarse projections, while still recreating the limit determined by the fine projections correctly.  

For probability measures $P,Q$ on a separable metric space, we define the bounded Lipschitz metric as $d_{\mathrm{BL}}(P,Q)
:=\sup_{h\in\mathrm{BL}_1}\big\lvert\int h\,\mathrm{d}P-\int h\,\mathrm{d}Q\big\rvert$, where $\mathrm{BL}_1$ are the functions into $[-1,1]$ with Lipschitz constant at most one.

\subsubsection{General multiplier bootstrap}
\label{sec:general-multiplier}

Let $(\mathcal{T}_{\ell},\nu_{\ell})$ be a fixed locally compact Polish probability space  with full support, and adjoin an independent, auxiliary sample with these laws to the existing one. Thus, for $\ell \in [k_n]$,
\begin{align}
(\bar{\mathcal{S}}_{\ell}^{(n)},\bar{\mu}_{\ell}^{(n)})
:=(\mathcal{S}_{\ell}^{(n)}\times\mathcal{T}_{\ell},\mu_{\ell}^{(n)}\otimes\nu_{\ell}) \quad \text{ and } \quad (\bar{\mathcal{S}}_{[j]}^{(n)},\bar{\mu}_{[j]}^{(n)})
:=\prod_{\emptyset\neq B\subseteq[j]}\big(\bar{\mathcal{S}}_{\lvert B\rvert}^{(n)},\bar{\mu}_{\lvert B\rvert}^{(n)}\big).
\end{align}
Use the same augmentation on the limiting spaces and the same product convention for $(\mathcal{T}_{[j]},\nu_{[j]})$. We use bars for the subspaces in Definition~\ref{def:subspaces} on these augmented products, writing $\overline M_{n,A}^0,\overline{\widetilde M}_{n,\mathcal A}^0$ and $\overline M_A^0,\overline{\widetilde M}_{\mathcal A}^0$ on the sample and limiting spaces, respectively. For $\ell \in [k_n]$, let $\big(\xi^{(\ell)}_{i_1\cdots i_\ell}\big)_{1\leq i_1<\cdots<i_{\ell}\leq n}$ be i.i.d. with law $\nu_{\ell}$, with the families being mutually independent and independent of $\mathcal X_n$. For $A=\{i_1<\cdots<i_\ell\}$, denote $\xi^{(\lvert A \rvert)}_A:=\xi^{(\ell)}_{i_1\cdots i_\ell}$, and $\xi_i:=\xi_i^{(1)}$.

Let $p_{\ell}\in L^2(\mathcal{T}_{[\ell]},\nu_{[\ell]})$ be symmetric and for $A$ with $\lvert A \rvert = \ell$, let $p_A$ be its relabeling to $A$. Define $p_{\mathcal{A}}:=\prod_{A\in\mathcal{A}}p_A$, with $p_{\emptyset}\equiv1$. 

Let $K_n:= \min\{k_n,m\}$ and, for each $\mathcal{A} \in \Pi_{j}([j])$, let $\widehat{Y}_n(\widetilde{f}_{n,\mathcal{A}}^0;\mathbf{i})$ be an $\mathcal{X}_n$-measurable estimate of $Y_n(\widetilde{f}_{n,\mathcal{A}}^0;\mathbf{i})$ at $\mathbf{i}:= \{i_1 < \cdots < i_j\}$ for $j \leq K_n$. We then define the \emph{multiplier bootstrap statistic} by 
\begin{align}
\widehat{T}^*_n(f_n) := \sum_{j=0}^{K_n} \binom{n-j}{k_n-j}\sum_{1 \leq i_1 < \cdots < i_j \leq n}\sum_{\mathcal{A} \in \Pi_{j}([j])}\widehat{Y}_n(\widetilde{f}^0_{n,\mathcal{A}};\mathbf{i})p_{\mathcal{A}}((\xi^{(\lvert B \rvert)}_{\{i_b: b \in B\}})_{\emptyset \neq B \subseteq [j]}). \label{eq:defGeneralMulitplier}
\end{align}
We write $T^*_n(f_n)$ for the same statistic with $\widehat{Y}_n(\widetilde{f}_{n,\mathcal{A}}^0;\mathbf{i})= Y_n(\widetilde{f}_{n,\mathcal{A}}^0;\mathbf{i})$.

The following assumption controls the effect of estimating the kernel evaluations.
\begin{assumption}\label{assum:inSampleMultiplier}
Suppose that $r_n^2\ev\big[\lvert \widehat{T}^*_n(f_n)-T^*_n(f_n)\rvert^2\big| \mathcal{X}_n\big]\overset{\mathbb{P}_n}{\longrightarrow}0$ for $r_n$ as in Theorem~\ref{thm:triangularGenU}.
\end{assumption}
This is immediate for the oracle choice $\widehat{Y}_n(\widetilde{f}_{n,\mathcal{A}}^0;\mathbf{i})= Y_n(\widetilde{f}_{n,\mathcal{A}}^0;\mathbf{i})$. For $p_{\ell}\in\overline{M}_{[\ell]}^0\cap L^2(\mathcal{T}_{[\ell]},\nu_{[\ell]})$, it is equivalent to
\begin{align}
r_n^2\sum_{j=0}^{K_n}\binom{n-j}{k_n-j}^2 
\sum_{\mathcal{A},\mathcal{B} \in \Pi_{j}([j])}
\langle p_{\mathcal{A}},p_{\mathcal{B}}\rangle_{L^2(\nu_{[j]})}
\sum_{1\leq i_1<\cdots<i_j\leq n}d_{n,\mathcal{A}}(\mathbf{i})d_{n,\mathcal{B}}(\mathbf{i})
\overunderset{\mathbb{P}_n}{n\to\infty}{\longrightarrow}0,
\label{eq:inSampleCanonicalMultipliers}
\end{align}
where $d_{n,\mathcal{A}}(\mathbf{i}):=\widehat{Y}_n(\widetilde{f}_{n,\mathcal{A}}^0;\mathbf{i})-Y_n(\widetilde{f}_{n,\mathcal{A}}^0;\mathbf{i})$. This can be seen from Lemma~\ref{lem:secondMoment}.

The following theorem establishes first-order bootstrap consistency under the population assumptions of Theorem~\ref{thm:triangularGenU} and the stated projection-estimation condition (Assumption~\ref{assum:inSampleMultiplier}).

\begin{theorem}[Multiplier bootstrap consistency]
\label{thm:oracleMultiplierConsistency}
Suppose that the assumptions of Theorem~\ref{thm:triangularGenU} hold for $(f_n)_n$, $(r_n)_n$ and an $m \in \mathbb{N}_0 \cup \{\infty\}$. In the setting of Section~\ref{sec:general-multiplier}, assume $\int p_{\ell}\,\mathrm{d}\nu_{[\ell]}
=0$, $\lVert p_{\ell}\rVert_{L^2(\nu_{[\ell]})}=1$ for all $\ell \in [K_n]$ and suppose that Assumption~\ref{assum:inSampleMultiplier} holds. 
Then, we have
\begin{align}
d_{\mathrm{BL}}\left(\mathcal{L}\left(r_n\widehat{T}^*_n(f_n)\middle|\mathcal{X}_n\right),\mathcal{L}\left(r_nS_n^{k_n}(f_n)\right)\right)
&\overunderset{\mathbb{P}_n}{n\to\infty}{\longrightarrow}0. \label{eq:assertionMultiplierCons}
\end{align}
This also holds jointly for finitely many such sequences using the same multiplier functions and auxiliary sample.
\end{theorem}

When the entire sample is observed and $f_n$ is known, the conditional expectations defining the fine projections can be estimated by their empirical counterparts. Evaluating these estimated projection kernels at the observed tuples gives plug-in estimates $\widehat{Y}_n(\widetilde{f}_{n,\mathcal{A}}^0;\mathbf{i})$ of the fine projection evaluations $Y_n(\widetilde{f}_{n,\mathcal{A}}^0;\mathbf{i})$. Assumption~\ref{assum:inSampleMultiplier} must still be verified. Integration with respect to the empirical measures can identify distinct factor coordinates, so moment conditions as in Lemma~\ref{lem:efronDiagonalMoments} below may be needed. 

We give the following example for an admissible choice of $p_\ell$.
\begin{example}[Block multipliers]\label{ex:blockMultiplier}
    Let $\nu$ have mean zero and variance one, and set $(\mathcal{T}_{\ell},\nu_{\ell})=(\operatorname{supp}(\nu),\nu)$ and $p_{\ell}((z_B)_{\emptyset \neq B \subseteq [\ell] })=z_{[\ell] }$ for $\ell \in [m]$. Hence, each block in $\mathcal{A}$ of size $\ell$ is assigned one multiplier from the $\ell$-th family in the augmented sample. These functions satisfy the multiplier conditions of Theorem \ref{thm:oracleMultiplierConsistency}. Consistency follows under its population assumptions and Assumption~\ref{assum:inSampleMultiplier}. 
    
    For $\nu$ standard Gaussian, conditionally on $\mathcal{X}_n$, the block multiplier term $\prod_{A \in \mathcal{A}}\xi^{(\lvert A \rvert)}_{\{i_a: a \in A\}}$ associated with $\mathcal{A}$  belongs to the Wiener chaos of order $\lvert\mathcal{A}\rvert$, matching the order of $J_{\mathcal{A}}^1$. Thus, this choice of multipliers recreates the limiting chaos orders exactly in finite samples.
\end{example}

The broad class of admissible multiplier functions may prove to be beneficial in different settings; we leave the exploration of this question for future work.

\subsubsection{Singleton multiplier bootstrap}
\label{sec:singleton-multiplier}

Attaching one multiplier to each singleton $\{a\}\subseteq [\ell]$, so $p_\ell(z)=\prod_{a=1}^{\ell}p_1(z_{\{a\}})$,  gives the same multiplier function $p_{\mathcal{A}}$ for all fine projections with the same support. Their sum is the corresponding coarse projection, so only those need to be computed or estimated. 

Take $\nu$ centered with variance one, let $(\mathcal{T}_1,\nu_1)=(\operatorname{supp}(\nu),\nu)$ and disregard the unnecessary higher order spaces. Choose
$p_{\ell}((z_B)_{\emptyset\neq B\subseteq[\ell]})=\prod_{a=1}^{\ell}z_{\{a\}}$.
Standard Gaussian, Rademacher and Mammen's two-point distributions are possible choices of $\nu$. For $\mathcal{X}_n$-measurable estimates $\widehat{Y}_n(f_{n,[j]}^0;\mathbf{i})$ of $Y_n(f_{n,[j]}^0;\mathbf{i})$, the \emph{singleton multiplier statistic} is
\begin{align}
\widehat{T}_n^{\mathrm{s},*}(f_n)
&=\sum_{j=0}^{K_n}\binom{n-j}{k_n-j}
\sum_{1\leq i_1<\cdots<i_j\leq n}
\widehat{Y}_n(f_{n,[j]}^0;\mathbf{i})\prod_{a=1}^j\xi_{i_a}.
\label{eq:singletonMultiplierExpansion}
\end{align}

\begin{theorem}[Singleton multiplier bootstrap consistency]
\label{thm:singletonMultiplierGenU}
Suppose that the assumptions of Theorem~\ref{thm:triangularGenU} hold for $(f_n)_n$, $(r_n)_n$ and an $m \in \mathbb{N}_0 \cup \{\infty\}$. Further, assume
\begin{align}
r_n^2\sum_{j=0}^{K_n}\binom{n-j}{k_n-j}^2
\sum_{1\leq i_1<\cdots<i_j\leq n}\big\lvert\widehat{Y}_n(f_{n,[j]}^0;\mathbf{i})-Y_n(f_{n,[j]}^0;\mathbf{i})\big\rvert^2
&\overunderset{\mathbb{P}_n}{n\to\infty}{\longrightarrow}0.
\label{eq:inSampleConsistencySingleton}
\end{align}
Then, assertion \eqref{eq:assertionMultiplierCons} holds with $\widehat{T}^{\mathrm{s},*}_n(f_n)$ in place of $\widehat{T}^{*}_n(f_n)$ and jointly in the same sense.
\end{theorem}

Condition \eqref{eq:inSampleConsistencySingleton} is again immediate for the oracle choice $\widehat{Y}_n(f_{n,[j]}^0;\mathbf{i}) = Y_n(f_{n,[j]}^0;\mathbf{i})$. For fixed order $k_n=k$, $0 \leq m \leq k$ and $r_n=n^{m/2-k}$, \eqref{eq:inSampleConsistencySingleton} is equivalent to
\begin{align}
 \sum_{j=0}^m n^{m-j}\binom{n}{j}^{-1}
\sum_{1 \leq i_1 < \cdots < i_j \leq n} \big \lvert \widehat{Y}_n(f_{n,[j]}^0;\mathbf{i})-Y_n(f_{n,[j]}^0;\mathbf{i})\big \rvert^2
&\overunderset{\mathbb{P}_n}{n\to\infty}{\longrightarrow}0. \label{eq:SingletonCondFixed}
\end{align}

Corollary~\ref{cor:singletonKernelEvaluations} in Section~\ref{sec:selection} constructs these estimates and selects the normalization depending on $m$ using only observed evaluations of a fixed kernel. For triangular kernels, nonzero lower order projections may contribute to the limit after rescaling. They would require stronger rates than the construction in Corollary~\ref{cor:singletonKernelEvaluations} can supply and \eqref{eq:inSampleConsistencySingleton} remains an additional requirement. 

\begin{example}[Ordinary U-statistics]\label{ex:vertexMultiplierUStatistics}
For ordinary U-statistic kernels, only fine projections indexed by singleton partitions remain. Therefore any admissible choice of multiplier functions in Theorem~\ref{thm:oracleMultiplierConsistency} is of the singleton multiplier form, provided $\widehat{Y}_n(\widetilde{f}_{\mathcal{A}}^0,\mathbf{i})= 0$ for non-singleton partitions $\mathcal{A}$. In other words, the possibility of using multiplier \emph{functions} is uniquely a phenomenon of the generalized U-statistics. 
\end{example}

\subsection{Efron bootstrap}
\label{sec:Efron-bootstrap}

We resample the observed sample variables independently within each
family $\ell \in [k_n]$. The generalized U-statistic is then recomputed on this sample with a known or estimated kernel. Accordingly, the generalized Hoeffding decomposition here is taken with respect to the empirical measures of the sample families. The degeneracy of the sample statistic under $\mu$ may not be preserved under the empirical measures and we may need to correct for this to achieve bootstrap consistency.

For $\ell \in [k_n]$, set
\begin{align}
    \mu_{\ell}^{(n),\mathrm{e}}
    &:=\binom{n}{\ell}^{-1}\sum_{1 \leq i_1 < \cdots < i_{\ell} \leq n}\delta_{X_{i_1 \cdots i_{\ell}}^{(n,\ell)}},
    \qquad \mathcal{S}_{\ell}^{(n),\mathrm{e}}:=\operatorname{supp}\big(\mu_{\ell}^{(n),\mathrm{e}}\big),
\end{align}
where $\delta_x$ is the Dirac measure at $x$. Conditionally on $\mathcal{X}_n$, draw independent random variables
$\bigl\{X^{*,(n,\ell)}_{i_1 \cdots i_\ell}\bigr\}_{1 \le i_1 < \cdots < i_\ell \le n, \ell \in [k_n]}$, with respective laws
$\mu_{\ell}^{(n),\mathrm{e}}$.
Write $S_n^{k_n,*}(\cdot )$ for the generalized U-statistic evaluated on
this bootstrap sample.
The empirical product spaces and measures are denoted by
$(\mathcal{S}_{[j]}^{(n),\mathrm{e}},\mu_{[j]}^{(n),\mathrm{e}})$,
using the same product convention as before. 

Conditionally on $\mathcal{X}_n$, we apply the generalized
Hoeffding decomposition of Proposition~\ref{prop:decomp}
with respect to the empirical product measure
$\mu_{[k_n]}^{(n),\mathrm{e}}$.
For a possibly sample-dependent kernel
$f_n\in L^2(\mathcal{S}_{[k_n]}^{(n),\mathrm{e}},
\mu_{[k_n]}^{(n),\mathrm{e}})$, denote its corresponding
coarse projections by
\begin{align}
    P_{n,A}^{\mathrm{e},0}f_n
    &:=P_{M_{n,A}^{\mathrm{e},0}}f_n,
    \qquad \text{and }
    P_{n,j}^{\mathrm{e},0}f_n
    :=\sum_{\substack{A\subseteq[k_n]:\lvert A\rvert=j}}
    P_{n,A}^{\mathrm{e},0}f_n,
\end{align}
where $M_{n,A}^{\mathrm{e},0}$ is as in
Definition~\ref{def:subspaces} under the empirical product
measure $\mu_{[k_n]}^{(n),\mathrm{e}}$. We refer to these as empirical coarse projections. They are random kernels obtained by
integrating $f_n$ against the empirical factor measures as specified in Proposition~\ref{prop:decomp}. In particular,
$P_{n,0}^{\mathrm{e},0}f_n
=\int f_n\,\mathrm{d}\mu_{[k_n]}^{(n),\mathrm{e}}$.

We also transfer the strong $L^2$-convergence on varying spaces of Section~\ref{sec:varying-L2} to the empirical setting. To this end, define the \emph{empirical measure approximations} $\psi_{n,\ell}^{\mathrm{e}}:=\psi_{n,\ell}\big\rvert_{\mathcal{S}_{\ell}^{(n),\mathrm{e}}}$ and $\psi_{n,[j]}^{\mathrm{e}}:=(\psi_{n,\lvert B\rvert}^{\mathrm{e}})_{\emptyset\neq B\subseteq[j]}$, whenever the measure approximations $\psi_{n,\ell}$ are defined. Calling them empirical measure approximations is justified, as the following lemma shows.
\begin{lemma}[Empirical measure approximations]\label{lem:empMeasureApprox}
    Under Assumption~\ref{assum:spaces} with $\ell_{\max}=k$, we have $(\psi_{n,[k]}^{\mathrm{e}})_{\#}\mu_{[k]}^{(n),\mathrm{e}} \Rightarrow \mu_{[k]}$ in probability.
\end{lemma}
Note that this uses no additional assumptions. The empirical counterpart of the $L^2$-convergence on varying spaces from Definition~\ref{def:L2Convergence} (specialized to kernels) is the following.

\begin{definition}[Strong $L^2$-convergence in probability on varying spaces]\label{def:KSprobability}
Under Assumption~\ref{assum:spaces} with $\ell_{\max}=k$, for $f_n\in L^2 \big(\mathcal{S}_{[k]}^{(n),\mathrm{e}},\mu_{[k]}^{(n),\mathrm{e}}\big)$ $\mathcal{F}_n$-measurable and $f\in L^2(\mathcal{S}_{[k]},\mu_{[k]})$, we write
$f_n\ksconvP{\psi_{n,[k]}^{\mathrm{e}}} f$
if there are
$(\widetilde{f}_r)_r\subseteq C_{\mathrm{b}}^{\mu_{[k]}}(\mathcal{S}_{[k]})$ with
$\lVert \widetilde{f}_r-f\rVert_{L^2(\mu_{[k]})}\underset{r\to\infty}{\longrightarrow}0$
such that, for every $\epsilon>0$,
\begin{align*}
    \lim_{r\to\infty}\limsup_{n\to\infty}
    \mathbb{P}_n\Big(\lVert f_n-\widetilde{f}_r\circ\psi_{n,[k]}^{\mathrm{e}}\rVert_{L^2\big(\mu_{[k]}^{(n),\mathrm{e}}\big)}^2>\epsilon\Big)
    &=0.
\end{align*}
\end{definition}

Population and empirical strong $L^2$-convergence are generally incomparable. In particular, population convergence alone does not control values on empirical diagonals. The subsequence characterization of convergence in probability lets us transfer our previous results to the empirical setting.

\begin{lemma}\label{lem:KSprobabilitySubsequence}
On the probability space $(\Omega, \mathcal{F},\mathbb P):= \left(\prod_{n\in\mathbb{N}}\Omega_n, \bigotimes_{n\in\mathbb{N}}\mathcal{F}_n, \bigotimes_{n\in\mathbb{N}}\mathbb{P}_n\right)$, Definition~\ref{def:KSprobability}
is equivalent to: Every subsequence $(n_{\ell})_{\ell}$ has a
further subsequence $(n_{\ell_s})_s$ along which $f_{n_{\ell_s}}\ksconv{\psi_{n_{\ell_s},[k]}^{\mathrm{e}}}f$ almost surely.

Moreover, the following empirical versions of Lemma~\ref{lem:KS-properties} and Proposition~\ref{prop:KSforDecomp} hold. Take the empirical spaces, with strong $L^2$-convergence replaced by strong $L^2$-convergence in probability, convergence of sequences replaced by convergence in probability and the generalized Hoeffding decomposition taken with respect to the empirical measure. In Lemma~\ref{lem:KS-properties}(iii), $a_n,b_n$ may be random variables on $(\Omega_n, \mathcal{F}_n,\mathbb{P}_n)$.
\end{lemma}

In the bootstrap statistic, we allow symmetric estimated kernels $\widehat{f}_n$ on $\mathcal{S}_{[k_n]}^{(n)}$ and symmetric estimates $\widehat f_{n,[j]}^0$ of the coarse projections on $\mathcal{S}_{[j]}^{(n)}$, jointly measurable in $\mathcal{X}_n$ and their arguments. Let $\widehat f_{n,A}^0$ be the relabelled copy on $A$ and set $\widehat f_{n,j}^0:=\sum_{A\subseteq[k_n]:\,|A|=j}\widehat f_{n,A}^0$. These $\widehat f_{n,A}^0$ need not equal $P^{\mathrm{e},0}_{n,A}\widehat{f}_n$. To account for the decomposition under the empirical product measure, we define the corrected kernel
\begin{align}
    g_n
    &:=\widehat{f}_n -
    \sum_{j=0}^{K_n}
    P_{n,j}^{\mathrm{e},0}
    (\widehat{f}_n -\widehat{f}_{n,j}^0) \in L^2\big(\mathcal{S}_{[k_n]}^{(n),\mathrm{e}},\mu_{[k_n]}^{(n),\mathrm{e}}\big), \label{eq:efronCorrectedKernel}
\end{align}
where $K_n:= \min\{m,k_n\}$.

The empirical tail quantity $R_{n,M}^{\mathrm{e}}(f_n)$ for some $f_n\in L^2(\mathcal{S}_{[k_n]}^{(n),\mathrm{e}},
\mu_{[k_n]}^{(n),\mathrm{e}})$ is given by replacing $\lVert f_{n,j}^0\rVert_{L^2(\mu^{(n)}_{[k_n]})}^2$ in \eqref{eq:varTruncationTail} by $\lVert P_{n,j}^{\mathrm{e},0}f_n\rVert_{L^2(\mu_{[k_n]}^{(n),\mathrm{e}})}^2$.

\begin{theorem}[Efron bootstrap consistency]\label{thm:efronBootstrap}
Suppose that the assumptions of Theorem~\ref{thm:triangularGenU}
hold for $(f_n)_n$, $(r_n)_n$ and $m \in \mathbb{N}_0 \cup \{\infty\}$, with limiting kernels
$f_{[j]}^0$, $0\leq j\leq m$. Further assume
\begin{align}
    r_n n^{j/2}\binom{n-j}{k_n-j}P_{n,[j]}^{\mathrm{e},0}\widehat{f}^0_{n,[j]}
    &\ksconvP{\psi_{n,[j]}^{\mathrm{e}}}f_{[j]}^0,
    \; 0\leq j\leq m,
    \quad \nonumber \\
    \text{and} \qquad  &R_{n,m}^{\mathrm{e}}(\widehat{f}_n)\overunderset{\mathbb{P}_n}{n \to \infty}{\longrightarrow}0 \text{, if }m\in \mathbb{N}_0,\nonumber \\  \lim_{M \to \infty}\limsup_{n \to \infty}\mathbb{P}_n\Big(&R^{\mathrm{e}}_{n,M}(g_n) > \epsilon\Big)=0 \; \forall \epsilon>0 \text{, if }m= \infty.\label{eq:assumptionsThmEfron}
\end{align}
Then, jointly for finitely many such sequences on the same bootstrap sample,
\begin{align}
    d_{\mathrm{BL}}\big(\mathcal{L}\big(r_nS_n^{k_n,*}(g_n)\big\vert\mathcal{X}_n\big),
    \mathcal{L}\big(r_nS_n^{k_n}(f_n)\big)\big)
    &\overunderset{\mathbb{P}_n}{n \to \infty}{\longrightarrow}0. \label{eq:assertionEfronThm}
\end{align}
\end{theorem}

For $j\leq K_n$, the correction gives
$P_{n,j}^{\mathrm{e},0}g_n=P_{n,j}^{\mathrm{e},0}\widehat{f}_{n,j}^0$ and
higher empirical projections are unchanged. Thus each relevant empirical projection of the estimated kernel is replaced by the empirical projection of its corresponding population-projection estimate. This may be needed as  higher population orders can contribute to lower empirical projections, since empirical integration need not preserve population degeneracy. Without the correction the bootstrap would therefore generally be inconsistent. This fact has been well known for ordinary U-statistics since \cite{arconesBootstrapStatistics1992, bretagnolleLoisLimitesBootstrap1983} with the canonical example being $f(x,y)=xy$ on centered random variables. Note that even for $\widehat{f}_n=f_n$, the empirical assumptions in \eqref{eq:assumptionsThmEfron} need not follow from the population ones.  

\begin{remark}[When the correction can be omitted]
\label{rem:efron-correction}
Under the assumptions of Theorem~\ref{thm:efronBootstrap},
the correction in \eqref{eq:efronCorrectedKernel} can be omitted if, for every fixed $0\leq j\leq m$,
\begin{align}
      r_n n^{j/2}\binom{n-j}{k_n-j}
    \big\|
        P_{n,[j]}^{\mathrm e,0}
        (\widehat f_n-\widehat f_{n,j}^0)
    \big\|_{L^2(\mu_{[j]}^{(n),\mathrm e})}
    \overset{\mathbb P}{\longrightarrow}0 \label{eq:suffCondNoCorrection}
\end{align}
and, for $m=\infty$, if $ \lim_{M\to\infty}\limsup_{n\to\infty}
    \mathbb P_n\bigl(R_{n,M}^{\mathrm e}(\widehat f_n)>\epsilon\bigr)
    =0$ for all $\epsilon >0$. Under these conditions, the bootstrap statistic $r_nS^{k_n,*}_n(\widehat{f}_n)$ is consistent in the same sense as $r_nS^{k_n,*}_n(g_n)$. To see this apply Theorem~\ref{thm:efronBootstrap} with $\widehat{f}_{n,j}^0 :=P^{\mathrm{e},0}_{n,j}\widehat{f}_n$, so $g_n=\widehat{f}_n$. Then use \eqref{eq:suffCondNoCorrection} to conclude.
\end{remark}
In the following example, no correction is required to achieve bootstrap consistency.

\begin{example}
Consider $f(\mathbf{x}) =x_{12}x_{13}+x_{12}x_{23}+x_{13}x_{23}$, with i.i.d. centered, bounded $X_{ij}^{(2)}$, $1\leq i<j\leq n$,
of positive variance.
Take $k_n=m=3$, $r_n=n^{-3/2}$ and $f_n=\widehat{f}_n=f$. The population
projections satisfy $f^0_{[0]}=f^0_{[1]}=f^0_{[2]}=0$ and $f^0_{[3]}=f$.
Thus, the assumptions of Theorem~\ref{thm:triangularGenU} are fulfilled.

For $\widehat{f}^0_{n,[j]}:=f^0_{n,[j]}$, $0\leq j\leq 3$,
it remains to verify 
\eqref{eq:assumptionsThmEfron} for $j=3$. Since $f$ is bounded and continuous, we have
$f\ksconvP{\psi_{n,[3]}^{\mathrm{e}}}f$ by Definition~\ref{def:KSprobability}.
Hence, by the empirical version of Proposition~\ref{prop:KSforDecomp}
in Lemma~\ref{lem:KSprobabilitySubsequence}, $r_n n^{3/2}P_{n,[3]}^{\mathrm{e},0}\widehat{f}^0_{n,[3]}
    =P_{n,[3]}^{\mathrm{e},0}f
    \ksconvP{\psi_{n,[3]}^{\mathrm{e}}}f$. Thus, Theorem~\ref{thm:efronBootstrap} applies.
To apply Remark~\ref{rem:efron-correction}, note that
the mean satisfies
$\bar{X}^{(2)}_n:=\binom{n}{2}^{-1}\sum_{i<j}X^{(2)}_{ij}
=O_{\mathbb{P}}(n^{-1})$
by Chebyshev's inequality. Therefore,
\begin{align}
    \lVert P_{n,[0]}^{\mathrm{e},0}f
    \rVert_{L^2(\mu^{(n),\mathrm{e}}_{[0]})}
    &=3(\bar{X}_n^{(2)})^2=O_{\mathbb{P}}(n^{-2}), \qquad
    \lVert P_{n,[1]}^{\mathrm{e},0}f
    \rVert_{L^2(\mu^{(n),\mathrm{e}}_{[1]})}
    =0,\nonumber\\
    \lVert P_{n,[2]}^{\mathrm{e},0}f
    \rVert_{L^2(\mu^{(n),\mathrm{e}}_{[2]})}
    &=2\lvert\bar{X}_n^{(2)}\rvert
    \ev\big[(X_{12}^{*,(2)}-\bar{X}^{(2)}_n)^2
    \mid\mathcal{X}_n\big]^{1/2}
    =O_{\mathbb{P}}(n^{-1}).
\end{align}
Consequently, the condition in
\eqref{eq:suffCondNoCorrection} is fulfilled and the correction can be omitted, even though the corrected kernel
\begin{align}
    g_n = f-P_{n,0}^{\mathrm{e},0}f-P_{n,2}^{\mathrm{e},0}f
    &= (x_{12}-\bar{X}^{(2)}_n)(x_{13}-\bar{X}^{(2)}_n)
    +(x_{12}-\bar{X}^{(2)}_n)(x_{23}-\bar{X}^{(2)}_n)
    \nonumber\\
    &\quad +(x_{13}-\bar{X}^{(2)}_n)(x_{23}-\bar{X}^{(2)}_n)
\end{align}
need not equal $f$.
\end{example}

For fixed kernels with $k_n = k$, the correction simplifies because lower order population coarse projections vanish. 

\begin{corollary}[Estimated fixed kernels]\label{cor:efronEstimatedKernel}
Let $f_n=f \in L^2 (\mathcal{S}_{[k]}^{(n)},\mu_{[k]}^{(n)})$ be symmetric on the fixed spaces of Assumption~\ref{assum:spaces} with $\ell_{\max}=k$ and $\psi_{n,\ell}=\mathrm{id}$. Let $m\in[k]$ with $f_j^0=0$ for $0\leq j<m$. Assume
\begin{align}
    P_{n,[m]}^{\mathrm{e},0}\widehat{f}_{n}
    &\ksconvP{\psi_{n,[m]}^{\mathrm{e}}}f_{[m]}^0,
    \qquad
    \sum_{j=m+1}^{k}n^{m-j}\big\lVert P_{n,j}^{\mathrm{e},0}\widehat{f}_n\big\rVert_{L^2(\mu_{[k]}^{(n),\mathrm{e}})}^2\overunderset{\mathbb{P}_n}{n \to \infty}{\longrightarrow}0. \label{eq:assumptionsCorEfron}
\end{align}
Then, \eqref{eq:assertionEfronThm} holds with $r_n = n^{m/2-k}$ and $g_n = \widehat{f}_n-\sum_{j=0}^{m-1}P_{n,j}^{\mathrm{e},0}\widehat{f}_n$.

\end{corollary}

We have the following more tractable representation of the bootstrap statistic
\begin{align}
S_n^{k,*}\bigg(\widehat{f}_n-\sum_{j=0}^{m-1}P_{n,j}^{\mathrm{e},0}\widehat{f}_n\bigg)
&=S_n^{k,*}(\widehat{f}_n)
-\sum_{j=0}^{m-1}\binom{n-j}{k-j}
S_n^{j,*}(P_{n,[j]}^{\mathrm{e},0}\widehat{f}_n),\label{eq:efronFixedKernelCorrectionRep}
\end{align}
which follows by counting the extensions of each index $\mathbf{i}, \lvert \mathbf{i}\rvert = j$ into a $k$-tuple.
Thus the usual centering by the bootstrap expectation suffices at $m=1$, but degenerate cases with $m>1$ generally require correction.

Since the lower population projections vanish, we may use estimates $\widehat{f}_{n,j}^0\equiv 0$ for $j<m$ in $g_n$ and estimate the order-$m$ projection directly from $\widehat{f}_n$. There are the following sufficient conditions for the assumptions in \eqref{eq:assumptionsCorEfron}.

\begin{lemma}\label{lem:suffCondCorEfron}
In Corollary~\ref{cor:efronEstimatedKernel}, the assumptions in \eqref{eq:assumptionsCorEfron} follow from $\widehat{f}_n\ksconvP{\psi_{n,[k]}^{\mathrm{e}}}f$. A sufficient condition for this convergence is
\begin{align}
    \int  f^2\,\mathrm{d}\mu_{[k]}^{(n),\mathrm{e}}
    \overunderset{\mathbb{P}_n}{n \to \infty}{\longrightarrow}\int f^2\,\mathrm{d}\mu_{[k]} \qquad \text{ and } \qquad \big\lVert\widehat{f}_n-f\big\rVert_{L^2(\mu_{[k]}^{(n),\mathrm{e}})} \overunderset{\mathbb{P}_n}{n \to \infty}{\longrightarrow}0.\label{eq:efronEmpiricalSecondMoment}
\end{align}
\end{lemma}

In particular, for a known fixed kernel take $\widehat{f}_n=f$. Then only the empirical law of large numbers (LLN) for $f^2$ remains. This empirical LLN holds in particular under the following diagonal moment condition.

\begin{lemma}[Diagonal moments]\label{lem:efronDiagonalMoments}
Let $\alpha:\{B: \emptyset \neq B \subseteq [k]\} \to \{B: \emptyset \neq B \subseteq [k]\}$ such that $\lvert \alpha(B)\rvert = \lvert B \rvert$. A sufficient condition for the empirical LLN in \eqref{eq:efronEmpiricalSecondMoment} is
\begin{align*}
    \ev\Big[\Big\lvert f\big(
    X_{\alpha(\{1\})}^{(1)},\dots,X_{\alpha(\{k\})}^{(1)},
    X_{\alpha(\{1,2\})}^{(2)},X_{\alpha(\{1,3\})}^{(2)},\dots,
    X_{\alpha([k])}^{(k)}\big)\Big\rvert^{2 \frac{\sum_{\ell=1}^k\ell d_{\ell}}{\sum_{\ell=1}^k\ell \binom{k}{\ell}}}\Big]
    &<\infty
\end{align*}
for every such $\alpha$ with $d_{\ell} := \lvert \{\alpha(B):B\subseteq [k],\lvert B\rvert =\ell\}\rvert$.
\end{lemma}
Note that the maps $\alpha$ act on the coordinate indices separately, not only on the singletons. For ordinary U-statistics, we recover the moment condition with exponent $ 2d_1/k$ of \cite{arconesBootstrapStatistics1992} by restricting the proof to the singleton family only. 

\subsection{Selection of the normalization}\label{sec:selection}

We now keep the kernel order $k$ fixed. To use the normalization $n^{m/2-k}$ (e.g. in Corollary~\ref{cor:efronEstimatedKernel}), $m$ has to be known or consistently estimated. We therefore propose a procedure to select it consistently based on estimating the coarse projections non-parametrically, extending ideas by \cite{chatterjeeHigherorderGraphonTheory2026, menzelBootstrapClusterDependenceTwo2021a}. This yields a version of the singleton multiplier bootstrap for fixed kernels $f$ based on knowledge of just the kernel evaluations $Y_n(f;\mathbf{i})$.

For this procedure, we construct a concrete choice for $\widehat{Y}_n(f_{n,[j]}^0;\mathbf{i})$. For $j \in [k]$ and $\mathbf{i} = \{i_1< \dots < i_j\}$, we define 
\begin{align}
    \widehat{q}^0_n(\mathbf{i})
    &:=\sum_{B\subseteq \mathbf{i}}(-1)^{j-\lvert B\rvert}
    \widehat{q}_{n}(B), \quad 
    \widehat{q}_{n}(B)
    :=\binom{n-\lvert B \rvert}{k-\lvert B \rvert}^{-1} \!\!\!\!\!\!
    \sum_{\substack{1 \leq r_1 < \cdots <r_k \leq n:\\ B \subseteq \{r_1,\dots,r_k\} }}Y_n(f_n;\mathbf{r}). \label{eq:empProjIndex}
\end{align}
In particular, $\widehat{q}_{n}(\emptyset)=\binom{n}{k}^{-1}S_n^k(f_n)$ and $\widehat{q}_n(B)=Y_n(f_n; B)$ for $\lvert B \rvert = k$.

With $f_{j}^0$ as in Corollary~\ref{cor:fixedOrderGenU}, we define $\sigma_j^2:=[k!(k-j)!]^{-1}\lVert f_{j}^0\rVert_{L^2(\mu_{[k]})}^2$, $j\in[m]$. It can be shown that this is the variance of the $j$-th summand $(k!)^{-1}J_{(k)}^1(f_j^0)$ of the limit in Corollary~\ref{cor:fixedOrderGenU}. To select the normalization, define for $j \in [k]$,
\begin{align}
    \widehat{\sigma}_{n,j}^2:=\bigg(j![(k-j)!]^2\binom{n}{j}\bigg)^{-1}\sum_{1 \leq i_1 < \cdots < i_j \leq n}\lvert\widehat{q}^0_{n}(\mathbf{i})\rvert^2.
\end{align}
At order $m$, this estimates $\sigma_m^2$. Lower order $\widehat{\sigma}_{n,j}^2$ converge to zero even if $\sigma^2_j >0$.

For $\tau_n>0$, we define
\begin{align}
    \widehat{m}_n
    &:=\min\left(
    \left\{j\in [k]:
    \widehat{\sigma}_{n,j}^2>\tau_n\right\}\cup\{k\}
    \right).
    \label{eq:normalization-order-selector}
\end{align}
Thus the selection procedure stops at the first empirical variance $\widehat{\sigma}_{n,j}^2$ exceeding the threshold  $\tau_n$ and returns $k$ if none does. It is consistent in the following sense. 

\begin{prop}[Consistency of the selected order]
\label{prop:normalizationOrderSelection}
Suppose the assumptions of Corollary~\ref{cor:fixedOrderGenU} hold for $f_n-\ev[f_n]$ and
some $m\in [k]$. Assume that $\sigma_m^2>0$ and $\tau_n \to 0$ with $n\tau_n \to \infty$ as $n \to \infty$. Then, $\mathbb{P}_n(\widehat{m}_n=m)\underset{n \to \infty}{\longrightarrow} 1$.
\end{prop}

For $j<m$, both the second moment of the projection evaluation and the mean squared error of its estimator are $O(n^{-1})$. Consequently $\mathbb{E}[\widehat{\sigma}_{n,j}^2]=O(n^{-1})$.  At order $m$, the empirical variance converges to a positive constant. The threshold $\tau_n$, e.g., $\tau_n = n^{-1/2}$, separates these cases. For sample-size-dependent kernels, the procedure selects the normalization, not necessarily the principal degree at each finite $n$.

A direct consequence of Proposition~\ref{prop:normalizationOrderSelection} is the following.

\begin{corollary}\label{cor:selectedOrderReplace}
    Under the assumptions of Proposition~\ref{prop:normalizationOrderSelection}, the statements of Theorems~\ref{thm:oracleMultiplierConsistency}, \ref{thm:singletonMultiplierGenU} and \ref{thm:efronBootstrap} and their corollaries remain valid, when $m$ in the bootstrap statistics and its normalization is replaced by $\widehat{m}_n$. 
\end{corollary}

Note that the assumptions in the respective results are still imposed with respect to the true $m$. For the singleton multiplier bootstrap, we have the following concrete construction for fixed kernels based only on kernel evaluations $Y_n(f;\mathbf{i})$.

\begin{corollary}[Singleton multiplier bootstrap from kernel evaluations]
\label{cor:singletonKernelEvaluations}
Suppose the assumptions of Proposition~\ref{prop:normalizationOrderSelection}
hold for a fixed, centered kernel $f \in L^2(\mathcal{S}_{[k]},\mu_{[k]})$. Let $(\xi_i)_{i \in [n]}$ be i.i.d. centered, unit variance multipliers independent of $\mathcal{X}_n$ and
\begin{align*}
    \widetilde{T}^{\mathrm{s},*}_n(f):= \binom{n-\widehat{m}_n}{k-\widehat{m}_n}
\sum_{1 \leq i_1 < \cdots < i_{\widehat{m}_n}\leq n}
\widehat{q}^0_n(\{i_1,\dots, i_{\widehat{m}_n}\})
\prod_{a=1}^{\widehat{m}_n}\xi_{i_a}.
\end{align*}
Then, jointly in the sense of Theorem~\ref{thm:oracleMultiplierConsistency}, 
\begin{align*}
d_{\mathrm{BL}}\big(\mathcal{L}\big(n^{\widehat{m}_n/2-k}
\widetilde{T}^{\mathrm{s},*}_n(f)\big|\mathcal{X}_n\big),\mathcal{L}\big(n^{m/2-k}S_n^{k}(f)\big)\big)
&\overunderset{\mathbb{P}_n}{n\to\infty}{\longrightarrow}0. 
\end{align*}
\end{corollary}

\section{Proofs}
\label{sec:proofs}
We prove our results section by section.

\subsection{Proofs for Section~\ref{sec:decomposition}}\label{sec:proof-decomp}

    \begin{proof}[Proof of Lemma~\ref{lem:moebius}]
        Example~3.10.4 of \cite{stanleyEnumerativeCombinatoricsVolume2012} gives the Möbius function of $\Pi_k([k])$ and \cite[Corollary~3.6]{hanlonGLnqANALOGUEPARTITION} gives the representation of $\widetilde{m}$ in terms of $m$.
    \end{proof}

\begin{proof}[Proof of Proposition~\ref{prop:decomp}]
     The direct sum assertions follow from Lemma~\ref{lem:ONB} (see Chapter~11.3 of \cite{jansonGaussianHilbertSpaces1997}). The respective second representation of the coarse and fine projections follows by expanding them in their orthonormal basis given by Lemma~\ref{lem:ONB} and using orthogonality to see $\ev[f^0_{A}\phi_{\mathbf{i}}]=\ev[f \phi_{\mathbf{i}}]$, for $V(\supp(\mathbf{i}))=A$,  and $\ev[\widetilde{f}^0_{\mathcal{A}}\phi_{\mathbf{i}}]=\ev[f \phi_{\mathbf{i}}]$, for $\mathbf{i} \in \widetilde{\mathcal{I}}_{\mathcal{A}}^0$.
    
    It remains to show the first representation of the projections.
    Let $M_{\mathcal{A}}$ be defined as the closed linear span of the product $M_{A_{1}}\cdots M_{A_{p}}$, for a partial partition $\mathcal{A}=\{A_1,\dots,A_p\}$. Then naturally an orthonormal basis of $M_{\mathcal{A}}$ is given by the set of all $\phi_{\mathbf{i}}$ such that each connected component of
    $\supp(\mathbf{i})$ is contained in some $A \in \mathcal{A}$.
    
   This decomposes into a disjoint union $\bigsqcup_{ \emptyset \preceq \mathcal{B} \preceq \mathcal{A}} \ONB(\widetilde{M}^0_{\mathcal{B}})$,  yielding,
    \begin{align}
           P_{M_{\mathcal{A}}}f =\ev\left[ f \middle| \big(X^{(\lvert S \rvert)}_{S}\big)_{\emptyset \neq S \subseteq A \in \mathcal{A}}\right] = \sum_{ \emptyset \preceq \mathcal{B} \preceq \mathcal{A}}  \widetilde{f}^0_{\mathcal{B}}.
    \end{align}
    As $(\Pi_{\leq k}([k]), \preceq)$ is a finite partially ordered set, the M\"obius inversion formula (e.g. Proposition~3.7.1 of \cite{stanleyEnumerativeCombinatoricsVolume2012}) and Lemma~\ref{lem:moebius} yield the desired representation. 
    
    For the coarse projections use that by Lemma~\ref{lem:ONB}, $P_{M_A}f = \ev[f\vert (X_S^{(\lvert S \rvert)})_{\emptyset \neq S \subseteq A}] = \sum_{B \subseteq A} f_B^0$. Möbius inversion on $(2^{[k]},\subseteq)$ (or inclusion-exclusion) then yields the desired form of $f^0_A$ \cite[Example~3.8.3]{stanleyEnumerativeCombinatoricsVolume2012}.
\end{proof}

Throughout the proofs we often use the following second moment computation for generalized U-statistics, possibly with index-dependence.

\begin{lemma}
\label{lem:secondMoment}
For each $\mathbf{i} \in [n]^k$ with $i_1 < \cdots < i_k$, let
$f_{\mathbf{i}}\in L^2(\mathcal{S}^{(n)}_\mathbf{i},\mu^{(n)}_{\mathbf{i}})$.
For $A\subseteq \mathbf{i}$, denote $f_{\mathbf{i},A}^0:= P_{M_{n,A}^0}f_{\mathbf{i}}$.
Then
\begin{align*}
    \ev\!\Bigg[\Bigg\lvert
    \sum_{1 \leq i_1 < \cdots < i_k \leq n}
    Y_n(f_{\mathbf{i}};\mathbf{i})\Bigg\rvert^2\Bigg]
    &=\sum_{j=0}^k
    \sum_{\substack{A\subseteq[n]: \lvert A\rvert=j}}
    \Bigg\lVert
    \sum_{\substack{1 \leq i_1 < \cdots < i_k \leq n: \\ A \subseteq \mathbf{i}}}
    f_{\mathbf{i},A}^0
    \Bigg\rVert_{L^2(\mu_A^{(n)})}^2.
\end{align*}
\end{lemma}

\begin{proof}
By the coarse decomposition of Proposition~\ref{prop:decomp},
\begin{align*}
    \sum_{1 \leq i_1 < \cdots < i_k \leq n}
    Y_n(f_{\mathbf{i}};\mathbf{i})
    &=\sum_{j=0}^k
    \sum_{\substack{A\subseteq[n]\\\lvert A\rvert=j}}
    Y_n(h_A;A),
    \qquad \text{where }
    h_A:=\sum_{\substack{1 \leq i_1 < \cdots < i_k \leq n: \\ A \subseteq \mathbf{i}}}
    f_{\mathbf{i},A}^0\in M_{n,A}^0.
\end{align*}
Put $\mathcal{F}_{n,A}:=\sigma\big(X_S^{(n,\lvert S\rvert)}:
\emptyset\neq S\subseteq A\big)$.
For $A\neq B \subseteq [n]$, suppose without loss of generality that
$A\cap B\subsetneq A$.
By independence and $h_A\in M_{n,A}^0$,
\begin{align}
    \ev\!\left[Y_n(h_A;A)\mid\mathcal{F}_{n,B}\right]
    &=\ev\!\left[Y_n(h_A;A)\mid\mathcal{F}_{n,A\cap B}\right]=0.
\end{align}
Since $Y_n(h_B;B)$ is $\mathcal{F}_{n,B}$-measurable, $Y_{n}(h_{A};A) \perp Y_{n}(h_B;B)$ if $A \neq B$. This concludes the proof.
\end{proof}

\begin{proof}[Proof of Lemma~\ref{lem:varDecompMain}]
Apply Lemma~\ref{lem:secondMoment} with $f_{\mathbf{i}}=f$ after relabeling. Each $j$-set has $\binom{n-j}{k-j}$ extensions with the same projection, giving the second expression. The first expression follows from $\lVert f_j^0\rVert_2^2=\binom{k}{j}\lVert f_{[j]}^0\rVert_2^2$ and $\binom{n}{j}\binom{n-j}{k-j}=\binom{n}{k}\binom{k}{j}$.
\end{proof}

\subsection{Proofs for Section~\ref{sec:varying-L2}}\label{sec:proof-L2}

We prove Lemma~\ref{lem:KS-properties} and Proposition~\ref{prop:KSforDecomp}.

\begin{proof}[Proof of Lemma~\ref{lem:KS-properties}]
(i) is immediate from the measure approximation property and Definition~\ref{def:L2Convergence}, using $\widetilde{f}_r=h$ as approximants.

(iii) with $a_n=a$, $b_n=b$ and (iv) are properties of the linear asymptotic relation in Theorem~3.27 of \cite{kuwaeVariationalConvergenceMetric2008}.

(v) follows immediately from (iii) with constant coefficients and (iv) using the polarization identity.

If $f_n$ has limits $f$ and $g$, (iv) and positive definiteness of norms imply $f=g$ in $L^2$. Taking $g_n=g\equiv 0$ in (iv) shows that $f_n \ksconv{\psi_n} 0$ implies $\lVert f_n\rVert_{L^2(\mu_n)}\to 0$. For the converse take $\widetilde{f}_r\equiv0$ in Definition~\ref{def:L2Convergence}. This proves (ii).

(iii) with arbitrary $a_n,b_n$ then follows by (ii). 
\end{proof}

\begin{proof}[Proof of Proposition~\ref{prop:KSforDecomp}]
The reverse implication follows by the generalized Hoeffding decomposition and Lemma~\ref{lem:KS-properties}(iii). 

For the forward implication, approximate $f$ in $L^2(\mathcal{S}_{[k]},\mu_{[k]})$ by $(\widetilde{f}_{r})_{r \in \mathbb{N}} \subseteq C^{\mu_{[k]}}_{\text{b}}(\mathcal{S}_{[k]})$, where the $\widetilde{f}_r$ are linear combinations of $g_r(x)=\prod_{\emptyset \neq A\subseteq [k]}g_{r,A}(x_A)$ with $g_{r,A}\in C^{\mu_{\lvert A \rvert}}_{\text{b}}(\mathcal{S}_{|A|})$ for $r \in \mathbb{N}$. Such functions are dense in $L^2(\mathcal{S}_{[k]},\mu_{[k]})$ and Lemma~\ref{lem:KS-properties}(i), (iv) shows that these approximants are admissible in Definition~\ref{def:L2Convergence}. 

Let $\emptyset \preceq \mathcal{B} \preceq \mathcal{A}$ be fixed and set $\mathcal{C} := \{\emptyset \neq S \subseteq [k]: S \subseteq B \text{ for some } B \in \mathcal{B}\}$. Using the product structure, we have
\begin{align}
    \ev\left[g_r\circ\psi_n\middle|(X^{(n,\lvert S \rvert)}_{S})_{S\in \mathcal{C}}\right]
        (x^{(n)}) 
    &=\bigg(\prod_{A \not \in\mathcal{C}}
            \int_{\mathcal{S}^{(n)}_{|A|}}
                g_{r,A}\circ\psi_{n,|A|}\,d\mu^{(n)}_{|A|}\bigg)
        g^{\psi}_{r,\mathcal{C}}(x^{(n)}_\mathcal{C}), \nonumber\\
    \ev\left[g_r\middle|
       (X^{(\lvert S \rvert)}_{S})_{S\in \mathcal{C}}\right]
        \circ\psi_n(x^{(n)})
    &=\bigg(\prod_{A \not\in\mathcal{C}}
            \int_{\mathcal{S}_{|A|}}g_{r,A}\,d\mu_{|A|}\bigg)
       g^{\psi}_{r,\mathcal{C}}(x^{(n)}_\mathcal{C}),
        \label{eq:tensor-condexp-int}
\end{align}
where $g^{\psi}_{r,\mathcal{C}}:=  \prod_{A\in\mathcal{C}}
            g_{r,A}\circ\psi_{n,|A|}$.
Furthermore, Lemma~\ref{lem:KS-properties}(i),(iv) gives for $\emptyset \neq A \subseteq [k]$
\begin{align}
    \lVert g_{r,A}\circ\psi_{n,|A|}\rVert_{L^2(\mu^{(n)}_{|A|})}
    \underset{n \to \infty }{\longrightarrow}
    \lVert g_{r,A}\rVert_{L^2(\mu_{|A|})}.
    \label{eq:tensor-factor-norm-convergence}
\end{align}

Consequently, with the representation of \eqref{eq:tensor-condexp-int} and the product structure, the measure approximation property and \eqref{eq:tensor-factor-norm-convergence} imply
\begin{align}
    &\left\lVert
        \ev\left[g_r\circ\psi_n \middle| (X^{(n,\lvert S \rvert)}_{S})_{S\in\mathcal{C}}\right]
        -\ev\left[g_r \middle| (X^{(\lvert S \rvert)}_{S})_{S\in\mathcal{C}}\right]\circ\psi_n
      \right\rVert_{L^2(\mu_{[k]}^{(n)})}\nonumber\\
      &=\big\lVert
           g^{\psi}_{r,\mathcal{C}}\big\rVert_{L^2(\mu_{[k]}^{(n)})}\bigg\lvert\prod_{A \not\in \mathcal{C}} \int_{\mathcal{S}^{(n)}_{|A|}}
                g_{r,A}\circ\psi_{n,|A|}\,d\mu^{(n)}_{|A|} - \prod_{A \not\in \mathcal{C}}
            \int_{\mathcal{S}_{|A|}}g_{r,A}\,d\mu_{|A|} \bigg\rvert \underset{n \to \infty}{\longrightarrow}0. \label{eq:condexp-L2-convergence}
\end{align}
By linearity, the same holds for $\widetilde{f}_r$. The representation of $\widetilde{f}^0_{\mathcal{A}}$ of Proposition~\ref{prop:decomp}, the triangle inequality and
\eqref{eq:condexp-L2-convergence} yield, for each fixed $r$,
\begin{align}\label{eq:projection-comparison}
    \big\lVert
        P_{\widetilde{M}^{0}_{n,\mathcal{A}}}\big(\widetilde{f}_{r} \circ \psi_n\big)
        - \widetilde{f}^{0}_{r,\mathcal{A}} \circ \psi_n
    \big\rVert_{L^{2}(\mu_{[k]}^{(n)})}
    \underset{n \to \infty}{\longrightarrow} 0.
\end{align}
Moreover, since the orthogonal projection $P_{\widetilde{M}^{0}_{n,\mathcal{A}}}$ is an $L^2$-contraction, we have
\begin{align}
    \big\lVert
        \widetilde{f}^{0}_{r,\mathcal{A}} \circ \psi_n
        - \widetilde{f}^{0}_{n,\mathcal{A}}
    \big\rVert_{L^{2}(\mu_{[k]}^{(n)})}
    &\leq
    \big\lVert
        \widetilde{f}^{0}_{r,\mathcal{A}} \circ \psi_n
        - P_{\widetilde{M}^{0}_{n,\mathcal{A}}}\big(\widetilde{f}_{r} \circ \psi_n\big)
    \big\rVert_{L^{2}(\mu_{[k]}^{(n)})}
    + \big\lVert
        \widetilde{f}_{r} \circ \psi_n - f_n
    \big\rVert_{L^{2}(\mu_{[k]}^{(n)})}. \nonumber
\end{align}
Taking $\limsup_{n \to \infty}$ and then $\lim_{r \to \infty}$, the first
summand vanishes by \eqref{eq:projection-comparison}, and the second by the
assumed $f_n \ksconv{\psi_n} f$. 

By the linearity of \eqref{eq:tensor-condexp-int} and the assumed form of $\widetilde{f}_r$, we have $\widetilde{f}^0_{r,\mathcal{A}}:= P_{\widetilde{M}^0_{\mathcal{A}}}\widetilde{f}_{r} \in C^{\mu}_b(\mathcal{S})$. Furthermore, by the $L^2$-contraction property of $P_{\widetilde{M}^{0}_{\mathcal{A}}}$ and the choice of $\widetilde{f}_r$, $\big\lVert
        \widetilde{f}^{0}_{r,\mathcal{A}} - \widetilde{f}^{0}_{\mathcal{A}}
    \big\rVert_{L^{2}(\mu)}
    \leq \big\lVert \widetilde{f}_{r} - f \big\rVert_{L^{2}(\mu)}
    \underset{r \to \infty}{\longrightarrow} 0$,
concluding the proof. 
\end{proof}

\subsection{Proofs for Section~\ref{sec:limiting}} \label{sec:proof-triangular}

We first prove Theorem~\ref{thm:triangularGeneral} and then, relying on it, Theorem~\ref{thm:triangularGenU}.

\subsubsection{Proof of Theorem~\ref{thm:triangularGeneral}}\label{sec:PfTriangularLimitANDGeneral}

The proof follows the strategy of \cite[Theorem~11.45]{jansonGaussianHilbertSpaces1997} and reuses some parts of it. The new ingredients necessitated by sample-size-dependence are commutation of projections with strong $L^2$-limits (Proposition~\ref{prop:KSforDecomp}) and bounded tensor approximations preserving the decomposition (Lemma~\ref{lem:unifApproxStep5}). We first establish a second-moment bound, then joint Gaussian convergence for kernels in $\widetilde{M}_{n,\{[\ell]\}}^0$, and finally pass from bounded products to general kernels. 

The following Lemma slightly generalizes Lemma~11.44 of \cite{jansonGaussianHilbertSpaces1997} from spaces $\widetilde{M}^0_{[\ell]}$ to $M^0_{A}$.

\begin{lemma}\label{lem:varUpperBound}
    For all $n \in \mathbb{N}$, let
    $f_{n} \in M^{0}_{n,A} \subseteq
    L^{2}(\mathcal{S}^{(n)},\mu^{(n)})$.
    \begin{longlist} 
        \item For every $g$,
        \begin{align*}
            \mathbb{E}\left[ \lvert S^{k}_{n}(f_{n};g) \rvert^{2} \right]
            &\leq \lvert A\rvert!\, (n-\lvert A\rvert)_{k-\lvert A\rvert}\, \lVert f_{n} \rVert_{2}^{2}
                \sum_{\mathbf{i}}^{*}
                 g^2\left( \mathbf{i}/n \right) \leq \lvert A\rvert!\, n^{2k-\lvert A\rvert}\, \lVert f_{n} \rVert_{2}^{2}\, \sup g^2.
        \end{align*}
        \item If $g \in L^{2}([0,1]^{k})$, then
        \begin{align*}
            \mathbb{E}\left[ \lvert \bar{S}^{k}_{n}(f_{n};g) \rvert^{2} \right]
            \leq \lvert A\rvert!\, n^{2k-\lvert A\rvert}\, \lVert f_{n} \rVert_{2}^{2}\, \lVert g \rVert_{2}^{2}.
        \end{align*}
        \item If $g$ is bounded and a.e.\ continuous on $[0,1]^{k}$ and
        $\sup_n\lVert f_{n} \rVert_{2} < \infty$,
        \begin{align*}
            n^{\lvert A\rvert-2k}\, \mathbb{E}\left[ \lvert S^{k}_{n}(f_{n};g)
                - \bar{S}^{k}_{n}(f_{n};g) \rvert^{2} \right]
            \underset{n\to\infty}{\longrightarrow} 0.
        \end{align*}
    \end{longlist}
\end{lemma}
\begin{proof}
For (i), for each ordered tuple $\mathbf{j}=(j_1,\dots,j_k)$ of distinct
indices, write $\mathbf{j}(A):=\{j_a:a\in A\}$ and let
$f_n^{\mathbf{j}}$ denote the relabeling of $f_n$ from $A$ to
$\mathbf{j}(A)$ induced by $a\mapsto j_a$.
We have $f_n^{\mathbf{j}}\in M_{n,\mathbf{j}(A)}^0$.
Grouping by $\mathbf{j}(A)$ gives
\begin{align}
    S_n^k(f_n;g)
    &=\sum_{1 \leq i_1 < \cdots < i_{\lvert A \rvert } \leq n}
    Y_n(h_\mathbf{i};\mathbf{i}),
    \qquad \text{where }
    h_\mathbf{i}:=\sum_{\mathbf{j}:\,\mathbf{j}(A)=\mathbf{i}}^{*}
    g(\mathbf{j}/n)f_n^{\mathbf{j}}\in M_{n,\mathbf{i}}^0.
\end{align}
For each $\mathbf{i}$, there are exactly $\lvert A\rvert!(n-\lvert A \rvert )_{k-\lvert A \rvert}$ ordered tuples
$\mathbf{j}$ with $\mathbf{j}(A)=\mathbf{i}$.
Thus Lemma~\ref{lem:secondMoment} and the Cauchy--Schwarz inequality give
\begin{align}
    \ev\!\left[\lvert S_n^k(f_n;g)\rvert^2\right]
    &=\sum_{1 \leq i_1 < \cdots < i_{\lvert A \rvert } \leq n}
    \lVert h_{\mathbf{i}}\rVert_2^2
    \leq \lvert A \rvert!(n-\lvert A \rvert)_{k-\lvert A \rvert}\lVert f_n\rVert_{L^2(\mu_{[k]}^{(n)})}^2
    \sum_{\mathbf{j}}^{*}\lvert g(\mathbf{j}/n)\rvert^2\\
    &\leq \lvert A \rvert!\,n^{2k-\lvert A \rvert}\lVert f_n\rVert_{L^2(\mu_{[k]}^{(n)})}^2
    \sup g^2. \nonumber
\end{align}
 
    For (ii), use the definition of $\bar{S}^{k}_{n}$. This bound follows from (i) and
    $\sum^*|\bar g_n(\mathbf{i}/n)|^2\leq n^k\lVert g\rVert_2^2$, because $\bar{g}_{n}$ is an orthogonal projection of $g$.
 
    For (iii), define $g_{n}$ on $(0,1]^{k}$ by $g_{n}( t_{1},\dots,t_{k})=g\left( \frac{i_{1}}{n},\dots, \frac{i_{k}}{n} \right)$, when $\frac{i_{j} -1}{n} < t_{j} \leq \frac{i_{j}}{n}$, for $j \in [k]$. By (i),
    \begin{align}
        n^{\lvert A\rvert-2k}\, \mathbb{E}\left[ \lvert S^{k}_{n}(f_{n};g)
            - \bar{S}^{k}_{n}(f_{n};g) \rvert^{2} \right]
        &\leq \lvert A\rvert!\, \lVert f_{n} \rVert_{2}^{2}\,
            \lVert g_{n}-\bar{g}_{n} \rVert^{2}_{L^{2}([0,1]^{k})}.
    \end{align}
    Since $g$ is a.e.\ continuous, $g_{n}-\bar{g}_{n} \to 0$ a.e. The Dominated Convergence Theorem together with $\sup_n\lVert f_{n} \rVert_{2} < \infty$ then proves (iii).
\end{proof}

To transfer from tensor products to general functions in the following proofs, we use the following approximation, which preserves the generalized Hoeffding decomposition. 
\begin{lemma}\label{lem:unifApproxStep5}
     Under Assumption~\ref{assum:spaces} with $\ell_{\max}=k$, let $f_{n} \in \widetilde{M}^{0}_{n,\mathcal{A}}$ and
    $f \in \widetilde{M}^{0}_{\mathcal{A}}$ with $f_{n} \ksconv{\psi_{n,[k]}} f$. Then, for each $u \in
    \mathbb{N}$, there exist functions $f_{n,u}$, which are linear combinations of
    functions in
    $\prod_{A \in \mathcal{A}} \widetilde{M}^{0}_{n,A}$,
    and functions $f_{u} \in \widetilde{M}^{0}_{\mathcal{A}} \cap C^{\mu}_{\text{b}}(\mathcal{S})$ such that
    \begin{longlist} 
        \item $f_{n,u} \ksconv{\psi_{n,[k]}} f_{u}$,
        \item there exists a constant $C_u<\infty$, $\lVert f_{n,u}\rVert_{\infty}\leq C_u$ uniformly in $n$,
        \item $\lVert f_{n,u} - f_{n} \rVert_{L^{2}(\mu_{[k]}^{(n)})}
        \underset{n\to\infty}{\longrightarrow}
        \lVert f_{u} - f \rVert_{L^{2}(\mu)}$,
        \item $\lVert f_{u} - f \rVert_{L^{2}(\mu)}
        \underset{u\to\infty}{\longrightarrow} 0$.
    \end{longlist}
    For fixed $u$, the factors in $\widetilde{M}^0_{n,A}$, $A \in \mathcal{A},$ may be chosen bounded uniformly in $n$, with each one converging strongly in $L^2$ to factors in $\widetilde{M}^0_{A}$.
\end{lemma}

\begin{proof}
Separability and density of $C_{\text{b}}(\mathcal{S}_{\ell})$ allow us to choose an orthonormal basis with continuous, bounded $\{\phi_i^\ell\}_{i\in\mathcal{I}_\ell}\subseteq C_{\text{b}}(\mathcal{S}_{\ell})$ of $L^2(\mathcal{S}_{\ell},\mu_\ell)$ for each $\ell \in [k]$ such that $\phi_0^\ell \equiv 1$ and $\int\phi_i^\ell\,d\mu_\ell=0$ for $i\neq0$. We may therefore assume that the associated product basis of $L^2(\mathcal{S}_{[k]},\mu_{[k]})$ in Section~\ref{sec:decomposition} consists of basis functions $\phi_{\mathbf{i}}\in C_{\text{b}}(\mathcal{S})$.

We truncate the basis expansion of Proposition~\ref{prop:decomp} and define
\begin{align}
    f_u
    :=\sum_{\mathbf{i} \in \widetilde{\mathcal{I}}^{0, (u)}_{\mathcal{A}}}
        \langle f,\phi_{\mathbf{i}}\rangle_{L^2(\mu)}
        \phi_{\mathbf{i}}, \quad \text{where }\, \widetilde{\mathcal{I}}^{0, (u)}_{\mathcal{A}} := \{\mathbf{i} \in \widetilde{\mathcal{I}}^0_{\mathcal{A}}: i_B \leq u \text{ for all } \emptyset\neq  B \subseteq [k] \}.
\end{align}
By construction, for each $u$, $f_u \in C_{\text{b}}(\mathcal{S})$, and by Lemma~\ref{lem:ONB} 
$f_u \in \widetilde{M}^0_{\mathcal{A}}$. Since $\widetilde{\mathcal{I}}^{0, (u)}_{\mathcal{A}} \underset{u\to\infty}{\longrightarrow} \widetilde{\mathcal{I}}^{0}_{\mathcal{A}}$, Parseval's identity proves part (iv).

For each $\ell \in [k]$, define $ \phi_0^{\ell,(n)} \equiv1$ and $\phi_i^{\ell,(n)} :=\phi_i^{\ell}\circ\psi_{n,\ell}
        -\int_{\mathcal{S}_{\ell}^{(n)}}
        \phi_i^{\ell}\circ\psi_{n,\ell}\,d\mu_{\ell}^{(n)}$ for $i\neq0$.
These functions are centered for $i\neq0$ and satisfy
$\lVert\phi_i^{\ell,(n)}\rVert_{\infty}
\leq 2\lVert\phi_i^{\ell}\rVert_{\infty}$ uniformly in $n$.
As $\phi_i^\ell\in C_{\text{b}}(\mathcal{S}_\ell)$, by Definition~\ref{def:measure_approximation} the subtracted means converge
to $\int\phi_i^{\ell}\,d\mu_{\ell}=0$, for $i \neq 0$, so
\begin{align}
    \lVert \phi_i^{\ell,(n)}-\phi_i^{\ell}\circ\psi_{n,\ell} \rVert_{L^2(\mu_{\ell}^{(n)})}
    \underset{n\to\infty}{\longrightarrow}0
    \qquad\text{for each }i \in \mathcal{I}_{\ell}.
    \label{eq:factorBasisConvergence}
\end{align}

For $\mathbf{i}\in\widetilde{\mathcal{I}}^{0,(u)}_{\mathcal{A}}$, set $\phi_{\mathbf{i}}^{(n)} :=\prod_{\emptyset\neq B\subseteq[k]} \phi_{i_B}^{|B|,(n)}$.
The functions $\phi_{i_B}^{\lvert B\rvert,(n)}$ and $\phi_{i_B}^{\lvert B\rvert}\circ\psi_{n,\lvert B\rvert}$ are uniformly bounded in $n$ for fixed $\mathbf{i}$. A telescoping expansion therefore gives for a constant $C_{\mathbf{i}}>0$,
\begin{align}
    \left\lVert\phi_{\mathbf{i}}^{(n)}-\phi_{\mathbf{i}}\circ\psi_n\right\rVert_{L^2(\mu_{[k]}^{(n)})}
    &\leq C_{\mathbf{i}}\sum_{\emptyset\neq B\subseteq[k]}
    \left\lVert\phi_{i_B}^{\lvert B\rvert,(n)}-\phi_{i_B}^{\lvert B\rvert}\circ\psi_{n,\lvert B\rvert}\right\rVert_{L^2(\mu_{\lvert B\rvert}^{(n)})}
    \underset{n\to\infty}{\longrightarrow}0
\end{align}
by \eqref{eq:factorBasisConvergence}. Since $\phi_{\mathbf{i}}\in C_{\mathrm{b}}(\mathcal{S})$, this proves $\phi_{\mathbf{i}}^{(n)}\ksconv{\psi_{n,[k]}}\phi_{\mathbf{i}}$ for each
$\mathbf{i}\in\widetilde{\mathcal{I}}^{0,(u)}_{\mathcal{A}}$.

For every $n$, define $f_{n,u}:=\sum_{\mathbf{i}\in\widetilde{\mathcal{I}}^{0,(u)}_{\mathcal{A}}}\langle f,\phi_{\mathbf{i}}\rangle_{L^2(\mu)} \phi_{\mathbf{i}}^{(n)}$.
Grouping the factors of $\phi_{\mathbf{i}}^{(n)}$
according to the connected components $A \in \mathcal{A}$ of
$\supp(\mathbf{i})$, centeredness and the product structure of
$\mu^{(n)}$ give
$\phi_{\mathbf{i}}^{(n)}
\in \prod_{A \in \mathcal{A}}\widetilde{M}_{n,A}^{0}$.
Hence $f_{n,u}$ is of the desired form. As $\sup_n\lVert\phi_{\mathbf{i}}^{(n)}\rVert_{\infty}<\infty$ by the bounds for each factor, part~(ii) follows. 

By the triangle inequality,
\begin{align}
    \big\lVert f_{n,u} - f_u\circ\psi_n
    \big\rVert_{L^2(\mu_{[k]}^{(n)})}
    &\leq\sum_{\mathbf{i}\in\widetilde{\mathcal{I}}^{0,(u)}_{\mathcal{A}}}
        \big\lvert\langle f,\phi_{\mathbf{i}}\rangle_{L^2(\mu)}\big\rvert
        \big\lVert \phi_{\mathbf{i}}^{(n)} - \phi_{\mathbf{i}}\circ\psi_n
        \big\rVert_{L^2(\mu_{[k]}^{(n)})}
        \underset{n\to\infty}{\longrightarrow}0.
\end{align}
This proves part (i), as $f_u$ $\in C_{\text{b}}(\mathcal{S})$ for each $u$.

Finally, part (iii) follows from part (i) and the assumed
$f_n\ksconv{\psi_{n,[k]}}f$ by Lemma~\ref{lem:KS-properties}(iv).
\end{proof}

We now show convergence of statistics $n^{-\ell/2}S^{\ell}_{n}(f_{n};g)$ with $f_n \in \widetilde{M}^0_{n,[\ell]}$ to Gaussians using the method of moments. 
\begin{lemma}\label{lem:methMom}
Under Assumption~\ref{assum:spaces} with $\ell_{\max}=k$, let $f_{n} \in \widetilde{M}^{0}_{n,[\ell]} \subseteq L^2(\mathcal{S}^{(n)}_{[k]},\mu^{(n)}_{[k]})$ and $g= \boldsymbol{1}_{(a_{1},b_{1}]}\otimes \cdots \otimes \boldsymbol{1}_{(a_{\ell},b_{\ell}]}$ with $0\leq a_{1}<b_{1}\leq a_{2}<b_{2}\leq \cdots \leq a_{\ell}< b_{\ell}\leq 1$ for $\ell \in [k]$. Assume that $f_n\ksconv{\psi_{n,[k]}} f$. Then $n^{-\ell/2}S^{\ell}_{n}(f_{n};g) \overset{\text{D}}{\longrightarrow} \widetilde{J}^{2}_{\ell}(f \otimes g)$, jointly for finitely many $\ell \in [k]$, $f_{n}$ and $g$ of this form.
\end{lemma} 

\begin{proof}
Let $(f_{n,j},g_j)$, $j\in[K]$, satisfy the assumptions of Lemma~\ref{lem:methMom}, with respective orders $\ell_j$ and additionally assume $\sup_n\lVert f_{n,j}\rVert_{\infty}<\infty$. We use the following moment computation in the proof of \cite[Lemma~11.46]{jansonGaussianHilbertSpaces1997}, which is unchanged under sample-size-dependence of the kernel and the boundedness assumption. For every $m\geq1$ and $j_1,\dots,j_m\in[K]$,
    \begin{align}
        \mathbb{E}\left[ \prod_{s=1}^m n^{-\ell_{j_s}/2}S^{\ell_{j_s}}_{n}(f_{n,j_s};g_{j_s}) \right] &= \begin{cases}
            \displaystyle\sum_{G} \displaystyle\prod^{m/2}_{s=1} \langle f_{n,j_{e_{s,1}}}, f_{n,j_{e_{s,2}}}\rangle\langle g_{j_{e_{s,1}}},g_{j_{e_{s,2}}} \rangle+o(1), &\text{if } m \text{ even}\\
            o(1),  &\text{if } m \text{ odd}
        \end{cases} \label{eq:jansonMoments}
    \end{align}
    where the sum runs over all complete pairings $G$ of $[m]$ whose pairs $(e_{s,1},e_{s,2})$ satisfy $\ell_{j_{e_{s,1}}} = \ell_{j_{e_{s,2}}}$ for every $s \in [m/2]$.

Thus by Lemma~\ref{lem:KS-properties}(v) for even $m$, \eqref{eq:jansonMoments} converges to
\begin{align*}
            \sum_{G} \prod^{m/2}_{s=1} \langle f_{j_{e_{s,1}}}, f_{j_{e_{s,2}}}\rangle\langle g_{j_{e_{s,1}}},g_{j_{e_{s,2}}} \rangle = \mathbb{E}\bigg[\prod_{s=1}^m  \widetilde{J}^{2}_{\ell_{j_s}}(f_{j_s} \otimes g_{j_s}) \bigg]
\end{align*}
as $n \to \infty$. Here the equality uses \cite[Theorem~1.36]{jansonGaussianHilbertSpaces1997} and $\widetilde{J}^{2}_{\ell_{j_s}}(f_{j_s}\otimes g_{j_s}) \sim \mathcal{N}(0,\lVert f_{j_s} \rVert^{2}_{2}\lVert g_{j_s}  \rVert^{2}_{2})$ for $s \in [m]$. The limiting vector is jointly Gaussian by construction. Its covariance is zero for $\ell_i\ne\ell_j$ because the ranges are orthogonal, and otherwise equals $\langle f_i,f_j\rangle\langle g_i,g_j\rangle$ by isometry. As $m \in \mathbb{N}$ was arbitrary, the assertion follows for bounded $f_n$ by the method of moments \cite[Theorem~30.2]{billingsleyProbabilityMeasure1995},  and the Cram\'er--Wold theorem. 

For not necessarily bounded kernels, apply Lemma~\ref{lem:unifApproxStep5} with $\mathcal{A}=\{[\ell]\}$ to obtain bounded $f_{n,u}\ksconv{\psi_{n,[k]}}f_u$. By the preceding argument, we have $n^{-\ell/2} S^{\ell}_{n}(f_{n,u};g)
        \overset{\text{D}}{\longrightarrow}
        \widetilde{J}^{2}_{\ell}(f_{u} \otimes g)$, with joint convergence, as above.   
 
    First, as $f_{n,u} - f_{n} \in \widetilde{M}^{0}_{n,[\ell]}$ by linearity, the
    Chebyshev inequality and Lemma~\ref{lem:varUpperBound}(i) give, for
    every $\epsilon > 0$,
    \begin{align}
        \mathbb{P}_n\big( n^{-\ell/2}
            \big\lvert S^{\ell}_{n}(f_{n,u};g) - S^{\ell}_{n}(f_{n};g) \big\rvert \geq \epsilon \big)
        &\leq \frac{\ell!}{\epsilon^2}  \lVert f_{n,u} - f_{n} \rVert_{2}^{2}\,
            (\sup\lvert g \rvert)^{2}.
            \label{eq:truncConditionSample}
    \end{align}
    Taking $\limsup_{n\to\infty}$ and then $u\to\infty$, this vanishes by Lemma~\ref{lem:unifApproxStep5}(iii) and (iv).
    
    Second, as $\widetilde{J}^{2}_{\ell}$ is a linear isometry,
    \begin{align}
        \mathbb{E}\left[ \big( \widetilde{J}^{2}_{\ell}(f_{u} \otimes g)
            - \widetilde{J}^{2}_{\ell}(f \otimes g) \big)^{2} \right]
        = \lVert f_{u} - f \rVert_{L^{2}(\mu)}^{2}\,
            \lVert g \rVert_{2}^{2}
        \underset{u\to\infty}{\longrightarrow} 0,
        \label{eq:truncConditionLimit}
    \end{align}
    so that $\widetilde{J}^{2}_{\ell}(f_{u} \otimes g)
    \overset{\text{D}}{\longrightarrow} \widetilde{J}^{2}_{\ell}(f \otimes g)$ as
    $u \to \infty$ by Lemma~\ref{lem:unifApproxStep5}(iv) and boundedness of $g$. 
    Summing \eqref{eq:truncConditionSample} and \eqref{eq:truncConditionLimit} over the finite family $(f_{n,j})_j$, respectively, and applying \cite[Theorem~4.2]{billingsleyConvergenceProbabilityMeasures1968} and the Cram\'er--Wold theorem prove the desired joint convergence.
\end{proof}

Before we turn to finishing the proof of Theorem~\ref{thm:triangularGeneral}, we record the following intermediate result from the proof of Theorem~11.45 in \cite{jansonGaussianHilbertSpaces1997}.
\begin{lemma}\label{lem:jansonSteps1to4}
Under Assumption~\ref{assum:spaces} with $\ell_{\max}=k$, fix $ \mathcal{A} \in\Pi_{\leq k}([k])$. Let $f_n$ be a finite linear combination of products $\prod_{A\in\mathcal{A}}h_{n,A}$, where
$h_{n,A}\in\widetilde M_{n,A}^0$ are uniformly bounded and  $h_{n,A} \ksconv{\psi_{n,[k]}}h_A\in\widetilde M_A^0$. Let $f$ be the corresponding linear combination of $\prod_{A \in \mathcal{A}}h_A$. If $g$ is a finite linear combination of functions $\boldsymbol{1}_{(a_1,b_1]}\otimes\cdots\otimes\boldsymbol{1}_{(a_k,b_k]}$ with pairwise disjoint intervals in $[0,1]$, then
\begin{align}
n^{\lvert\cup\mathcal{A}\rvert/2-k}\bar S_n^k(f_n;g)
&\overset{\mathrm{D}}{\longrightarrow}J^2(f\otimes g),
\end{align}
jointly for finitely many such $f_n$ and $g$.
\end{lemma}
    \begin{proof}
       Use Lemma~\ref{lem:methMom} in place of \cite[Lemma~11.46]{jansonGaussianHilbertSpaces1997} Steps~1 to~4 in the proof of \cite[Theorem~11.45]{jansonGaussianHilbertSpaces1997} to show the assertion. The arguments therein apply unchanged as the remainders are uniform in $n$ under the assumed bounds on the factors $h_{n,A}$.
    \end{proof}

\begin{proof}[Proof of Theorem~\ref{thm:triangularGeneral}]
    In this proof it remains to transfer Lemma~\ref{lem:jansonSteps1to4} to arbitrary functions in $\widetilde{M}_{n,\mathcal{A}}^0$ using the approximations of Lemma~\ref{lem:unifApproxStep5} and then assemble the limit for arbitrary $f_n \in L^2(\mathcal{S}^{(n)}_{[k]}, \mu^{(n)}_{[k]})$ using the generalized Hoeffding decomposition. 
    
    \paragraph*{Approximation of fine projections} In this step, we transfer the result of Lemma~\ref{lem:jansonSteps1to4} to functions in $\widetilde{M}^0_{n,\mathcal{A}}$ and $L^2([0,1]^k)$, respectively. As functions $g$ as in Lemma~\ref{lem:jansonSteps1to4} are dense in $L^2([0,1]^k)$, there are $(g_u)_u$ such that $\lVert g_{u}-g \rVert_{2} \underset{u \to \infty}{\longrightarrow} 0$. 
    Lemma~\ref{lem:unifApproxStep5} supplies approximants $f_{n,u} \ksconv{\psi_{n,[k]}} f_{u}$ of the form considered in Lemma~\ref{lem:jansonSteps1to4}.
   
   Since $f_{n,u} - f_{n} \in \widetilde{M}^{0}_{n,\mathcal{A}}$, by the 
Cauchy--Schwarz inequalities and Lemma~\ref{lem:varUpperBound}(ii),
\begin{align*}
   n^{\lvert \cup \mathcal{A}\rvert-2k}\ev \big[\big|
\bar S_n^k(f_{n,u};g_u)-\bar S_n^k(f_n;g)\big|^2\big]
&\leq2\lvert \cup \mathcal{A}\rvert!\left(
\lVert f_{n,u}-f_n\rVert_2^2\lVert g_u\rVert_2^2
+\lVert f_n\rVert_2^2\lVert g_u-g\rVert_2^2\right).
\end{align*}
Taking $\limsup_{n\to\infty}$ and then letting
$u \to \infty$, this converges to $0$, by boundedness and Lemma~\ref{lem:unifApproxStep5}(iii),(iv).

Secondly, the convergence $J^{2}(f_{u} \otimes g_{u}) \overset{\text{D}}{\longrightarrow}J^{2}(f\otimes g)$ follows since $J^2_{\mathcal{A}}$ is bounded by its construction from linear isometries. 
    
Therefore \cite[Theorem~4.2]{billingsleyConvergenceProbabilityMeasures1968} proves convergence for arbitrary $f_n \in \widetilde{M}^0_{n,\mathcal{A}}$ and arbitrary $g\in L^2$. Joint convergence follows by taking the approximations above simultaneously and summing the componentwise bounds.

\paragraph*{Assembly of the decomposition} For $j\leq m$, Proposition~\ref{prop:KSforDecomp} transfers the strong convergence of $n^{(m-j)/2}f_{n,j}^0$ to each fine projection with $\lvert \cup \mathcal{A}\rvert = j$. Applying the preceding result to these scaled projections and summing with the continuous mapping theorem gives, jointly,
\begin{align}
n^{m/2-k}\bar S_n^k(f_{n,j}^0;g) = n^{j/2-k}\bar{S}^{k}_{n}(n^{(m- j)/2}f^{0}_{n,j};g)
&\overset{\mathrm{D}}{\longrightarrow}J^2(f_j^0\otimes g).
\label{eq:triangularLimit_jOrder}
\end{align}
For $\lvert A\rvert=j>m$, we have $\lVert f_{n,A}^0\rVert_2\leq\lVert f_{n,j}^0\rVert_2=O(1)$. Lemma~\ref{lem:varUpperBound}(ii) therefore gives
$n^{m-2k}\mathbb E[|\bar S_n^k(f_{n,A}^0;g)|^2]=O(n^{m-j})=o(1)$.
Thus the finite sum of these terms tends to zero in $L^2$. Adding it to the sum in \eqref{eq:triangularLimit_jOrder} using Slutsky's theorem proves the assertion for $\bar S_n^k(f_n;g)$.

For bounded, almost-everywhere continuous $g$, apply Lemma~\ref{lem:varUpperBound}(iii) to each scaled coarse projection of order at most $m$. The orders $j>m$ are negligible for both $S_n^k$ and $\bar S_n^k$ by parts (i) and (ii). Hence, the same joint limit holds for $n^{m/2-k}S_n^k(f_{n};g)$.
\end{proof}

\subsubsection{Proofs of Theorem~\ref{thm:triangularGenU} and Corollary~\ref{cor:fixedOrderGenU}}\label{sec:proofs-truncation}

\begin{proof}[Proof of Lemma~\ref{lem:J2-to-J1}]
    Take $\widetilde{J}_{\ell}(f)=\widetilde{J}_{\ell}^2(f\otimes\sqrt{\ell!}\boldsymbol{1}_{D_{\ell}})$ and proceed as in the proof of Theorem~11.35 of \cite{jansonGaussianHilbertSpaces1997}.
\end{proof}

\begin{proof}[Proof of Theorem~\ref{thm:triangularGenU}]
We apply Theorem~\ref{thm:triangularGeneral} to each fixed projection and then use the second moment $R_{n,M}(f_n)$ to control the tail of the decomposition.

For $0\leq j\leq k_n$, set $h_{n,j}:=r_n n^{j/2}\binom{n-j}{k_n-j}f_{n,[j]}^0$.
Symmetry of $f_n$ and counting the extensions of a $j$-element index give
\begin{align}
    S_n^{k_n}(f_{n,j}^0) =\binom{n-j}{k_n-j}S_n^j(f_{n,[j]}^0).
    \label{eq:projectionCounting}
\end{align}

The order zero assertion is trivial. For  $ 1 \leq j \leq M \leq m$ with $M$ fixed and sufficiently large $n$, apply
Theorem~\ref{thm:triangularGeneral} with kernel order and normalization
index $j$ on kernel $h_{n,j}$ and weight $g \equiv 1/j!$. The necessary strong $L^2$-convergence is supplied by \eqref{eq:mainThLimitAssum} and uniform boundedness of the $L^2$-norm follows by Lemma~\ref{lem:KS-properties}(iv).
Together with Lemma~\ref{lem:J2-to-J1} it therefore yields $n^{-j/2}S_n^j(h_{n,j})\overset{\text{D}}{\longrightarrow}
    (j!)^{-1}J^1_{(j)}(f_{[j]}^0)$, jointly for $j \in [M]$ and finitely many suitable $f_n$. 

Set $f^0_{n,\leq \ell} := \sum_{j=0}^{\ell}f_{n,j}^0$ for $\ell \leq k_n$. For fixed finite $M\leq m$ and all sufficiently large $n$, \eqref{eq:projectionCounting}
and the joint convergence in distribution give
\begin{align}
    r_nS_n^{k_n}\big(f^0_{n,\leq M}\big)
    &=\sum_{j=0}^{M}n^{-j/2}S_n^j(h_{n,j})
    \overset{\text{D}}{\underset{n\to\infty}{\longrightarrow}}
    \sum_{j=0}^{M}\frac{1}{j!}J^1_{(j)}(f_{[j]}^0)=:Z_M.
    \label{eq:projectionTruncatedLimit}
\end{align}
By Lemma~\ref{lem:varDecompMain},
\begin{align}
    \ev\left[\left|r_nS_n^{k_n}(f_n- f^0_{n,\leq M})\right|^2\right]
    &=\sum_{j=M+1}^{k_n}n^{-j}\binom{n}{j}
    \lVert h_{n,j}\rVert_{L^2(\mu^{(n)}_{[j]})}^2=R_{n,M}(f_n).
    \label{eq:projectionTailMoment}
\end{align}
If $m<\infty$, take $M=m$ and apply Slutsky's theorem to conclude the proof for that case.

It remains to treat $m=\infty$. For fixed $\ell>M$, joint convergence
of the truncations, the Portmanteau theorem and the same orthogonality
argument imply
\begin{align}
    \ev\left[|Z_{\ell}-Z_M|^2\right]
    &\leq\liminf_{n\to\infty}r_n^2\ev\left[\big|S^{k_n}_n\big(f^0_{n,\leq \ell} -f^0_{n,\leq M} \big) \big|^2\right]
    \leq\limsup_{n\to\infty}R_{n,M}(f_n).
\end{align}
The right-hand side converges to zero as $M\to\infty$, uniformly in
$\ell>M$, by the tail assumption in \eqref{eq:tailAssumptionMain}. Since each $Z_M \in L^2$, the sequence
$(Z_M)_{M\in\mathbb{N}_0}$ is therefore Cauchy in $L^2$ and converges to some $Z$ in $L^2$. By \eqref{eq:projectionTailMoment} and
Chebyshev's inequality, for every $\epsilon>0$,
\begin{align}
    \lim_{M\to\infty}\limsup_{n\to\infty}
    \mathbb{P}_n\left(\left|r_nS^{k_n}_n\big(f_n -f^0_{n,\leq M} \big)\right|>\epsilon\right)
    &\leq\epsilon^{-2}\lim_{M\to\infty}\limsup_{n\to\infty}R_{n,M}(f_n)=0.
\end{align}
Together with \eqref{eq:projectionTruncatedLimit} and
$Z_M\to Z$ in $L^2$, the classical truncation argument
\cite[Theorem~4.2]{billingsleyConvergenceProbabilityMeasures1968}
yields the desired univariate convergence.

For finitely many sequences, the sum of the tail bounds for each component controls the
squared Euclidean norm of the remainder, so the same argument
proves the joint assertion.
\end{proof}

\begin{proof}[Proof of Corollary~\ref{cor:fixedOrderGenU}]
For $0\leq j\leq m$, let $f^0_{[j]}:=P_{M_{[j]}^0}f_j^0$, regarded as a
function on $\mathcal{S}_{[j]}$. Proposition~\ref{prop:KSforDecomp} gives $n^{(m-j)/2}f_{n,[j]}^0\ksconv{\psi_{n,[j]}}f^0_{[j]}$ from \eqref{eq:ConvAndTailFixedOrder}.
Hence, taking $r_n = n^{m/2-k}$, using Lemma~\ref{lem:KS-properties}(iii),
\begin{align}
    r_n n^{j/2}\binom{n-j}{k-j}f_{n,[j]}^0
    &=\frac{(n-j)_{k-j}}{n^{k-j}(k-j)!}\,n^{(m-j)/2}f_{n,[j]}^0
    \ksconv{\psi_{n,[j]}}
    \frac{f^0_{[j]}}{(k-j)!}.
\end{align}
For fixed $k$, the tail in \eqref{eq:varTruncationTail} is, using \eqref{eq:ConvAndTailFixedOrder},
\begin{align}
    n^{m-2k}\binom{n}{k}
    \sum_{j=m+1}^{k}\binom{n-j}{k-j}
    \lVert f_{n,j}^0\rVert_{L^2(\mu^{(n)}_{[k]})}^2 \asymp 
    \sum_{j=m+1}^{k}n^{m-j}
    \lVert f_{n,j}^0\rVert_{L^2(\mu^{(n)}_{[k]})}^2 = o(1).
\end{align}
So Theorem~\ref{thm:triangularGenU} applies. By symmetry the $\binom{k}{j}$ relabelings of the limiting projection have the same image, so $J^1_{(k)}(f_j^0)=\binom{k}{j}J^1_{(j)}(f_{[j]}^0)$. Thus, the limit is $\sum_{j=0}^{m}(j!(k-j)!)^{-1}J^1_{(j)}(f^0_{[j]})
    =(k!)^{-1}J^1_{(k)}\big(\sum_{j=0}^{m}f_j^0\big)$.
Joint convergence is also inherited from the theorem.
\end{proof}

\begin{proof}[Proof of Corollary~\ref{cor:wickAnalyticLimits}]
 Theorem~\ref{thm:triangularGenU} gives the limit $S:=\sum_{j=0}^{\infty}\frac{1}{j!}J^1_{(j)}(f^0_{[j]})$, which converges in $L^2$. By Definition~\ref{def:J1}, in particular \eqref{eq:defProductJ1}, decomposing $v_{i,\ell}$ into its fine projections and expanding the product gives,  
\begin{align}
    J_{(j)}^1(f^0_{[j]}) = \!\!\!\!\!\!\!\!\! \sum_{\substack{\mathcal{A} \in \Pi_{j}([j]):\\
    \lvert A\rvert\leq2\ \text{for all }A\in\mathcal{A}}} 
    \!\!\!\!\!\!\!\!\!\!\!\! a_{\lvert \mathcal{A}\rvert}J^1_{(j)}\bigg(\prod_{\{i\}\in\mathcal{A}}u_i \!\!
    \prod_{\{i,\ell\}\in\mathcal{A}}\!\!\!\!v_{i,\ell}\bigg)
    \!=\! \sum_{\substack{s,r\geq0\\s+2r=j}}
    \!\! \frac{j!a_{s+r}}{s!2^r r!}
    \bigl(J_{(1)}^1(u)\bigr)^{\diamond s} \diamond
    \bigl(J_{(2)}^1(v)\bigr)^{\diamond r}.
    \label{eq:singletonPairWickIdentity}
\end{align}
There are $j!/(s!2^r r!)$ partitions of $[j]$ with $s$
singletons and $r$ pairs such that $s+2r=j$. 

Bilinearity, associativity and commutativity of the Wick product (cf. \cite[Theorem~3.47]{jansonGaussianHilbertSpaces1997}) give,
for every $p\geq0$, the Wick binomial identity
\begin{align}
    (J_{(1)}^1(u)+J_{(2)}^1(v/2))^{\diamond p}
    &=\sum_{r=0}^{p}\binom{p}{r}2^{-r}(J_{(1)}^1(u))^{\diamond(p-r)} \diamond (J_{(2)}^1(v))^{\diamond r}.\label{eq:wickBinomial}
\end{align}
Since $\bigl(J^1_{(1)}(u)\bigr)^{\diamond s}
\diamond
\bigl(J^1_{(2)}(v)\bigr)^{\diamond r}
\in
\bigoplus_{\ell=s+r}^{s+2r}H^{\diamond \ell}$, only finitely many terms contribute to each chaos order.
For every $q\geq0$, \eqref{eq:singletonPairWickIdentity} and \eqref{eq:wickBinomial} therefore yield
\begin{align}
\sum_{p=0}^{q}\frac{a_p}{p!}\pi_q\big(\big(J^1_{(1)}(u)+J^1_{(2)}(v/2)\big)^{\diamond p}\big)
&=
\pi_q \Bigg(
\sum_{\substack{s,r\geq0\\s+r\leq q}}
\frac{a_{s+r}}{s!2^r r!}\bigl(J^1_{(1)}(u)\bigr)^{\diamond s}
\diamond
\bigl(J^1_{(2)}(v)\bigr)^{\diamond r}\Bigg)\nonumber\\
&=
\pi_q\Bigg(\sum_{j=0}^{2q}\frac{1}{j!}J^1_{(j)}(f^0_{[j]})\Bigg) = \pi_q(S).
\label{eq:WickExpToExpansion}
\end{align}
In particular, by orthogonality of the Wiener chaoses, summing over the squared norms gives $\sum_{q=0}^{\infty}\lVert\pi_q(S)\rVert_2^2
= \lVert S\rVert_2^2<\infty$. Thus, the Wick analytic function limit variable in \eqref{eq:wickExpLimit} is well defined. As
\eqref{eq:WickExpToExpansion} identifies all its chaos components
with those of $S$, their equivalence follows by the uniqueness of the Wiener chaos decomposition \cite[Theorem~7.26]{jansonGaussianHilbertSpaces1997}. Joint convergence is inherited from
Theorem~\ref{thm:triangularGenU}.
\end{proof}

\subsubsection{Proof of Theorem~\ref{thm:growing-cycles}}\label{sec:proof-cycles}
The result follows upon verifying the projection limits and tail condition
of Theorem~\ref{thm:triangularGenU} in part (i) and Corollary~\ref{cor:wickAnalyticLimits} in part (ii). We first record shared spectral bounds and give an expansion for the conditional expectations determining $f^{0}_{n,[j]}$. 

Let $\mu^{(n)}_1=\mu^{(n)}_2= \lambda$, the Lebesgue measure on $[0,1]$, so after omitting the trivial orders $\ell \geq 3$ we have for $k_n\geq1$
$(\mathcal{S}_{[k_n]},\mu_{[k_n]})=([0,1]^{k_n+\binom{k_n}{2}},\lambda^{k_n+\binom{k_n}{2}})$. For $3\leq k_n\leq n$, define
\begin{align}
f_n(\mathbf{x})
&:=\frac{1}{k_n!}\sum_{\pi\in\mathfrak{S}_{k_n}}\prod_{a=1}^{k_n}
\boldsymbol{1}{\{x_{\pi(a),\pi(a+1)}\leq W(x_{\pi(a)},x_{\pi(a+1)})\}},
\label{eq:growing-cycle-kernel}
\end{align}
where $\pi(k_n+1):=\pi(1)$. Choose $r_n:=\big(\binom{n}{k_n}\ev[f_n]\big)^{-1}$ for sufficiently large $n$. Then $r_nS_n^{k_n}(f_n)={X_n(C_{k_n},W)}/{\ev[X_n(C_{k_n},W)]}$. Here, $S_n^{k_n}(f_n)=2k_nX_n(C_{k_n},W)/k_n!$, so the overcounting cancels through $\binom{n}{k_n}\ev[f_n]$ in the ratio. 
Using $\lVert f_{n,j}^0\rVert_2^2=\binom{k_n}{j}\lVert f_{n,[j]}^0\rVert_2^2$ and $(k_n)_j/(n)_j\leq(k_n/n)^j$, we obtain for the projections in \eqref{eq:mainThLimitAssum} and the tail in \eqref{eq:varTruncationTail}
\begin{align}
    &r_n n^{j/2}\binom{n-j}{k_n-j}f_{n,[j]}^0
    =\frac{n^{j/2}(k_n)_j}{(n)_j}\frac{f_{n,[j]}^0}{\ev[f_n]},\label{eq:cycle-normalized-projection}\\
    &R_{n,M}(f_n)=\sum_{j=M+1}^{k_n}\binom{k_n}{j}\frac{(k_n)_j}{(n)_j}
    \frac{\lVert f_{n,[j]}^0\rVert_2^2}{\ev[f_n]^2}
    \leq\sum_{j=M+1}^{k_n}\binom{k_n}{j}\left(\frac{k_n}{n}\right)^j
    \frac{\lVert f_{n,[j]}^0\rVert_2^2}{\ev[f_n]^2}.
    \label{eq:cycle-normalized-tail}
\end{align}

\paragraph*{Spectral bounds}
For $a\in[d]$, the eigenvalue equation and Cauchy--Schwarz give
$\lVert\phi_a\rVert_{\infty}\leq\rho^{-1}\lVert W\rVert_{\infty}$,
so $\phi_a^2$ is bounded. 
Since $T_W$ is compact and self-adjoint, Assumption~\ref{assum:cycle-paths} implies
$\beta:=\lVert T_W|_{\mathrm{span}\{\phi_1,\dots,\phi_d\}^{\perp}}\rVert_{\mathrm{op}}<\rho$.
Let $P$ be the orthogonal projection $Pu:= \sum_{a=1}^d \langle u,\phi_a\rangle\phi_a$ onto $\mathrm{span}\{\phi_1,\dots,\phi_d\}$, with kernel $K(x,y):=\sum_{a=1}^d \phi_a(x)\phi_a(y)$. Define $R_{\ell}(x,y):=\rho^{-\ell}W^{(\ell)}(x,y)-K(x,y)$.
For $\ell\geq3$, Cauchy--Schwarz and the eigenvalue equation give, $\lambda^2$-a.e.,
\begin{align}
    \rho^{\ell}\bigl\lvert R_{\ell}(x,y)\bigr\rvert
    =\bigl\lvert\langle W(x,\cdot),
    (T_W^{\ell-2}-\rho^{\ell-2}P)W(\cdot,y)
    \rangle_{L^2(\lambda)}\bigr\rvert
    \leq\lVert W\rVert_{\infty}^2\beta^{\ell-2}. \label{eq:spectralBound}
\end{align}
The same calculation applies with $y=x$ for $\lambda$-a.e. $x$.
Fix $\beta/\rho<\theta<1$. By \eqref{eq:spectralBound} and $\lVert\phi_a\rVert_2=1$,
\begin{align}
    &\max\{\lVert R_{\ell}\rVert_{L^\infty(\lambda^2)},\lVert R_{\ell}(x,x)\rVert_{L^\infty(\lambda)}\}\leq\frac{\lVert W\rVert_{\infty}^2}{\rho^2}
    \left(\frac{\beta}{\rho}\right)^{\ell-2}
    =O(\theta^{\ell}), \label{eq:pathKernelSpecBound}\\
    &\frac{\ev[f_n]}{\rho^{k_n}} = d + \int_0^1 R_{k_n}(x,x)\,\mathrm{d}x =d+O(\theta^{k_n}).
    \label{eq:cycle-mean}
\end{align}

\paragraph*{Gaps between retained vertices}
Write $x_i:=x_{\{i\}}$ for singleton coordinates. For $B\subseteq[k_n]$, let
$\mathcal{X}_B=\sigma((X_S^{(\lvert S\rvert)})_{\emptyset\neq S\subseteq B})$. For $j<2$ we have
$\ev[f_n\mid\mathcal{X}_{[1]}] = W^{(k_n)}(x_1,x_1)$ and $\ev[f_n\mid\mathcal{X}_{[0]}] = \ev[f_n]$.

For $2\leq j\leq k_n$, we consider a directed $k_n$-cycle from vertex $1$ and retain the labels in $[j]$.
Their order $\omega$ belongs to $\mathcal{O}_{\emptyset,j}:=\{\omega \in \mathfrak{S}_j:\omega(1)=1\}$, with $\omega(j+1):=1$.
For $u\in[j]$, the $u$-th \emph{gap} is the path along the directed cycle from $\omega(u)$ to $\omega(u+1)$ with no interior vertex in $[j]$.
Write $I_u:=\{\omega(u),\omega(u+1)\}$ for its endpoints and $\ell_u$ for its length as number of edges. Replacing each gap $u$ by an undirected edge with endpoints $I_u$ gives a cycle on $[j]$ in the order $\omega$. For $j=2$ this cycle has two parallel edges, indexed by $u=1,2$.

With $\eta$ defined in Theorem~\ref{thm:growing-cycles}, set $D_{\ell}(x,y,z):=R_{\ell}(x,y)+\boldsymbol{1}_{\{\ell=1\}}\eta(x,y,z)$.
For $I=\{a,b\}$ let $K^I=K(x_a,x_b)$, $D_{\ell}^I=D_{\ell}(x_a,x_b,x_I)$ and $\eta^{ab}:=\eta(x_a,x_b,x_{\{a,b\}})$.
Consider a gap $u$ with $\ell_u$ and endpoints $I_u=\{a,b\}$. For $\ell_u \geq 2$ taking the expectation conditional on $\mathcal{X}_{[j]}$ of the respective product of edge indicators in \eqref{eq:growing-cycle-kernel} integrates out all the $\ell_u$ edge coordinates, leaving $\ell_u$ factors of $W$. Further integrating over the $\ell_u-1$ interior vertex
coordinates of this gap gives $W^{(\ell_u)}(x_a,x_b)$. For $\ell_u=1$, the edge coordinate $x_{I_u}$ is retained,
so the indicator $\boldsymbol{1}_{\{x_{I_u}\leq W(x_a,x_b)\}}$
remains unchanged. In both cases, dividing the result by $\rho^{\ell_u}$ gives
$K^{I_u}+D_{\ell_u}^{I_u}$. Distinct gaps have disjoint sets of interior vertices and disjoint edge sets. Hence, for a fixed cycle, the products of edge indicators along the $j$ gaps are conditionally independent given $\mathcal{X}_{[j]}$.

Each retained order $\omega \in \mathcal{O}_{\emptyset,j}$ and each positive composition
$\ell_1+\cdots+\ell_j=k_n$ admit $(k_n-j)!$ arrangements of the
labels in $[k_n]\setminus [j]$. Thus $\rho^{-k_n}\ev[f_n\mid\mathcal{X}_{[j]}]$ is the uniform average of $\prod_{u=1}^j(K^{I_u}+D_{\ell_u}^{I_u})$ over these orders $\omega$ and compositions.
We expand this product, and call gap $u$ \emph{selected} if we take $D_{\ell_u}^{I_u}$ and \emph{unselected} if we take $K^{I_u}$. Grouping by the set $F\subseteq[j]$ of selected gap indices gives
\begin{align}
    \rho^{-k_n}\ev[f_n\mid\mathcal{X}_{[j]}]
    &=\frac{1}{(j-1)!}\sum_{\omega\in\mathcal{O}_{\emptyset,j}}
    \sum_{F\subseteq[j]}G_{\omega,F}\prod_{u\notin F}K^{I_u},
    \label{eq:cycle-path-factorization}\\
    G_{\omega,F}
    &:=\binom{k_n-1}{j-1}^{-1}
    \sum_{\substack{\ell_1,\dots,\ell_j\geq1\\\ell_1+\cdots+\ell_j=k_n}}
    \prod_{u\in F}D_{\ell_u}^{I_u}. \label{eq:cycle-gap-average-definition}
\end{align}

\paragraph*{Summing over the gap lengths}
Write $q=j-\lvert F\rvert$ for the number of unselected gaps. Fixing the selected lengths $\mathbf{m}=(m_u)_{u\in F}$ with $L:=\sum_{u\in F}m_u$ leaves $N_q(k_n-L)$ completions, where $N_q(t)$ is the number of positive compositions of $t$ into $q$ parts.
For $q\geq1$ this is $\binom{t-1}{q-1}$ if $t\geq q$ and zero otherwise, and $N_0(t)=\boldsymbol{1}_{\{t=0\}}$.
Grouping the summands in $G_{\omega,F}$ in \eqref{eq:cycle-gap-average-definition} by $\mathbf{m}$ gives
\begin{align}
    G_{\omega,F}
    &=\binom{k_n-1}{j-1}^{-1}
    \sum_{\mathbf{m}\in\mathbb{N}^F} N_q(k_n-L)\prod_{u\in F}D_{m_u}^{I_u}.
    \label{eq:cycle-gap-completions}
\end{align}
Since $L\geq j-q$, $N_q(k_n-L)\leq A_q$, where $A_q:=\binom{k_n-j+q-1}{q-1}$ for $q\geq1$ and $A_0:=1$.
For fixed $j$, $q\geq1$ and $\mathbf{m}$, eventually $k_n-L\geq q$, so
\begin{align}
    k_n^{\lvert F\rvert}\frac{N_q(k_n-L)}{\binom{k_n-1}{j-1}} = k_n^{j-q}\frac{(k_n-L-1)_{q-1}}{(k_n-1)_{j-1}}\frac{(j-1)!}{(q-1)!}
    &\underset{n\to\infty}{\longrightarrow}\frac{(j-1)!}{(q-1)!}.
\end{align}
The same limit holds for the upper bound obtained by setting $L=j-q$, i.e., replacing $N_q(k_n-L)$ by $A_q$. Hence the left-hand side is bounded uniformly in $\mathbf{m}$ and $n$.
By \eqref{eq:pathKernelSpecBound}, $\lVert D_{\ell}\rVert_{\infty}=O(\theta^{\ell})$ for any $\beta/\rho<\theta<1$, so $\sum_{\mathbf{m}\in\mathbb{N}^F}\prod_{u\in F}\lVert D_{m_u}\rVert_{\infty}<\infty$.
Dominated convergence in \eqref{eq:cycle-gap-completions} therefore gives, for $q \geq 1$,
\begin{align}
    \bigg \lVert k_n^{\lvert F\rvert}G_{\omega,F}
-
    \frac{(j-1)!}{(q-1)!}\prod_{u\in F}\Big(\sum_{\ell\geq1}D_{\ell}^{I_u}\Big)\bigg\rVert_\infty \underset{n\to\infty}{\longrightarrow} 0.
    \label{eq:cycle-fixed-order-average}
\end{align}
For $q=0$, all lengths enter the product in \eqref{eq:cycle-gap-average-definition} and sum to $k_n$, so $\lVert G_{\omega,[j]}\rVert_{\infty}=O(\theta^{k_n})$ for fixed $j$.

\paragraph*{Part (i): Fixed-order limits}
Suppose $k_n/\sqrt{n}\to c$ and fix $j\geq2$.
By \eqref{eq:cycle-fixed-order-average} for $q\geq1$ and the exponential bound for $q=0$,
$\lVert G_{\omega,F}\rVert_\infty=O(k_n^{-\lvert F\rvert})=O(k_n^{-1})$ for $F\neq\emptyset$.
For $F=\emptyset$, $G_{\omega,\emptyset}=1$. 
We have $\prod_{u=1}^j K^{I_u}=\sum_{a=1}^d\prod_{i=1}^j\phi_a^2(x_i)$, since $\phi_a\phi_b=0$ a.e. for $a\neq b$ by construction.
Since $K$ is bounded and the sum in \eqref{eq:cycle-path-factorization} has a fixed number of terms, we obtain
\begin{align}
    \bigg\lVert
    \rho^{-k_n}{\ev[f_n\mid\mathcal{X}_{[j]}]}
    -\sum_{a=1}^d\prod_{i=1}^j \phi_a^2(x_i)
    \bigg\rVert_\infty
    &=O(k_n^{-1}). \label{eq:condExpLimit}
\end{align}
For $j=1$, the same estimate follows from \eqref{eq:pathKernelSpecBound} with $y=x$. By the inclusion--exclusion representation in Proposition~\ref{prop:decomp}, $P_{M_{n,[j]}^0} (\phi_a^2)^{\otimes j}= (\phi_a^2-1)^{\otimes j}$. Projecting \eqref{eq:condExpLimit} onto $M^0_{n,[j]}$ and using \eqref{eq:cycle-mean} gives for every fixed $j\geq 1$
\begin{align}
    \ev[f_n]^{-1}{f_{n,[j]}^0}
    &\Ltwoconv \frac{1}{d}\sum_{a=1}^d(\phi_a^2-1)^{\otimes j}.
    \label{eq:cycle-projection-limit}
\end{align}
Since $n^{j/2}(k_n)_j/(n)_j\to c^j$ by assumption, \eqref{eq:cycle-normalized-projection} and \eqref{eq:cycle-projection-limit} give the limiting kernels $f^0_{[j]} = \frac{c^j}{d}\sum_{a=1}^d (\phi_a^2-1)^{\otimes j}$, for $j\geq 1$ and $f_{\emptyset}^0=1$ by the choice of $r_n$.

\paragraph*{Part~(i): Tail}
Let $C:=\sup_{\ell\geq1}\lVert K+D_{\ell}\rVert_\infty<\infty$, since $K$ is bounded and $\lVert D_{\ell}\rVert_\infty=O(\theta^{\ell})$.
Recall that before the expansion in \eqref{eq:cycle-path-factorization}, $\rho^{-k_n}\ev[f_n\mid\mathcal{X}_{[j]}]$ is an average of products of $j$ normalized gap factors.
Since $\rho^{k_n}/\ev[f_n]\leq2$ eventually by \eqref{eq:cycle-mean}, we have $0\leq\ev[f_n\mid\mathcal{X}_{[j]}]/\ev[f_n]\leq 2C^j$ for $2\leq j\leq k_n$.
Thus, by contractivity of $P_{M_{n,[j]}^0}$
\begin{align}
\frac{\big\lVert f_{n,[j]}^0\big\rVert_2^2}{\ev[f_n]^2}
    &\leq\ev\left[\left(\frac{\ev[f_n\mid\mathcal{X}_{[j]}]}{\ev[f_n]}\right)^2\right]
    \leq 2C^j\ev\left[\frac{\ev[f_n\mid\mathcal{X}_{[j]}]}{\ev[f_n]}\right] = 2C^j.
    \label{eq:cycle-projection-bound}
\end{align}
Using \eqref{eq:cycle-projection-bound}, \eqref{eq:cycle-normalized-tail} and
$\binom{k_n}{j}\leq k_n^j/j!$, we obtain for $M\geq1$, $R_{n,M}(f_n)\leq 2\sum_{j=M+1}^{\infty}\frac{1}{j!} \left({Ck_n^2}/{n}\right)^j$. Since $k_n^2/n\to c^2$, the tail of the exponential series gives \eqref{eq:tailAssumptionMain}.

Theorem~\ref{thm:triangularGenU} then yields the $L^2$-convergent limit $\sum_{j=0}^\infty\frac1{j!}J_{(j)}^1(f_{[j]}^0)$. The identification of Wick analytic function type limits in the proof of Corollary~\ref{cor:wickAnalyticLimits} transfers to this limit using linearity of $J^1_{(j)}$. Take $Z_a:= J^1_{(1)}(\phi_a^2-1)$, and the covariance $\ev[Z_aZ_b]=\langle \phi^2_a-1,\phi_b^2-1\rangle_{L^2([0,1])}$ follows since $J^1_{(1)}$ is a linear isometry. This concludes part (i).

\paragraph*{Part (ii): Contributing gaps}
Suppose $k_n/n\to c>0$, $d=1$ and $\phi_1\equiv1$.
Degree regularity implies that every $R_\ell=\rho^{-\ell}W^{(\ell)}-1$ integrates to zero in either variable.
By \eqref{eq:pathKernelSpecBound}, $S_R=\sum_{\ell\geq1}\lVert R_{\ell}\rVert_\infty<\infty$. We define $ B:=\sum_{\ell\geq1}R_{\ell}$, so $\sum_{\ell\geq1}D_{\ell}=B+\eta \in M_{n,[2]}^0$, since $\int_0^1\eta(x,y,z)\,\mathrm{d}z=0$.

Now $K\equiv1$, so $\prod_{u \not \in F}K^{I_u}=1$ in \eqref{eq:cycle-path-factorization}.
If $i\in[j]$ is not an endpoint of any selected gap $u\in F$, then $G_{\omega,F} \in M_{n,[j]\setminus \{i\}}$. Hence $P_{M_{n,[j]}^0}G_{\omega,F}=0$ by Definition~\ref{def:subspaces}. Writing $\mathcal{F}(\omega):=\{F \subseteq [j]: \bigcup_{u\in F}I_u = [j]\}$ for the sets covering $[j]$, we obtain
\begin{align}
   \rho^{-k_n}f_{n,[j]}^0
    &=[(j-1)!]^{-1}\sum_{\omega\in\mathcal{O}_{\emptyset,j}}\sum_{F\in\mathcal{F}(\omega)}P_{M_{n,[j]}^0}G_{\omega,F}.
    \label{eq:cycle-covered-projection}
\end{align}
For $F \in \mathcal{F}(\omega)$, at least one of the two gaps incident to each $i\in[j]$ is selected by $F$.
Thus the $q$ edges indexed by $u\in[j]\setminus F$ must form a matching in the cycle on $[j]$ with cyclic order $\omega$ and in particular $q\leq j/2$.

\paragraph*{Part~(ii): Fixed-order limits}
Fix $j\geq2$. For $F \in \mathcal{F}(\omega)$ with $q < j/2$, \eqref{eq:cycle-fixed-order-average} and the exponential bound for $q=0$ give
\begin{align}
    k_n^{j/2}\lVert G_{\omega,F}\rVert_{\infty}=k_n^{j/2}O(k_n^{q-j})
    =O(k_n^{q-j/2})=o(1).
    \label{eq:vanishingContrRegLimit}
\end{align}
If $q=j/2$, the matching on $[j]$ formed by the edges indexed by $u\notin F$ is perfect. Each $i\in[j]$ is then an endpoint of exactly one selected gap, so the pairs $I_u$, $u\in F$, form a perfect matching as well. This in particular excludes odd $j$.

For $j=2q$, let $\mathcal{A} \in \Pi_{j}([j])$ be such that $\lvert A \rvert = 2$ for all $A \in \mathcal{A}$. Contracting all
$q$ pairs $A \in \mathcal{A}$ gives $2^{q}(q-1)!$ choices of $(\omega,F)$ with $\lvert F \rvert = q$ and $\{I_u:u\in F\}=\mathcal{A}$, one for each cyclic order and orientation of the pairs. For $j=2$, these are the two choices of the selected gap. For each such $(\omega,F)$, substituting $\sum_{\ell\geq1}D_\ell=B+\eta$ into \eqref{eq:cycle-fixed-order-average} gives the limit of $k_n^q G_{\omega,F}$ as $\frac{(j-1)!}{(q-1)!}\prod_{\{a,b\}\in\mathcal{A}}\bigl(B(x_a,x_b)+\eta^{ab}\bigr)$.
Since $B+\eta\in M_{n,[2]}^0$ and the pairs are disjoint, this product is invariant under $P_{M^0_{n,[j]}}$.
In the limit of $k_n^q\rho^{-k_n}f_{n,[j]}^0$, \eqref{eq:cycle-covered-projection} therefore gives this product the coefficient $\frac{2^q(q-1)!}{(j-1)!}\frac{(j-1)!}{(q-1)!}=2^q$.
Using \eqref{eq:cycle-mean} and \eqref{eq:vanishingContrRegLimit}, we conclude that for every fixed $j\geq2$,
\begin{align}
    k_n^{j/2}\frac{f_{n,[j]}^0}{\ev[f_n]}
    \Ltwoconv \boldsymbol{1}_{\{j \text{ even}\}}
    2^{j/2}\sum_{\substack{ \mathcal{A} \in \Pi_{j}([j])\\ \lvert A \rvert =2 \text{ for all } A \in \mathcal{A}}}
    \prod_{\{a,b\}\in\mathcal{A}}
    \bigl(B(x_a,x_b)+\eta^{ab}\bigr).
    \label{eq:cycle-regular-projection-limits}
\end{align}
For $j=1$, $\lVert f_{n,[1]}^0\rVert_{\infty}/\ev[f_n]=O(\theta^{k_n})$ by \eqref{eq:pathKernelSpecBound}, so $f_{[1]}^0\equiv 0$ and $f_{\emptyset}^0=1$ by the choice of $r_n$.
Combining \eqref{eq:cycle-normalized-projection} and \eqref{eq:cycle-regular-projection-limits} with $n^{j/2}(k_n)_j/((n)_j k_n^{j/2})\to c^{j/2}$ gives the kernels $f_{[j]}^0$ in \eqref{eq:defWickExpLimitKernel} with $a_p=1$, $u=0$ and $v=2c(B+\eta)$.

\paragraph*{Part~(ii): Tail}
We assume w.l.o.g. $S_R>0$, since the following arguments remain valid when replacing $S_R$ by any positive $s\geq S_R$ such that $cs(s+2)<1$. We refine \eqref{eq:cycle-covered-projection} to exploit orthogonality across different sets of edges contributing $\eta^{ab}$.
It suffices to consider $3\leq j\leq k_n$, which
gives distinct pairs $I_u$. We identify each gap index $u$ with $I_u$ and write $C_{\omega}:=\{I_u:u\in[j]\}$ for the edge set of the cycle on $[j]$ in the order $\omega$. Under this identification, $\mathcal{F}(\omega)$ is precisely the family of edge covers of the cycle $C_{\omega}$.

In \eqref{eq:cycle-gap-completions}, expand $D_{\ell}^{\{a,b\}}=R_\ell(x_a,x_b)+\boldsymbol{1}_{\{\ell=1\}}\eta^{ab}$ and group the terms by the set $E\subseteq F$ of edges $\{a,b\}$ for which $\eta^{ab}$ is selected. Set $\eta_E=\prod_{\{a,b\}\in E}\eta^{ab}$. Each $I \in E$ forces $m_{I}=1$. For $I=\{a,b\}\in F\setminus E$ the factor in the expansion of $G_{\omega,F}$ in \eqref{eq:cycle-gap-completions} is $R_{\ell}^I:=R_{\ell}(x_a,x_b)$, including for $\ell=1$. Hence
\begin{align}
    G_{\omega,F}&=\sum_{E\subseteq F}\eta_E G_F^{(E)},\nonumber\\
    G_F^{(E)}&:=\binom{k_n-1}{j-1}^{-1}
    \sum_{\mathbf{m}\in\mathbb{N}^{F\setminus E}}
    N_q\Big(k_n-\lvert E\rvert-\sum_{I\in F\setminus E}m_I\Big)
    \prod_{I\in F\setminus E}R_{m_I}^I.
    \label{eq:cycle-noise-expansion}
\end{align}
Let $\mathcal{E}_j$ consist of all edge sets contained in some $C_{\omega}$ and put $\mathcal{O}_{E,j}:=\{\omega\in\mathcal{O}_{\emptyset,j}: E\subseteq C_{\omega}\}$ for $E\in\mathcal{E}_j$.
For a uniformly chosen order $\omega\in\mathcal{O}_{\emptyset,j}$, write $p_j(E):=\lvert\mathcal{O}_{E,j}\rvert/(j-1)!$ for the probability that $E\subseteq C_\omega$.
Unless $E$ is a full cycle, it consists of $b$ disjoint nontrivial paths, with $b=0$ for $E=\emptyset$.
Contracting the paths leaves $j-\lvert E\rvert$ objects to be ordered cyclically, with two orientations for each path.
Thus
$p_j(E)=2^b(j-\lvert E \rvert-1)!/(j-1)!=2^b/(j-1)_{\lvert E \rvert}$.
For a full cycle $E$, we have $p_j(E)=2/(j-1)!$.

\paragraph*{Part~(ii): Reduction to a sum over gaps}
Substituting \eqref{eq:cycle-noise-expansion} into \eqref{eq:cycle-covered-projection} and grouping terms by $E$ gives
\begin{align}
    \frac{f_{n,[j]}^0}{\rho^{k_n}}
    =P_{M^0_{n,[j]}}\Big(\sum_{E\in\mathcal{E}_j}p_{j}(E)\eta_EH_{k_n,j,E}\Big),\quad
    H_{k_n,j,E}
    :=\frac{1}{\lvert\mathcal{O}_{E,j}\rvert}
    \sum_{\omega\in\mathcal{O}_{E,j}} \sum_{\substack{F \in \mathcal{F}(\omega)\\ E \subseteq F}}G_F^{(E)}.
    \label{eq:cycle-gap-reduction}
\end{align}
For $\lvert E\rvert=j$, the convention for $N_0$ in \eqref{eq:cycle-noise-expansion} gives $H_{k_n,j,E}=\boldsymbol{1}_{\{k_n=j\}}$.

Recall that $p_j(E)$ is the probability of $E \subseteq C_{\omega}$, which gives $\sum_{\lvert E\rvert=e}p_j(E)=\binom{j}{e}$.
For $\lvert E \rvert = e <j$, we have $b \leq e$, so $p_j(E)\leq 2^e/(j-1)_e$, and thus $\sum_{\lvert E\rvert=e}p_j(E)^2
    \leq\frac{2^e}{(j-1)_e}
    \binom{j}{e}
    =\frac{j}{j-e}\frac{2^e}{e!}
    \leq\frac{(e+1)2^e}{e!}$.
For $e=j$ the sum is $2/(j-1)!$ and satisfies the same bound. Thus,
uniformly in $j$,
\begin{align}
    \sum_{E \in \mathcal{E}_j}\frac{p_j(E)^2}{(\rho S_R)^{2\lvert E\rvert}}
    &\leq\sum_{e=0}^{\infty}\frac{e+1}{e!}
    \left(\frac{2}{\rho^2S_R^2}\right)^e = (1 +2(\rho S_R)^{-2})\exp(2(\rho S_R)^{-2})<\infty. \label{eq:uniformWeightBound}
\end{align}

Using $\ev[\eta_E \eta_{E'}\vert (X_i^{(1)})_{i\in[j]}]=0$ for $E \neq E'$ and the fact that $H_{k_n,j,E}$ depends only on the vertex random variables, we have that distinct summands in \eqref{eq:cycle-gap-reduction} are orthogonal before projection. Contractivity of $P_{M_{n,[j]}^0}$, \eqref{eq:cycle-mean}, $\lvert\eta_E\rvert\leq\rho^{-\lvert E\rvert}$ and \eqref{eq:uniformWeightBound} applied in \eqref{eq:cycle-gap-reduction} give, uniformly in $3\leq j\leq k_n$ for all sufficiently large $n$,
\begin{align}
    \frac{\big\lVert f_{n,[j]}^0\big\rVert_2^2}{\ev[f_n]^2}
    &\leq2\sum_{E \in \mathcal{E}_j} p_j(E)^2
    \lVert\eta_E H_{k_n,j,E}\rVert_2^2\nonumber\\
    &\leq2
    \sum_{E \in \mathcal{E}_j}\frac{p_j(E)^2}{(\rho S_R)^{2\lvert E\rvert}}
    S_R^{2\lvert E\rvert}\lVert H_{k_n,j,E}\rVert_\infty^2
    \leq C'\max_{E \in \mathcal{E}_j}S_R^{2\lvert E\rvert}\lVert H_{k_n,j,E}\rVert_\infty^2.
    \label{eq:cycle-regular-projection-bound}
\end{align}

\paragraph*{Part~(ii): Bounding the gap sum}
In \eqref{eq:cycle-noise-expansion}, recall that $q=j-\lvert F\rvert$. The bound $N_q(k_n-L)\leq A_q$ following \eqref{eq:cycle-gap-completions} applies with $L=\lvert E\rvert+\sum_{I\in F\setminus E}m_I$, giving
\begin{align}
    \lVert G_F^{(E)}\rVert_{\infty}
    &\leq\frac{A_{q}}{\binom{k_n-1}{j-1}}
    \sum_{\mathbf{m}\in\mathbb{N}^{F\setminus E}}
    \prod_{I\in F\setminus E}\lVert R_{m_I}\rVert_{\infty}
    \leq \frac{A_{q}}{\binom{k_n-1}{j-1}}S_R^{\lvert F\setminus E\rvert}.
    \label{eq:contrFsubHijk}
\end{align}
For fixed $\omega$ and $q$, recall that $C_{\omega}\setminus F$ is a matching of size $q$. At least one of the two edges incident to vertex $1$
is absent from the matching. Deleting either edge from $C_\omega$ leaves
a path on $j$ vertices, which admits $\binom{j-q}{q}$
matchings of size $q$. Thus, for fixed $q$, there are at most $2\binom{j-q}{q}$ choices of $F \in \mathcal{F}(\omega)$ with $\lvert F \rvert =j-q$.

Since $\lvert E\rvert+\lvert F\setminus E\rvert=j-q$, summing \eqref{eq:contrFsubHijk} over $F$ in \eqref{eq:cycle-gap-reduction} and averaging over $\omega$ gives
\begin{align}
    S_R^{\lvert E \rvert}\lVert H_{k_n,j,E}\rVert_{\infty}
    &\leq\frac{2}{\binom{k_n-1}{j-1}}
    \sum_{0\leq q\leq j/2}A_{q}\binom{j-q}{q}S_R^{j-q}.
    \label{eq:cycle-gap-average}
\end{align}

For $q\geq1$, use $(k_n/j)A_{q}=\frac{k_n q}{j(k_n-j+q)}\binom{k_n-j+q}{q}$ for the first inequality in
\begin{align}
    \frac{\sqrt{\binom{k_n}{j}}}{\binom{k_n-1}{j-1}}A_{q}\binom{j-q}{q}
    &\leq\frac{\binom{k_n-j+q}{q}\binom{j-q}{q}}{\sqrt{\binom{k_n}{j}}}
    \leq\sqrt{\binom{j}{q}\binom{j-q}{q}}.
    \label{eq:cycle-gap-count}
\end{align}
For the second inequality, square the expression and apply the bound $\binom{j-q}{q}\binom{k_n-j+q}{q}\leq\binom{k_n}{j-q}$, obtained from the Vandermonde identity, to one copy of the numerator. Then use $\binom{k_n}{j-q}\binom{k_n-j+q}{q}=\binom{k_n}{j}\binom{j}{q}$.
For $q=0$, the left-hand side is $(k_n/j)\binom{k_n}{j}^{-1/2}\leq1$ since $j\geq3$.
Combining \eqref{eq:cycle-gap-average} and \eqref{eq:cycle-gap-count} gives
\begin{align}
    \binom{k_n}{j}\max_E S_R^{2\lvert E\rvert}\lVert H_{k_n,j,E}\rVert_{\infty}^2
    &\leq 4 \bigg(\sum_{q=0}^{\lfloor j/2 \rfloor}\sqrt{\binom{j}{q}\binom{j-q}{q}}\,S_R^{j-q} \bigg)^2\nonumber\\
    &\leq 4(j+1)(2S_R+S_R^2)^j.
    \label{eq:cycle-summed-gaps}
\end{align}
The last inequality follows by the Cauchy--Schwarz inequality, since the squared summands are the terms indexed by $(q,q,j-2q)$ in the multinomial expansion of $(S_R+S_R+S_R^2)^j$.

Finally, inserting \eqref{eq:cycle-regular-projection-bound} and \eqref{eq:cycle-summed-gaps} into \eqref{eq:cycle-normalized-tail} yields, for $M\geq2$ and all sufficiently large $n$,
\begin{align}
    R_{n,M}(f_n)
    &\leq 4C'\sum_{j=M+1}^{k_n}(j+1)\bigg(\frac{k_n}{n}S_R(2+S_R)\bigg)^j.
    \label{eq:cycle-regular-tail}
\end{align}
As $(k_n/n)S_R(2+S_R) \to cS_R(2+S_R)<1$ by assumption, this proves the tail condition \eqref{eq:tailAssumptionMain} of Corollary~\ref{cor:wickAnalyticLimits}.
Corollary~\ref{cor:wickAnalyticLimits} with $u=0$ and $v=2c(B+\eta)$ yields
$r_nS_n^{k_n}(f_n)\overset{D}{\longrightarrow}S$ with $S:=\exp^{\diamond}\bigl(cJ_{(2)}^1(B+\eta)\bigr)$.

\paragraph*{Part~(ii): Spectral representation}
Choose orthonormal eigenfunctions $e_r\in\{1\}^{\perp}$ corresponding to
the $(\lambda_r)_{r \in \mathcal{R}}$. $\phi_1 \equiv 1$ gives
$T_{R_{\ell}}=(T_{W/\rho}-P)^{\ell}$, where $Pu=\langle u,1\rangle1$.
Since the series defining $B$ converges in $L^\infty$, the spectral theorem
and the geometric sum give
\begin{align}
    B&=\sum_{r\in \mathcal{R}}b_r e_r\otimes e_r
    \quad\text{in }L^2(\lambda^2),
    \qquad b_r:=\frac{\lambda_r}{\rho-\lambda_r},
    \qquad\sum_{r \in \mathcal{R}}b_r^2=\lVert B\rVert_2^2<\infty.
\end{align}
Integrating the edge coordinate shows that
$P_{\widetilde{M}^0_{\{\{1\},\{2\}\}}}(B+\eta)=B$.
By Definition~\ref{def:J1}, the variables $Z_r:=J_{(1)}^1(e_r)$ are
independent standard Gaussians and
$J_{(2)}^1(e_r\otimes e_r)=Z_r^{\diamond2}$.
Moreover, $J_{(2)}^1(\eta)=\sqrt{2}\lVert\eta\rVert_2Z$, where $Z$ is a
standard Gaussian independent of $(Z_r)_{r \in \mathcal{R}}$. Thus $cJ_{(2)}^1(B+\eta)=\sqrt{\nu}\,Z+c\sum_{r\in \mathcal{R}}b_r Z_r^{\diamond 2}$ in $L^2$.

Recall that $S\in L^2$ by Corollary~\ref{cor:wickAnalyticLimits}. In its Hermite polynomial expansion, conditioning on $\mathcal{F}_{N}:=\sigma(Z,(Z_r)_{r \in \mathcal{R}\cap [N]})$
removes every product containing a positive-degree Hermite polynomial
in some $Z_r$ with $r>N$.
Since $\lvert b_r\rvert\leq\lVert B\rVert_2\leq S_R$ and $cS_R(2+S_R)<1$, we have $2c\lvert b_r\rvert<1$ for every $r$.
Using the definition of $\exp^{\diamond}$ and applying \cite[Example~3.41]{jansonGaussianHilbertSpaces1997}
with $a=cb_r/(1+2cb_r)<1/4$ gives
\begin{align}
    \exp^{\diamond}(cb_rZ_r^{\diamond 2})=\sum_{m=0}^{\infty}\frac{(cb_r)^m}{m!}Z_r^{\diamond 2m}
    &=\frac{\exp\bigl(cb_rZ_r^2/(1+2cb_r)\bigr)}
    {\sqrt{1+2cb_r}}
    \quad\text{in }L^2.
\end{align}
By independence and \cite[Theorem~3.33]{jansonGaussianHilbertSpaces1997},
this yields
\begin{align}
    \ev[S\mid\mathcal{F}_{N}]
    &=\exp\left(\sqrt{\nu}\,Z-\frac{\nu}{2}\right)
    \prod_{r \in \mathcal{R} \cap [N]}
    \frac{\exp\bigl(cb_rZ_r^2/(1+2cb_r)\bigr)}
    {\sqrt{1+2cb_r}}. \label{eq:martingaleWickLimit}
\end{align}
Since $S$ is $\sigma(Z,(Z_r)_{r \in \mathcal{R}})$-measurable, the
$L^2$ martingale convergence theorem applied to \eqref{eq:martingaleWickLimit} gives
$\ev[S\vert\mathcal{F}_{N}]\Ltwoconv[][N] S$, proving part~(ii).
\qed

\subsection{Proofs for Section~\ref{sec:resampling}}\label{sec:proof-resampling}

\subsubsection{Proofs for Section~\ref{sec:multiplier}}
\label{sec:proof-multiplier}

\begin{proof}[Proof of Theorem~\ref{thm:oracleMultiplierConsistency}]
We first transfer the scaled coarse projections to the augmented spaces. Theorem~\ref{thm:triangularGenU} then gives the unconditional limit of $r_nT_n^*(f_n)$. Arguing with two independent repetitions of the augmentation then gives the conditional convergence.

For $m=0$, $T_n^*(f_n)=\binom{n}{k_n}\mathbb{E}[f_n]$ is deterministic, and $r_n^2\mathbb{E}[\lvert S_n^{k_n}(f_n)-T_n^*(f_n)\rvert^2]=R_{n,0}(f_n)\to0$. The bound in \eqref{eq:multiplierConditionalCoupling} below proves the assertion. Joint convergence follows by Slutsky’s theorem. Hence suppose $m\geq1$.

\paragraph*{Augmented projections and convergence}
Write $\bar{X}_S^{(n,\lvert S\rvert)}
:=(X_S^{(n,\lvert S\rvert)},\xi_S^{(\lvert S\rvert)})$.
Fix a partial partition $\mathcal{A} \in \Pi_{\leq j}([j])$ for $j \leq K_n$ and
$h_n\in\widetilde{M}_{n,\mathcal{A}}^0$. Independence on disjoint blocks gives
$\lVert p_{\mathcal{A}}\rVert_{L^2(\nu_{[j]})}=1$,
and independence from the original sample yields
\begin{align}
    \lVert h_np_{\mathcal{A}}\rVert_{L^2(\bar{\mu}_{[j]}^{(n)})}
    &=\lVert h_n\rVert_{L^2(\mu_{[j]}^{(n)})}.\label{eq:multiplierSameNorm}
\end{align}
For $\mathcal{B}\prec\mathcal{A}$, by construction of the spaces in Definition~\ref{def:subspaces},  $\ev\big[h_n\mid(X_S^{(n,\lvert S\rvert)})_
{\emptyset\neq S\subseteq B\in\mathcal{B}}\big]=0$.
Thus independence of the original and auxiliary samples implies
\begin{align*}
    \ev\left[h_np_{\mathcal{A}}\middle|
    \big(\bar{X}_S^{(n,\lvert S\rvert)}\big)_
    {\emptyset\neq S\subseteq B\in\mathcal{B}}\right]
    &=\ev\left[h_n\middle| \big(X_S^{(n,\lvert S\rvert)}\big)_
    {\emptyset\neq S\subseteq B\in\mathcal{B}}\right]
    \ev\left[p_{\mathcal{A}}\middle|
    \big(\xi_S^{(\lvert S\rvert)}\big)_
    {\emptyset\neq S\subseteq B\in\mathcal{B}}\right]=0.
\end{align*}
Measurability of $h_np_{\mathcal{A}}$ with respect to $\sigma\big(\big( \bar{X}^{(n,\lvert S \rvert)}_S\big)_{\emptyset \neq S \subseteq A \in \mathcal{A}}\big)$ and Proposition~\ref{prop:decomp} then give $P_{\overline{\widetilde{M}}_{n,\mathcal{A}}^0}(h_np_{\mathcal{A}}) =h_np_{\mathcal{A}}$. This proves that $h_np_{\mathcal{A}} \in \overline{\widetilde{M}}^0_{n,\mathcal{A}}$ for any $h_n\in\widetilde{M}_{n,\mathcal{A}}^0$.
The argument to show $hp_{\mathcal{A}} \in \overline{\widetilde{M}}^0_{\mathcal{A}}$ for any $h\in\widetilde{M}_{\mathcal{A}}^0$ is identical. As the weight functions are symmetric, the usual relabelling is admissible.

Let $\bar{\psi}_{n,\ell}(x,z):=(\psi_{n,\ell}(x),z)$ and define $\bar{\psi}_{n,[j]}$ by the usual product convention. The maps $\bar{\psi}_{n,[j]}:\bar{\mathcal{S}}^{(n)}_{[j]}\to \bar{\mathcal{S}}_{[j]}$ are measure approximations by weak convergence of product measures. We claim that, if $h_n\ksconv{\psi_{n,[j]}}h$ and $p\in L^2(\mathcal{T}_{[j]},\nu_{[j]})$ is fixed, then $h_np\ksconv{\bar{\psi}_{n,[j]}}hp$. To see this, let $\widetilde{h}_r$ be the approximants from $h_n\ksconv{\psi_{n,[j]}}h$ and choose $p_r \in C_{\text{b}}(\mathcal{T}_{[j]})$ with $\lVert p_r -p \rVert_{L^2(\nu_{[j]})}\underset{r \to \infty}{\longrightarrow}0$. We have $\widetilde{h}_rp_r \in C_{\mathrm{b}}^{\bar{\mu}_{[j]}}(\bar{\mathcal{S}}_{[j]})$ satisfying $\lVert \widetilde{h}_rp_r -hp \rVert_{L^2(\bar{\mu}_{[j]})}\underset{r \to \infty}{\longrightarrow}0$. Moreover,
\begin{align}
    \big\lVert h_np-(\widetilde{h}_rp_r)\circ\bar{\psi}_{n,[j]}\big\rVert_{L^2(\bar{\mu}_{[j]}^{(n)})}
    &\leq\big\lVert h_n-\widetilde{h}_r\circ\psi_{n,[j]}\big\rVert_{L^2(\mu_{[j]}^{(n)})}\lVert p\rVert_{L^2(\nu_{[j]})}
    \nonumber\\
    &\quad+\big\lVert\widetilde{h}_r\circ\psi_{n,[j]}\big\rVert_{L^2(\mu_{[j]}^{(n)})}\lVert p-p_r\rVert_{L^2(\nu_{[j]})}.
\end{align}
Taking $\limsup_{n\to\infty}$ and then $r\to\infty$ proves the assertion by the assumed strong $L^2$-convergence, norm convergence and the choice of the approximants.

\paragraph*{Oracle limit} Counting extensions of each increasing $j$-tuple gives $T_n^{*}(f_n)=S_n^{K_n}(f_n^{\mathrm{or}})$, with the symmetric kernel
\begin{align}
f_n^{\mathrm{or}}(\mathbf{x},\mathbf{z})
&:=(n-K_n)_{k_n-K_n}
\sum_{\emptyset\preceq\mathcal{A}\preceq\{[K_n]\}}
\frac{(K_n-\lvert\cup\mathcal{A}\rvert)!}{(k_n-\lvert\cup\mathcal{A}\rvert)!}
\widetilde{f}_{n,\mathcal{A}}^0(\mathbf{x})p_{\mathcal{A}}(\mathbf{z}).
\end{align}
The preceding argument and Proposition~\ref{prop:KSforDecomp} transfer the assumed normalized projection limits, for $0 \leq j\leq m$,
\begin{align}
    r_nn^{j/2}\binom{n-j}{K_n-j}P_{\bar{M}^0_{n,[j]}}f_{n}^{\mathrm{or}}
    =r_nn^{j/2}\binom{n-j}{k_n-j}\sum_{\mathcal{A}:\cup\mathcal{A}=[j]}\widetilde{f}_{n,\mathcal{A}}^0p_{\mathcal{A}}
    \ksconv{\bar{\psi}_{n,[j]}}\bar{f}_{[j]}^0,
    \label{eq:oracleScaledKS}
\end{align}
where $\bar{f}_{[j]}^0 :=\sum_{\mathcal{A}:\cup\mathcal{A}=[j]}\big(P_{\widetilde{M}^0_{\mathcal{A}}}f_{[j]}^0\big)p_{\mathcal{A}}$. 
For finite $m$, the oracle kernel has no coarse projections of order greater than $m$. For $m=\infty$ its normalized tail equals $R_{n,M}(f_n)$ at each finite cutoff $M$ by \eqref{eq:multiplierSameNorm} and orthogonality. Thus, Theorem~\ref{thm:triangularGenU} gives $r_nT_n^{*}(f_n)\overset{\mathrm{D}}{\longrightarrow}L$, where $L:=\sum_{j=0}^m(j!)^{-1}\bar{J}_{(j)}^1(\bar{f}_{[j]}^0)$ and $\bar{J}_{(j)}^1$ denotes the operator of Definition~\ref{def:J1} constructed on $\big(\bar{\mathcal{S}}_{[j]},\bar{\mu}_{[j]}\big)$.

For each $\ell\in[m]$, $h \mapsto p_{\ell}h$ is a
linear isometry $\widetilde{M}_{[\ell]}^0 \to \bar{\widetilde{M}}_{[\ell]}^0$, as seen above. For the Gaussian stochastic integrals\footnote{We may assume they are all defined on the same underlying Gaussian Hilbert space.}
underlying $J^1$ and $\bar{J}^1$, and
$h,q\in\widetilde{M}_{[\ell]}^0$, this gives
\begin{align}
\ev\Big[
\bar{\widetilde{J}}_{\ell}(hp_{\ell})
\bar{\widetilde{J}}_{\ell}(qp_{\ell})
\Big]
&=\langle hp_{\ell},qp_{\ell}\rangle_{L^2(\bar{\mu}_{[\ell]})}
=\langle h,q\rangle_{L^2(\mu_{[\ell]})}
=\ev\left[\widetilde{J}_{\ell}(h)\widetilde{J}_{\ell}(q)\right].
\end{align}
Both collections are centered Gaussian, and stochastic integrals corresponding to
different $\ell$ are independent. Hence
$\bigl(\bar{\widetilde{J}}_{\ell}(h_{\ell}p_{\ell})\bigr)_{\ell \in [m]} \overset{\text{D}}{=}\bigl(\widetilde{J}_{\ell}(h_{\ell})\bigr)_{ \ell \in [m]}$ jointly for any $h_{\ell} \in \widetilde{M}_{[\ell]}^0$.
Since $p_{\ell}$ is symmetric, multiplication by $p_{\ell}$
commutes with permutations of the $i_1 < \dots < i_{\ell}$. Following the construction in  Definition~\ref{def:J1}, we therefore have $\bar{J}^1_{(j)}(\bar{f}^0_{[j]}) \overset{\mathrm{D}}{=} J^1_{(j)}(f_{[j]}^0)$ for any $0 \leq j \leq m$ and finitely many kernels. Thus $L \overset{D}{=} \sum_{j=0}^m\frac{1}{j!}J_{(j)}^1(f_{[j]}^0)$.

\paragraph*{Conditional convergence}
Adjoin two independent copies of the auxiliary sample instead of just one. Disregarding an auxiliary copy preserves each subspace of Definition~\ref{def:subspaces} and its norm. On the resulting connected space of order $\ell$, let $p_{\ell}^{(a)}$ use copy $a\in \{1,2\}$, and put $p_{\ell}^{(0)}=1$. Centering, independence and unit second moments give $\big\langle h p_{\ell}^{(a)},q p_{\ell}^{(b)}\big\rangle =\boldsymbol{1}_{\{a=b\}}\langle h,q\rangle$, for $a,b\in\{0,1,2\}$.

Thus the three associated collections of Gaussian stochastic integrals are independent and identically distributed and generate independent copies of $L$. The projection limits remain valid after adjoining the unused copy, by the strong $L^2$-convergence argument above with $p\equiv1$. The original kernels and their tail bounds are unchanged by augmentation. Thus, applying Theorem~\ref{thm:triangularGenU} in its joint capacity yields
\begin{align}
\big(r_nS_n^{k_n}(f_n),r_nS_n^{K_n}(f_n^{\mathrm{or},1}),r_nS_n^{K_n}(f_n^{\mathrm{or},2})\big)
&\overset{\text{D}}{\underset{n\to\infty}{\longrightarrow}}(L_0,L_1,L_2),
\end{align}
where $L_0,L_1,L_2$ are independent copies of $L$. This holds jointly for finitely many kernels.

By construction $S_n^{K_n}(f_n^{\mathrm{or},1})$ and $S_n^{K_n}(f_n^{\mathrm{or},2})$ are conditionally independent given $\mathcal{X}_n$. Realizing them on their product probability space leaves their laws and conditional laws unchanged for each $n$, so Lemma~2.2 of \cite{bucherNoteConditionalJoint2019} applies to the vectors formed by the finitely many kernels and proves the assertion for $T^*_n(f_n)$. 

\paragraph*{Estimated evaluations}
Lipschitz continuity and Cauchy--Schwarz inequality yield
\begin{align}d_{\mathrm{BL}}\left(\mathcal{L}\left(r_n\widehat{T}^*_n(f_n)\middle|\mathcal{X}_n\right),\mathcal{L}\left(r_nT^{*}_n(f_n)\middle|\mathcal{X}_n\right)\right) 
    \leq r_n\ev\Big[\Big\lvert \widehat{T}_n^*(f_n)-T^*_n(f_n)\Big\rvert^2\Big|\mathcal{X}_n\Big]^{1/2}.
\label{eq:multiplierConditionalCoupling}
\end{align}
 Assumption~\ref{assum:inSampleMultiplier}, the triangle inequality and the consistency for the oracle kernel then prove the assertion. For finitely many kernels, the conditional squared Euclidean error
is the sum of the coordinate errors above. So the same argument yields joint consistency.
\end{proof}

\begin{proof}[Proof of Theorem~\ref{thm:singletonMultiplierGenU}]
For $\ell\geq1$, the singleton weights $p_{\ell}(\mathbf{z})=\prod_{a=1}^{\ell}z_{\{a\}}$ belong to $\overline{M}_{[\ell]}^0$, have mean zero and squared norm one. For $\mathcal{A},\mathcal{B} \in \Pi_j([j])$, $p_{\mathcal{A}}(\mathbf{z})=\prod_{a=1}^{j}z_{\{a\}}$ and $\langle p_{\mathcal{A}},p_{\mathcal{B}}\rangle_{L^2(\nu_{[j]})}=1$.
To represent the given coarse estimates in the form of $\widehat{T}_n^*(f_n)$, take 
    $\widehat{Y}_n(\widetilde{f}_{n,\mathcal{A}}^0;\mathbf{i})
    :=\boldsymbol{1}_{\{\mathcal{A}=\widehat{0}_{[j]}\}}
    \widehat{Y}_n(f_{n,[j]}^0;\mathbf{i})$ for $\mathcal{A} \in \Pi_{j}([j])$.
Then $\widehat{T}_n^*(f_n)=\widehat{T}_n^{\mathrm{s},*}(f_n)$. Using the errors $d_{n,\mathcal{A}}$ from \eqref{eq:inSampleCanonicalMultipliers} and the coarse decomposition gives
\begin{align}
    \sum_{\substack{\mathcal{A},\mathcal{B} \in \Pi_{j}([j])}}
    \langle p_{\mathcal{A}},p_{\mathcal{B}}\rangle_{L^2(\nu_{[j]})}
    d_{n,\mathcal{A}}(\mathbf{i})d_{n,\mathcal{B}}(\mathbf{i})
    &=\big\lvert\widehat{Y}_n(f_{n,[j]}^0;\mathbf{i})-Y_n(f_{n,[j]}^0;\mathbf{i})\big\rvert^2.
\end{align}
Thus, \eqref{eq:inSampleCanonicalMultipliers} is exactly \eqref{eq:inSampleConsistencySingleton}, and Theorem~\ref{thm:oracleMultiplierConsistency} gives the assertion.
\end{proof}

\subsubsection{Proofs for Section~\ref{sec:Efron-bootstrap}}\label{sec:proof-efron}

\begin{proof}[Proof of Lemma~\ref{lem:empMeasureApprox}]
    For fixed $\ell\in [k]$ and $\phi \in  C^{\mu_\ell}_{\mathrm{b}}(\mathcal{S}_{\ell})$,
independence within each family of the sample gives
\begin{align}
    \ev\left[\left\lvert\int\phi\circ\psi_{n,\ell}\,\mathrm{d}\mu_{\ell}^{(n),\mathrm{e}}
    -\int\phi\circ\psi_{n,\ell}\,\mathrm{d}\mu_{\ell}^{(n)}\right\rvert^2\right]
    &\leq\binom{n}{\ell}^{-1}\lVert\phi\rVert_{\infty}^2
    \underset{n\to\infty}{\longrightarrow}0.
\end{align}
Combining this with the measure approximations of Definition~\ref{def:measure_approximation} gives
$\int\phi\circ\psi_{n,\ell}\,\mathrm{d}\mu_{\ell}^{(n),\mathrm{e}}
\overset{\mathbb{P}}{\longrightarrow}\int\phi\,\mathrm{d}\mu_{\ell}$.
A countable convergence-determining class for weak convergence and the preceding limits give $(\psi_{n,\ell}^{\mathrm e})_\#\mu_\ell^{(n),\mathrm e}\Rightarrow\mu_\ell$ in probability. The corresponding finite product convergence follows.
\end{proof}

\begin{proof}[Proof of Lemma~\ref{lem:KSprobabilitySubsequence}]
Fix a deterministic sequence $u_r\in C_{\mathrm{b}}^{\mu_{[k]}}(\mathcal{S}_{[k]})$ with $\lVert u_r -f\rVert_{L^2(\mu_{[k]})} \underset{r\to \infty}{\longrightarrow} 0$. Let $(v_s)_s \subseteq C^{\mu_{[k]}}_{\mathrm{b}}(\mathcal{S}_{[k]})$ such that $\lVert v_s -f\rVert_{L^2(\mu_{[k]})} \underset{s\to \infty}{\longrightarrow} 0$ be the approximants in Definition~\ref{def:KSprobability}. By using the triangle and then the reverse triangle inequality, we have 
\begin{multline}
    \Big\lvert\lVert f_n - u_r \circ \psi_{n,[k]}^{\mathrm{e}}\rVert_{L^2(\mu_{[k]}^{(n),\mathrm{e}})} -\lVert f-u_r\rVert_{L^2(\mu_{[k]})} \Big\rvert \leq \lVert f_n - v_s \circ \psi_{n,[k]}^{\mathrm{e}}\rVert_{L^2(\mu_{[k]}^{(n),\mathrm{e}})}\\
    + \lVert v_s-f\rVert_{L^2(\mu_{[k]})} +\Big\lvert\lVert (v_s-u_r) \circ \psi_{n,[k]}^{\mathrm{e}}\rVert_{L^2(\mu_{[k]}^{(n),\mathrm{e}})} -\lVert v_s -u_r\rVert_{L^2(\mu_{[k]})} \Big\rvert.
\end{multline}
The first term on the right is controlled by the assumed strong $L^2$-convergence and the second one vanishes as $s \to \infty$ by definition. The third term tends to zero in probability by applying Lemma~\ref{lem:empMeasureApprox} on $\lvert v_s-u_r\rvert^2 \in C_{\mathrm{b}}^{\mu_{[k]}}$. Consequently, for every fixed $r$,
\begin{align}
    \lVert f_n-u_r\circ\psi_{n,[k]}^{\mathrm{e}}\rVert_{L^2(\mu_{[k]}^{(n),\mathrm{e}})}^2
    &\overunderset{\mathbb{P}}{n \to \infty}{\longrightarrow}\lVert f-u_r\rVert_{L^2(\mu_{[k]})}^2.
    \label{eq:efronApproximationDistances}
\end{align}
From any subsequence $(n_{\ell})_{\ell}$, extract a further one $(n_{\ell_s})_s$ along which $(\psi_{n_{\ell_s},[k]}^{\mathrm{e}})_{\#}\mu_{[k]}^{(n_{\ell_s}),\mathrm{e}} \Rightarrow \mu_{[k]}$ a.s. and the distance
in \eqref{eq:efronApproximationDistances} converges a.s. for all countably many $r$.
On their common event with probability one, first taking the limit along $(n_{\ell_s})_s$ and then $r\to\infty$ gives $f_{n_{\ell_s}}\ksconv{\psi_{n_{\ell_s},[k]}^{\mathrm{e}}}f$ almost surely.

From any subsequence take a further one with the stated a.s. strong $L^2$-convergence. Passing to a further subsequence if necessary, take the empirical measure convergence on the same event of probability one. Lemma~\ref{lem:KS-properties}(i),(iv) then gives 
\begin{align}
    \lVert f_{n_{\ell_s}}-u_r\circ\psi_{n_{\ell_s},[k]}^{\mathrm{e}}\rVert_{L^2(\mu_{[k]}^{(n_{\ell_s}),\mathrm{e}})}^2
    &\overunderset{\text{a.s.}}{s \to \infty}{\longrightarrow}\lVert f-u_r\rVert_{L^2(\mu_{[k]})}^2,
\end{align}
simultaneously for the countably many $u_r$. The subsequence criterion gives \eqref{eq:efronApproximationDistances} for each fixed $r$. For all sufficiently large $r$, its
deterministic limit is less than any fixed $\epsilon>0$,
which proves Definition~\ref{def:KSprobability}. 

The transfer of Lemma~\ref{lem:KS-properties} and Proposition~\ref{prop:KSforDecomp} to the empirical setting is a direct consequence of the subsequence characterization just proven.
\end{proof}

\begin{proof}[Proof of Theorem~\ref{thm:efronBootstrap}]
We verify the empirical measure approximations and then apply
Theorem~\ref{thm:triangularGenU} to deterministic realizations
of the sample along suitable subsequences.

Note that $P^{\mathrm{e},0}_{n,[j]}g_n =  P^{\mathrm{e},0}_{n,[j]} \widehat{f}^0_{n,[j]}$ for $j \leq K_n$. Therefore, in the following, we may take $g_n$ in the first two assumptions in \eqref{eq:assumptionsThmEfron}.
    
We work on the common product probability space
$(\Omega, \mathcal{F},\mathbb P)$, allowing us to use almost sure convergence. This choice does not affect the distributions $\mu^{(n)}$, the assumptions in probability and the conditional distribution in the theorem statement. 

Define $h_{n,j}:=r_n n^{j/2}\binom{n-j}{k_n-j}P_{n,[j]}^{\mathrm{e},0}g_n$.
Given any subsequence $(n_r)_r$, Lemma~\ref{lem:KSprobabilitySubsequence} yields a further subsequence $(n_{r_s})_s$ and
an event $\Omega_0\in\mathcal{F}$ with $\mathbb{P}(\Omega_0)=1$ such that,
for every $\omega\in\Omega_0$,
\begin{align}
    (\psi_{n_{r_s},\ell}^{\mathrm{e}}(\omega))_{\#}\mu_{\ell}^{(n_{r_s}),\mathrm{e}}(\omega)
    &\Rightarrow \mu_{\ell},
    \qquad &\ell\leq m,\nonumber\\
    h_{n_{r_s},j}(\omega)
    &\ksconv{\psi_{n_{r_s},[j]}^{\mathrm{e}}(\omega)}f_{[j]}^0,
    \qquad &0\leq j\leq m.
\end{align}
In case $m <\infty$, we also have $R_{n_{r_s},m}^{\mathrm{e}}(g_{n_{r_s}})(\omega)
    \underset{s\to\infty}{\longrightarrow}0$, by subsequence extraction. 

If $m=\infty$, we proceed as follows. Here $R_{n,M}^{\mathrm{e}}(g_n)=\sum_{j=M+1}^{k_n}n^{-j}\binom{n}{j}\lVert h_{n,j}\rVert^2_{L^2(\mu^{(n),\mathrm{e}}_{[j]})}$.
The assumed empirical strong $L^2$-convergence and
$n^{-j}\binom{n}{j}\to(j!)^{-1}$
give
\begin{align}
    n^{-j}\binom{n}{j}\lVert h_{n,j}\rVert^2_{L^2(\mu^{(n),\mathrm{e}}_{[j]})}\overunderset{\mathbb{P}}{n\to\infty}{\longrightarrow}(j!)^{-1}\lVert f_{[j]}^0\rVert^2_{L^2(\mu_{[j]})} \quad \text{ for every fixed } j.
\end{align}
The strong $L^2$-convergence in \eqref{eq:mainThLimitAssum} and tail condition in \eqref{eq:tailAssumptionMain} imply
$\sum_{j=1}^{\infty}(j!)^{-1}\lVert f_{[j]}^0\rVert^2_{L^2(\mu_{[j]})}<\infty$. For every fixed, finite $M<K$,
\begin{align}
    \sum_{j=M+1}^{K}(j!)^{-1}\lVert f_{[j]}^0\rVert^2_{L^2(\mu_{[j]})}
    &=\lim_{n\to\infty}(R_{n,M}-R_{n,K})
    \leq\limsup_{n\to\infty}R_{n,M} \underset{M \to \infty}{\longrightarrow}0,\label{eq:EfronLimitVarTailCauchy}
\end{align}
by the assumption in \eqref{eq:tailAssumptionMain}. That is the series is Cauchy and the consequence of \eqref{eq:EfronLimitVarTailCauchy} also holds with $K=\infty$.
For fixed $M<K$ and all sufficiently large $n$,
\begin{align}
    \Big\lvert R_{n,M}^{\mathrm{e}}(g_n)
    -\sum_{j=M+1}^{\infty}\frac{\lVert f_{[j]}^0\rVert^2_{L^2(\mu_{[j]})}}{j!}\Big\rvert
    &\leq
    \Big\lvert\sum_{j=M+1}^{K}(j!)^{-1}\Big(\frac{(n)_j}{n^j}\lVert h_{n,j}\rVert^2_{L^2(\mu^{(n),\mathrm{e}}_{[j]})}-\lVert f_{[j]}^0\rVert^2_{L^2(\mu_{[j]})}\Big)\Big\rvert \nonumber \\
    &+R_{n,K}^{\mathrm{e}}(g_n)+\sum_{j=K+1}^{\infty}(j!)^{-1}\lVert f_{[j]}^0\rVert^2_{L^2(\mu_{[j]})}.
\end{align}
The finite sum converges to zero in probability as $n \to \infty$.
Taking first $n\to\infty$ and then $K\to\infty$, the
empirical tail condition in \eqref{eq:assumptionsThmEfron} and \eqref{eq:EfronLimitVarTailCauchy} give $R_{n,M}^{\mathrm{e}}(g_n) \overset{\mathbb{P}}{\longrightarrow} \sum_{j=M+1}^{\infty}(j!)^{-1}\lVert f_{[j]}^0\rVert^2_{L^2(\mu_{[j]})}$ for every fixed $M$. A further subsequence extraction over $M\in\mathbb N_0$ yields with the subsequence characterization, $\lim_{M \to \infty} \limsup_{s \to \infty}R_{n_{r_s},M}^{\mathrm{e}}(g_{n_{r_s}})(\omega) =0$.

The event $\Omega_0$ is the intersection of the probability-one
events supplied by the subsequence extractions due to Lemma~\ref{lem:KSprobabilitySubsequence},
the factor measure convergence, and the respective tail condition.

For each $n_{r_s}$, the conditional bootstrap
experiment has the deterministic law $\mathbb{P}_{n_{r_s}}^{*,\omega}:=\bigotimes_{\ell=1}^{k_{n_{r_s}}}
\left(\mu_{\ell}^{(n_{r_s}),\mathrm{e}}(\omega)\right)^{\binom{n_{r_s}}{\ell}}$.
Under this law, the independent sample families, the symmetric kernels 
$g_{n_{r_s}}(\omega)$, and the empirical spaces satisfy
Theorem~\ref{thm:triangularGenU}. Consequently, as $d_{\mathrm{BL}}$ metricizes convergence in distribution,
\begin{align}
    d_{\mathrm{BL}}\left(\mathcal{L}_{\mathbb{P}_{n_{r_s}}^{*,\omega}}\left(r_{n_{r_s}}S_{n_{r_s}}^{k_{n_{r_s}},*}(g_{n_{r_s}}(\omega))\right),
    \mathcal{L}(L)\right)
    &\underset{s\to\infty}{\longrightarrow}0, \text{ where }  L:=\sum_{j=0}^{m}\frac{1}{j!}J^1_{(j)}(f_{[j]}^0).
\end{align}
The first law is the conditional law given $\mathcal{X}_{n_{r_s}}$,
evaluated at $\omega$. Convergence in probability as $n \to \infty$ follows by the subsequence characterization. Finally,
Theorem~\ref{thm:triangularGenU} gives
$r_nS_n^{k_n}(f_n)\overset{\text{D}}{\longrightarrow}L$ and the triangle inequality proves the stated assertion. 

Simultaneous
subsequence extraction and the joint assertion in Theorem~\ref{thm:triangularGenU} give the joint
version.
\end{proof}

\begin{proof}[Proof of Corollary~\ref{cor:efronEstimatedKernel}]
We apply Theorem~\ref{thm:efronBootstrap} with $r_n=n^{m/2-k}$, $\widehat{f}^0_{n,j}=f_{j}^0 = 0$ for $j< m$ and $\widehat{f}^0_{n,m}= P_{n,m}^{\mathrm{e},0}\widehat{f}_n$, with $P_{n,[m]}^{\mathrm{e},0}(P_{n,m}^{\mathrm{e},0}\widehat{f}_n) = P_{n,[m]}^{\mathrm{e},0}\widehat{f}_n$. Idempotence gives $P_{n,m}^{\mathrm{e},0}
\bigl(\widehat f_n-P_{n,m}^{\mathrm{e},0}\widehat f_n\bigr)=0$, so $\widehat{f}_n-\sum_{j=0}^{m-1}P_{n,j}^{\mathrm{e},0}\widehat{f}_n$ has the form of \eqref{eq:efronCorrectedKernel}. 
For the order $m$, the empirical version of Lemma~\ref{lem:KS-properties}(iii) gives,
\begin{align}
    r_nn^{m/2}\binom{n-m}{k-m}P_{n,[m]}^{\mathrm{e},0}\widehat{f}_{n}
    &=\frac{(n-m)_{k-m}}{n^{k-m}(k-m)!}P_{n,[m]}^{\mathrm{e},0}\widehat{f}_{n}
    \ksconvP{\psi_{n,[m]}^{\mathrm{e}}}\frac{f_{[m]}^0}{(k-m)!}
\end{align}
and for $j<m$ the convergence is trivial. The tail condition follows from the definition of $R^{\mathrm{e}}_{n,M}$ and $n^{m-2k}\binom{n}{k}\binom{n-j}{k-j}=O(n^{m-j})$. 
\end{proof}

\begin{proof}[Proof of Lemma~\ref{lem:suffCondCorEfron}]
If $\widehat{f}_n\ksconvP{\psi_{n,[k]}^{\mathrm{e}}}f$, apply the empirical version of Proposition~\ref{prop:KSforDecomp} to find $P_{n,[m]}^{\mathrm{e},0}\widehat{f}_{n} \ksconvP{\psi_{n,[m]}^{\mathrm{e}}}f_{[m]}^0$. By the empirical version of Lemma~\ref{lem:KS-properties}(iv), $\lVert\widehat{f}_n\rVert_{L^2(\mu_{[k]}^{(n),\mathrm{e}})}^2=O_{\mathbb{P}}(1)$. Orthogonality bounds the sum in \eqref{eq:assumptionsCorEfron} by $n^{-1}\lVert\widehat{f}_n\rVert_{L^2(\mu_{[k]}^{(n),\mathrm{e}})}^2=o_{\mathbb{P}}(1)$.

For bounded measurable $v:\mathcal{S}_{[k]}\to\mathbb{R}$, expand $\int v \mu_{[k]}^{(n),\mathrm e}$ into an average. Terms with pairwise disjoint sample indices in the kernel form a bounded fixed-order generalized U-statistic average. The remaining terms have total weight $O(n^{-1})$. Hence an appropriate law of large numbers (e.g.  Corollary~\ref{cor:fixedOrderGenU} with $m=0$) yields
\begin{align}
\int v\,\mathrm{d}\mu_{[k]}^{(n),\mathrm e}
&\overunderset{\mathbb P}{n\to\infty}{\longrightarrow}
\int v\,\mathrm{d}\mu_{[k]}.
\label{eq:BoundedEmpiricalLLN}
\end{align}

For every bounded measurable $v$, \eqref{eq:BoundedEmpiricalLLN}
also holds with $v$ replaced by $fv$. Apply it first to
$fv\boldsymbol{1}_{\{\lvert f\rvert\leq K\}}$. Since
$\lvert fv\rvert\boldsymbol{1}_{\{\lvert f\rvert>K\}}
\leq K^{-1}\lVert v\rVert_\infty f^2$,
\eqref{eq:efronEmpiricalSecondMoment} controls the truncation
errors under both measures $\mu_{[k]}^{(n),\mathrm e}$ and $\mu_{[k]}$, taking first $n\to \infty$ and then $K\to \infty$.

For deterministic $(u_r)_r\subseteq C_{\mathrm{b}}(\mathcal{S}_{[k]})$
with $u_r\Ltwoconv[\mu_{[k]}][r]f$,
we expand the squared norm, to find also using \eqref{eq:efronEmpiricalSecondMoment},
\begin{align}
    \lVert f-u_r\circ\psi_{n,[k]}^{\mathrm{e}}\rVert_{L^2(\mu_{[k]}^{\mathrm{e},(n)})}^2
    &\overunderset{\mathbb{P}}{n \to \infty}{\longrightarrow}\lVert f-u_r\rVert_{L^2(\mu_{[k]})}^2 \qquad \text{ for any }r.
\end{align}
Here $\psi_{n,[k]}^{\mathrm{e}}$ is the canonical inclusion $\mathcal{S}^{(n),\mathrm{e}}_{[k]}\to \mathcal{S}_{[k]}$. The assumed error bound $\lVert\widehat{f}_n-f\rVert_{L^2(\mu^{\mathrm{e},(n)}_{[k]})}=o_P(1)$
and the triangle inequality then give $\widehat{f}_n\ksconvP{\psi_{n,[k]}^{\mathrm{e}}}f$ as in Definition~\ref{def:KSprobability} by taking $r \to \infty$.
\end{proof}

\begin{proof}[Proof of Lemma~\ref{lem:efronDiagonalMoments}]
By \eqref{eq:BoundedEmpiricalLLN} applied to $f^2\boldsymbol{1}_{\{\lvert f\rvert \leq K\}}$ for fixed $K>0$, it suffices to show that the empirical tail is negligible.

Group the maps $\alpha$ by the equality pattern of their factor indices within each family, and choose one map $\alpha$ to represent each pattern. There are $\prod_{\ell=1}^k\big( \binom{n}{\ell}\big)_{d_{\ell}}$ assignments for this pattern. Let $V_{n,\alpha}$ denote the contribution of the pattern of a representative $\alpha$ to $\int f^2\,\mathrm{d}\mu_{[k]}^{(n),\mathrm{e}}$. Thus $V_{n,\alpha}$ has $O(n^{\sum_{\ell=1}^k \ell d_{\ell}})$ summands, each with weight
$\prod_{\ell=1}^{k}\binom{n}{\ell}^{-\binom{k}{\ell}}\asymp n^{-\sum_{\ell=1}^k\ell \binom{k}{\ell}}= n^{-k2^{k-1}}$.
Every squared kernel evaluation in this pattern is equal in distribution to
\begin{align}
    W_{\alpha}:=\Big\lvert f\big((X_{\alpha(B)}^{(\lvert B\rvert)})_{\emptyset\neq B\subseteq[k]}\big)\Big\rvert^2  \text{ with } \ev\big[ W_{\alpha}^{p_{\alpha}}\big]<\infty  \text{ for } p_\alpha := k^{-1}2^{1-k}{\sum_{\ell=1}^{k}\ell d_{\ell}},
\end{align}
by assumption. If a factor index is repeated, then $p_\alpha \in(0,1)$. Truncating each $\Big\lvert f\big((X_{\alpha(B)}^{(\lvert B\rvert)})_{\emptyset\neq B\subseteq[k]}\big)\Big\rvert^2$ at $L>0$ and using subadditivity of $t\mapsto t^{p_{\alpha}}$ on the tail, we obtain
\begin{align}
    \ev[V_{n,\alpha}^{p_{\alpha}}]
    &\leq C_{\alpha}L^{p_{\alpha}}n^{p_{\alpha}(\sum_{\ell=1}^{k}\ell d_{\ell}-k2^{k-1})}
    +C_{\alpha}\ev\big[W_{\alpha}^{p_{\alpha}}\boldsymbol{1}_{\{W_{\alpha}>L\}}\big],
\end{align}
where $C_{\alpha}>0$ is independent of $n$ and $L$ and the second term uses $\sum_{\ell=1}^{k}\ell d_{\ell}-p_{\alpha}k2^{k-1}=0$. Letting first $n\to\infty$ and then $L\to\infty$ gives $\ev[V_{n,\alpha}^{p_{\alpha}}] \to 0$ using the diagonal moment assumption. Thus the total contribution of repeated factor indices is $o_P(1)$ by Markov's inequality.

For terms with distinct factor indices, the argument tuple has law $\mu_{[k]}$ and their weights sum to at most one. Hence, for every $\epsilon>0$, by Markov's inequality,
\begin{align}
\limsup_{n\to\infty}\mathbb P\left(
\int f^2\boldsymbol{1}_{\{|f|>K\}}\,
\mathrm{d}\mu_{[k]}^{(n),\mathrm e}>\epsilon\right)
&\leq \frac{2}{\epsilon}
\int f^2\boldsymbol{1}_{\{|f|>K\}}\,\mathrm{d}\mu_{[k]}
\underset{K\to\infty}{\longrightarrow}0.
\end{align}
\end{proof}

\subsubsection{Proofs for Section~\ref{sec:selection}}\label{sec:proof-selection}

\begin{proof}[Proof of Proposition~\ref{prop:normalizationOrderSelection}]
We bound the error of the
empirical projections. These bounds exclude orders below $m$. A law of
large numbers for the order-$m$ projection square then completes the proof.

The assumptions of Corollary~\ref{cor:fixedOrderGenU} give $n^{m-j}\lVert f_{n,j}^0\rVert^2_{L^2(\mu^{(n)}_{[k]})} \to \lVert f_{j}^0\rVert^2_{L^2(\mu_{[k]})}$ for $1 \leq j \leq m$, and $n^{m-j}\lVert f_{n,j}^0\rVert^2_{L^2(\mu^{(n)}_{[k]})}=o(1)$ for $m < j \leq k$ using Lemma~\ref{lem:KS-properties}(iv). Centering leaves all positive-order projections unchanged. For $j\geq1$ the constant cancels from the alternating sum in \eqref{eq:empProjIndex}.

\paragraph*{Empirical projections}
For $B\subseteq[n]$ with $\lvert B \rvert \leq k$ denote 
\begin{align}
    q_{n}(B)
    &:=\ev\!\left[Y_n(f_n;K)\,\middle|\,\big(X_S^{(n,\lvert S\rvert)}\big)_{\emptyset\neq S\subseteq B}\right],
\end{align}
using arbitrary $B \subseteq K\subseteq[n]$ with $\lvert K \rvert =k$. So for $\lvert B \rvert =k$ this gives $q_n(B)= \widehat{q}_n(B)=Y_n(f_n;B)$.

Apply Lemma~\ref{lem:secondMoment} to $\widehat{q}_n(B)$ with $f_{\mathbf{i}}=\binom{n-\lvert B \rvert}{k-\lvert B \rvert}^{-1} \boldsymbol{1}_{\{B\subseteq\mathbf{i}\}}f_n$. For $A\subseteq[n]$ with $\lvert A\rvert\leq k$, denote
$a:=\lvert A\cap B\rvert$ and $d:=\lvert A\setminus B\rvert$. 
Since necessarily $A\cup B \subseteq \mathbf{i}$, for $d\leq k-\lvert B \rvert$ we have
\begin{align}
   \Bigg\lVert
    \sum_{\substack{1 \leq i_1 < \cdots < i_k \leq n:\\  A \subseteq \mathbf{i}}} \!\!\!\!\!\!\!
    f_{\mathbf{i},A}^0
    \Bigg\rVert_{L^2(\mu_A^{(n)})}^2
    &=\frac{\binom{n-\lvert B \rvert-d}{k-\lvert B \rvert-d}^2}{\binom{n-\lvert B \rvert}{k-\lvert B \rvert}^2}\lVert f_{n,A}^0\rVert_{L^2(\mu_A^{(n)})}^2
    =\frac{\binom{k-\lvert B \rvert}{d}^2}{\binom{n-\lvert B \rvert}{d}^2}\lVert f_{n,[\lvert A \rvert]}^0\rVert_{L^2(\mu_{[\lvert A\rvert]}^{(n)})}^2.\label{eq:innerSecondMom}
\end{align}
For $d>k-\lvert B \rvert$ the sum is zero. We have $\ev\big[\widehat{q}_n(B)\big\vert \big(X_S^{(n,\lvert S\rvert)}\big)_{\emptyset\neq S\subseteq B}\big]= q_n(B)$ and $\ev[\lvert q_n(B)\rvert ^2]= \sum_{A \subseteq B} \lVert f_{n,A}^0 \rVert^2_{L^2(\mu_A^{(n)})}$ and furthermore there are $\binom{\lvert B \rvert}{a}\binom{n-\lvert B \rvert}{d}$ choices of $A$ for
given $a,d$. Hence also using \eqref{eq:innerSecondMom}
\begin{align}
    \ev\big[\lvert\widehat{q}_n(B)-q_n(B)\rvert^2\big]
    =\sum_{d=1}^{k-\lvert B \rvert}\frac{\binom{k-\lvert B \rvert}{d}^2}{\binom{n-\lvert B \rvert}{d}}
    \sum_{a=0}^{\lvert B \rvert}\binom{\lvert B \rvert}{a}
    \lVert f_{n,[a+d]}^0\rVert_{L^2(\mu^{(n)}_{[a+d]})}^2.
\end{align}
Fix $1\leq j\leq m$ and $\lvert\mathbf{i}\rvert=j$. For
$B\subseteq\mathbf{i}$, set $\ell=a+d=\lvert A\rvert$ in the preceding sum.
In forming the error, the terms with $d=0$ cancel against $\ev[\lvert q_n(B)\rvert^2]$,
so $d\geq1$. For fixed $k$, the coefficient of each squared norm is
$O(n^{-d})$. For $\ell\leq m$ use $d\geq1$, and for $\ell>m$ use
$d=\ell-a\geq\ell-j$. By symmetry and orthogonality,
$\binom{k}{\ell}\lVert f_{n,[\ell]}^0\rVert_2^2
=\lVert f_{n,\ell}^0\rVert_2^2$.
Thus Proposition~\ref{prop:decomp}, \eqref{eq:empProjIndex}
and the Cauchy--Schwarz inequality give
\begin{multline}
    \ev\big[\lvert\widehat{q}_n^0(\mathbf{i})
    -Y_n(f_{n,[j]}^0;\mathbf{i})\rvert^2\big]
    \leq 2^j\sum_{B\subseteq \mathbf{i}}
    \ev\big[\lvert\widehat{q}_n(B)-q_n(B)\rvert^2\big] \\
    \leq C\bigg( n^{-1}\sum_{\ell=1}^m \lVert f_{n,\ell}^0\rVert_{L^2(\mu^{(n)}_{[k]})}^2 + n^{j-m}\sum_{\ell=m+1}^k n^{m-\ell}\lVert f_{n,\ell}^0\rVert_{L^2(\mu^{(n)}_{[k]})}^2 \bigg) = O(n^{-1}) + o(n^{j-m}), \label{eq:MSEbound}
\end{multline}
for some constant $C>0$. 

\paragraph*{Selection of the order}
For $j<m$, \eqref{eq:MSEbound} is $O(n^{-1})$ since $j-m\leq-1$.
Adding and subtracting $Y_n(f_{n,[j]}^0;\mathbf{i})$ in the definition
of $\widehat{\sigma}_{n,j}^2$ and using
$\lvert a+b\rvert^2\leq2(\lvert a\rvert^2+\lvert b\rvert^2)$ gives
\begin{align}
    \ev[\widehat{\sigma}_{n,j}^2]
    &\leq\frac{2\lVert f_{n,j}^0\rVert_2^2}{k!(k-j)!}+ \frac{C}{n}=O(n^{-1}).
    \label{eq:variance-estimator-mean-bound}
\end{align}
Markov's inequality and a union bound give
$\mathbb{P}_n(\exists\,1\leq j<m:\widehat{\sigma}_{n,j}^2>\tau_n)\leq C/(n\tau_n)=o(1)$.

At order $m$, by \eqref{eq:MSEbound} and the Cauchy--Schwarz inequality
$\ev\big[\big\lvert\lvert\widehat{q}_n^0(\mathbf{i})\rvert^2-\lvert Y_n(f_{n,[m]}^0;\mathbf{i})\rvert^2\big\rvert\big]=o(1)$, and averaging over $\mathbf{i}$ yields
\begin{align}
    \ev\!\left[\left\lvert\widehat{\sigma}_{n,m}^2-
    \frac{S_n^m(\lvert f_{n,[m]}^0\rvert^2)}{m![(k-m)!]^2\binom{n}{m}}\right\rvert\right]
    &=o(1).
    \label{eq:selection-variance-replacement}
\end{align}
It remains to prove a law of large numbers for the squared canonical projection.

Applying Proposition~\ref{prop:KSforDecomp} to
$f_{n,m}^0\ksconv{\psi_{n,[k]}}f_m^0$, we obtain $f_{n,[m]}^0\ksconv{\psi_{n,[k]}}f_{[m]}^0$.
For every $\epsilon>0$, strong $L^2$-convergence supplies a bounded
approximant $h$ with
$\limsup_{n\to\infty}\lVert f_{n,[m]}^0-h\circ\psi_n\rVert_{L^2(\mu_{[k]}^{(n)})}^2\leq\epsilon/4$.
If $R\geq4\lVert h \rVert_{\infty}^2$, then $\lvert f^0_{n,[m]}\rvert^2>R$ implies $\lvert f_{n,[m]}^0-h\circ\psi_n\rvert \geq \lvert f_{n,[m]}^0\rvert/2$ by the reverse triangle inequality. Thus
\begin{align}
    \limsup_{n \to \infty}\int_{\mathcal{S}^{(n)}}\lvert f_{n,[m]}^0\rvert^2\mathbf{1}_{\{\lvert f_{n,[m]}^0\rvert^2>R\}}\,\mathrm{d}\mu^{(n)}
    &\leq\limsup_{n \to \infty}4\lVert f_{n,[m]}^0-h\circ\psi_n\rVert_{L^2(\mu_{[k]}^{(n)})}^2 \leq \epsilon. \label{eq:uniformInt}
\end{align}
Since $\epsilon$ was arbitrary, the $\lvert f_{n,[m]}^0\rvert^2$ are
uniformly integrable.
For fixed $R>0$,
\begin{align}
    \binom{n}{m}^{-2}\var\left( S_n^m\big(\lvert f_{n,[m]}^0\rvert^2 \boldsymbol{1}_{\lvert f^0_{n,[m]}\rvert^2 \leq R}\big) \right) \leq \frac{m^2R^2}{n}, \label{eq:varOfTruncBound} 
\end{align}
since evaluations on disjoint indices $\mathbf{i}$ are independent, and the fraction of
ordered pairs of indices $(\mathbf{i},\mathbf{j})$ such that $\mathbf{i}\cap \mathbf{j}\neq \emptyset$ is at most $m^2/n$. With the triangle inequality and $\ev[X]\leq \lVert X \rVert_2$, \eqref{eq:varOfTruncBound} yields
\begin{align*}
    \ev\left[\left\lvert\binom{n}{m}^{-1}\!\!S_n^m(\lvert f_{n,[m]}^0\rvert^2)-\lVert f_{n,[m]}^0\rVert_{L^2(\mu_{[k]}^{(n)})}^2\right\rvert\right] \leq \frac{mR}{\sqrt{n}} +2\!\! \underset{\mathcal{S}^{(n)}}{\int}\lvert f_{n,[m]}^0\rvert^2\mathbf{1}_{\{\lvert f_{n,[m]}^0\rvert^2>R\}}\,\mathrm{d}\mu^{(n)}.
\end{align*}
Letting first $n \to \infty$ and then $R \to \infty$ this vanishes due to the uniform integrability shown in \eqref{eq:uniformInt}. Together with \eqref{eq:selection-variance-replacement} and convergence of norms,
this shows $\widehat{\sigma}_{n,m}^2 \overset{\mathbb{P}_n}{\longrightarrow}\sigma_m^2>0$.
Since $\tau_n\to0$, in particular
$\mathbb{P}_n(\widehat{\sigma}_{n,m}^2\leq\tau_n)\to0$.
Finally by a union bound,
\begin{align}
    \mathbb{P}_n(\widehat{m}_n\neq m)
    &\leq\mathbb{P}_n(\exists j<m:\widehat{\sigma}_{n,j}^2>\tau_n)+\mathbb{P}_n(\widehat{\sigma}_{n,m}^2\leq\tau_n)\underset{n\to\infty}{\longrightarrow}0.
\end{align}
\end{proof}

\begin{proof}[Proof of Corollary~\ref{cor:selectedOrderReplace}]
    The bootstrap procedures using $m$ and $\widehat{m}_n$ agree on $\{\widehat{m}_n=m\}$, whose probability tends to one by Proposition~\ref{prop:normalizationOrderSelection}. Hence their consistency is unchanged.
\end{proof}

\begin{proof}[Proof of Corollary~\ref{cor:singletonKernelEvaluations}]
For fixed $f$, the assumptions of Proposition~\ref{prop:normalizationOrderSelection} give $f_{[j]}^0=0$ for $j<m$. Use zero estimates at those orders and $\widehat{q}_n^0(\mathbf{i})$ at order $m$ in \eqref{eq:singletonMultiplierExpansion}. By \eqref{eq:MSEbound}, the expected order-$m$ average in \eqref{eq:SingletonCondFixed} is $O(n^{-1})$. Theorem~\ref{thm:singletonMultiplierGenU} thus applies to $n^{m/2-k}\widetilde{T}_{n}^{\mathrm{s},*}(f)$ with $\widehat{m}_n$ replaced by $m$. Proposition~\ref{prop:normalizationOrderSelection} permits using $\widehat{m}_n$ in the bootstrap statistic. For finitely many kernels intersect their selection events.
\end{proof}





\begin{funding}
This research was funded by the Deutsche Forschungsgemeinschaft (DFG, German Research Foundation) - Project ID 534099487. 

\end{funding}


\section*{Statement on AI use}

Generative AI tools were used to assist in proving ideas, to verify proofs, to edit grammar and language, and to improve the exposition of the results. The
authors assume full responsibility for all content.


\bibliographystyle{imsart-nameyear} 
\bibliography{lit_theory}       


\end{document}